\documentclass[11pt]{amsart}

\usepackage[utf8]{inputenc}
\usepackage[T1]{fontenc}
\usepackage{lmodern}
\usepackage{amsmath,amssymb,amsthm,mathtools}
\usepackage{mathrsfs}
\usepackage{enumitem}
\usepackage{booktabs,array,tabularx}
\usepackage{tikz-cd}
\usetikzlibrary{positioning,arrows.meta}
\usepackage[most]{tcolorbox}
\usepackage[a4paper,hmargin=2.3cm,top=2.4cm,bottom=2.6cm]{geometry}
\usepackage[dvipsnames]{xcolor}
\usepackage[colorlinks=true,linkcolor=MidnightBlue,citecolor=OliveGreen,urlcolor=MidnightBlue]{hyperref}
\usepackage[capitalise,nameinlink]{cleveref}

\setlist{itemsep=1pt,topsep=3pt,parsep=0pt}
\makeatletter
\def\thm@space@setup{\thm@preskip=5pt plus 2pt minus 1pt \thm@postskip=\thm@preskip}
\makeatother

\theoremstyle{plain}
\newtheorem{theorem}{Theorem}[section]
\newtheorem{proposition}[theorem]{Proposition}
\newtheorem{lemma}[theorem]{Lemma}
\newtheorem{corollary}[theorem]{Corollary}

\newtheorem{question}[theorem]{Question}
\newtheorem{mainthm}[theorem]{Theorem}
\newtheorem*{informal}{Theorem}
\theoremstyle{definition}
\newtheorem{definition}[theorem]{Definition}

\newtheorem{setting}[theorem]{Setting}
\theoremstyle{remark}
\newtheorem{remark}[theorem]{Remark}
\numberwithin{equation}{section}

\newenvironment{mainproof}[1]
  {\begin{tcolorbox}[breakable,enhanced,colback=MidnightBlue!5,colframe=MidnightBlue!75,
     boxrule=0pt,leftrule=2.5pt,arc=0pt,outer arc=0pt,left=6pt,right=6pt,top=5pt,bottom=5pt,
     before skip=9pt,after skip=9pt]%
   \begin{proof}[\upshape\bfseries #1]}
  {\end{proof}\end{tcolorbox}}

\crefname{mainthm}{Theorem}{Theorems}
\crefname{setting}{Setting}{Settings}

\newcommand{\C}{\mathbb{C}}
\newcommand{\Z}{\mathbb{Z}}
\newcommand{\Q}{\mathbb{Q}}
\newcommand{\PP}{\mathbb{P}}
\newcommand{\Db}{\mathrm{D}^{\mathrm b}}
\newcommand{\DbG}{\mathrm{D}^{\mathrm b}_G}
\newcommand{\cA}{\mathcal{A}}
\newcommand{\cB}{\mathcal{B}}
\newcommand{\cC}{\mathcal{C}}
\newcommand{\cD}{\mathcal{D}}

\newcommand{\cI}{\mathcal{I}}
\newcommand{\cO}{\mathcal{O}}
\newcommand{\cQ}{\mathcal{Q}}

\newcommand{\Ku}{\mathcal{K}u}
\newcommand{\LL}{\mathbb{L}}
\newcommand{\RR}{\mathbb{R}}
\newcommand{\SSf}{\mathbb{S}}
\newcommand{\Pj}{\mathsf{P}}
\newcommand{\Rj}{\mathsf{R}}
\newcommand{\Tf}{\mathsf{T}}
\newcommand{\Qf}{\mathsf{Q}}

\DeclareMathOperator{\Hom}{Hom}
\DeclareMathOperator{\Ext}{Ext}
\DeclareMathOperator{\RHom}{RHom}
\DeclareMathOperator{\cHom}{\mathcal{H}\!\mathit{om}}
\DeclareMathOperator{\RcHom}{R\mathcal{H}\!\mathit{om}}
\DeclareMathOperator{\End}{End}
\DeclareMathOperator{\cEnd}{\mathcal{E}\!\mathit{nd}}
\DeclareMathOperator{\Pic}{Pic}

\DeclareMathOperator{\Proj}{Proj}
\DeclareMathOperator{\Supp}{Supp}
\DeclareMathOperator{\Tor}{Tor}

\DeclareMathOperator{\Irr}{Irr}
\DeclareMathOperator{\Cone}{Cone}
\DeclareMathOperator{\fib}{fib}
\DeclareMathOperator{\Stab}{Stab}
\DeclareMathOperator{\CH}{CH}
\DeclareMathOperator{\HH}{HH}

\DeclareMathOperator{\id}{id}

\DeclareMathOperator{\topd}{top}

\newcommand{\Kz}{\mathrm{K}_0}
\newcommand{\into}{\hookrightarrow}
\newcommand{\onto}{\twoheadrightarrow}
\newcommand{\norm}[1]{\lVert #1\rVert}
\newcommand{\ob}{\bar{1}}
\newcommand{\mypart}[1]{\par\bigskip\phantomsection\addcontentsline{toc}{part}{#1}%
  \begin{center}{\large\bfseries #1}\end{center}\medskip}

\title[Categorical Torelli for phantoms on surfaces of general type]{Categorical Torelli theorems for phantom categories\\ on surfaces of general type}

\author{Xun Lin}
\address{School of Science and Engineering, The Chinese University of Hong Kong, Shenzhen, Shenzhen, Guangdong 518172, China}
\email{linxun@cuhk.edu.cn}
\author{Shizhuo Zhang}
\address{School of Mathematics, Sun Yat-sen University, Guangzhou 510275, P.~R.~China}
\email{zhangshzh28@mail.sysu.edu.cn}

\subjclass[2020]{Primary 14F08; Secondary 14J29, 18G80, 14J10}
\keywords{Categorical Torelli, phantom categories, surfaces of general type, Hochschild--Serre algebra, Serre-orbit algebra}

\begin{document}

\begin{abstract}
A phantom is a nonzero admissible subcategory of the derived category of a smooth projective variety with vanishing Grothendieck group and Hochschild homology; a quasiphantom has vanishing Hochschild homology and finite Grothendieck group. Such categories carry no Hodge structure, no numerical classes and no stability conditions. We prove that the phantoms and quasiphantoms arising as orthogonals of exceptional collections on several classes of surfaces of general type nevertheless determine the surface up to isomorphism.

For \emph{canonically polarized} varieties we give a reconstruction criterion, with an equivariant version, for the orthogonal of an exceptional collection of vector bundles. It applies to the Alexeev--Orlov quasiphantoms on primary Burniat surfaces and to the orthogonals of exceptional triples on fake projective planes, and it distinguishes eight equivariant phantoms of Galkin, Katzarkov, Mellit and Shinder. For \emph{determinantal Barlow surfaces}, whose canonical class is nef and big but not ample, we construct on every surface of the ordinary locus an exceptional collection of eleven line bundles with phantom orthogonal, and we prove a global categorical Torelli theorem for these phantoms and for the exceptional parallel transports of the collection of B\"ohning, Graf von Bothmer, Katzarkov and Sosna.

The canonical ring is recovered, in high degrees, as the centre modulo nilpotents of the algebra of morphisms along the orbit of one object under the inverse Serre functor. The method is inspired by the Hochschild--Serre algebra machinery of our previous work, in particular by the recovery of the anticanonical ring of a Fano variety from the Hochschild--Serre algebra of $\mathcal O_X^\perp$; here the canonical ring lies on the opposite ray and is needed in all high degrees. No Fourier--Mukai kernel, enhancement or compatibility with the ambient embeddings is assumed.
\end{abstract}

\maketitle

{\small\tableofcontents}

\section{Introduction}\label{sec:intro}

\subsection{From Torelli's theorem to categories}

A \emph{Torelli theorem} recovers an algebraic variety from a linear-algebraic shadow of itself. The prototype is Torelli's theorem that a smooth projective curve is determined by its principally polarized Jacobian \cite{Tor13}. For most of the twentieth century the shadow was a polarized Hodge structure: Piatetski-Shapiro and Shafarevich proved Torelli for K3 surfaces \cite{PSS71}, Clemens and Griffiths for cubic threefolds \cite{CG72}, Voisin for cubic fourfolds \cite{Voi86}, and Donagi proved generic Torelli for many hypersurfaces through their Jacobian rings \cite{Don83}.

A different shadow is the bounded derived category $\Db(X)$ of coherent sheaves. Bondal and Orlov proved that $\Db(X)$ determines $X$ when $\omega_X$ or $\omega_X^{-1}$ is ample \cite{BO01}. When $\omega_X$ is trivial this fails \cite{Muk81}, and for K3 surfaces the derived Torelli theorem of Mukai and Orlov identifies derived equivalence with Hodge isometry of Mukai lattices \cite{Orl97}. Thus $\Db(X)$ behaves like a categorical incarnation of the Hodge structure of $X$, and one looks for Torelli theorems in which a category replaces the Hodge structure.

\subsection{The categorical Torelli problem}

The category $\Db(X)$ is usually too large to serve as a period, and one cuts it into pieces by \emph{semiorthogonal decompositions} \cite{BK89,BO95}. A typical one has the form
\begin{equation}\label{eq:intro-sod}
  \Db(X)=\langle \cA_X,\ E_1,\dots,E_d\rangle ,
\end{equation}
where $(E_1,\dots,E_d)$ is an exceptional collection and $\cA_X=\langle E_1,\dots,E_d\rangle^\perp$. The exceptional part is rigid, and in the families considered here it does not vary, so the moduli of $X$ are concentrated in $\cA_X$. For Fano varieties $\cA_X$ is the \emph{Kuznetsov component} $\Ku(X)$ \cite{Kuz14,PS22}.

\begin{question}[Categorical Torelli problem]\label{q:CT}
Let $X$ and $X'$ be smooth projective varieties in a given family, with decompositions as in \eqref{eq:intro-sod}. Does an exact $\C$-linear equivalence $\cA_X\simeq\cA_{X'}$ imply $X\cong X'$?
\end{question}

The question has several natural variants. One may strengthen the hypothesis, by requiring the equivalence to be of Fourier--Mukai type or to commute with additional structure such as a rotation functor. One may also weaken the conclusion, asking only that $X$ and $X'$ be birational, or that the categorical period map be injective to first order. Positive answers are known for cubic threefolds \cite{BMMS12} and cubic fourfolds \cite{HR19,BLMS23}, for many prime Fano threefolds \cite{APR22,PY20,JLLZ24,FLZ23}, for large classes of Fano hypersurfaces \cite{Pir22,LZ23,LRZ24,LZ26}, for Enriques surfaces \cite{LNSZ21,LSZ22}, for del Pezzo surfaces of degree at most four \cite{Ela26,LRaZ26}, and, through Perry's conjecture, for many Fano varieties determined by $\cO_X^\perp$ \cite{LZ26a,Ma26}. Each method of proof (\cref{sec:literature}) needs $\cA_X$ to carry a nontrivial invariant: a Hodge structure, a lattice of numerical classes, stability conditions and their moduli spaces, a Jacobian ring hidden in its Hochschild cohomology, or special objects that rebuild the exceptional part.

\subsection{Phantoms}

This paper is about components with \emph{no} such invariants. A nonzero admissible subcategory $\cA\subset\Db(X)$ is a \emph{phantom} if $\Kz(\cA)=0$ and $\HH_*(\cA)=0$, and a \emph{quasiphantom} if $\HH_*(\cA)=0$ and $\Kz(\cA)$ is finite (\cref{def:phantom}). Long expected not to exist, they are now known on many surfaces of general type with $p_g=q=0$ \cite{BGvBS13,AO13,GS13,GKMS13,BBKS15}, on products of such surfaces \cite{GO13}, and even on rational surfaces \cite{Kra24,KKLLMMPRV25,MXY26}. A phantom has no Hodge-theoretic invariants and no numerical classes, admits no stability condition (\cref{lem:nostab}) and contains no nonzero sheaf (\cref{lem:noclasses}). It is not even clear that it knows anything about $X$.

For surfaces of general type the question is particularly sharp. These surfaces have $p_g=q=0$, so $H^2(X,\Z)$ is entirely of type $(1,1)$ and \emph{the classical period map is constant}. The exceptional part of the decomposition is also constant in the known families \cite{AO13,BBKS15}. Since $\Db(X)$ determines $X$, all the moduli are carried by the phantom together with its gluing to the exceptional part. A categorical Torelli theorem for phantoms is therefore not the lift of a classical Torelli theorem; there is none to lift.

\begin{question}\label{q:phantom}
Does a phantom or quasiphantom on a surface of general type determine the surface? That is, if $\cA_X\simeq\cA_{X'}$ as $\C$-linear triangulated categories, with no compatibility with the ambient embeddings, must $X$ and $X'$ be isomorphic?
\end{question}

All the methods above break down for \ref{q:phantom}, for the reasons explained in \cref{sec:difficulty}.

\subsection{Main results}

Our answer to \ref{q:phantom} is affirmative in every case we treat. We divide the results we prove into the following two classes, according to the positivity of the canonical class.

\begin{informal}
\leavevmode
\begin{enumerate}[label=\textup{(\Roman*)},leftmargin=*]
\item \emph{Canonically polarized surfaces, that is, surfaces of general type with ample canonical class.}
\begin{itemize}
\item If two primary Burniat surfaces have equivalent Alexeev--Orlov quasiphantoms, then they are isomorphic \textup{(}\cref{thm:B}\,\textup{(1))}. The two collections may be chosen independently on the two surfaces.
\item If two fake projective planes have equivalent orthogonals of exceptional collections of line bundles of length at most three, in particular of exceptional triples, then they are isomorphic \textup{(}\cref{thm:B}\,\textup{(2))}.
\item The eight equivariant phantoms of Galkin--Katzarkov--Mellit--Shinder on Keum's fake projective planes are pairwise inequivalent; an equivalence even determines the cover $S\to S/G$ \textup{(}\cref{thm:C}\textup{)}.
\item All three results follow from a general reconstruction criterion for the orthogonal of an exceptional collection of vector bundles on a canonically polarized variety of any dimension, possibly with a finite group action \textup{(}\cref{thm:A}\textup{)}.
\end{itemize}
\item \emph{Surfaces whose canonical class is nef and big but not ample: determinantal Barlow surfaces.}
\begin{itemize}
\item On every determinantal Barlow surface in the ordinary locus there is an exceptional collection of eleven line bundles whose orthogonal is a phantom \textup{(}\cref{thm:D}\,\textup{(1))}.
\item If two such surfaces have equivalent phantoms, then they are isomorphic, even when the two collections are chosen independently \textup{(}\cref{thm:D}\,\textup{(2))}.
\item The same holds for the phantoms of the exceptional parallel transports of the collection of B\"ohning--Graf von Bothmer--Katzarkov--Sosna \textup{(}\cref{thm:D}\,\textup{(3))}.
\end{itemize}
\end{enumerate}
\end{informal}

\subsection{Method}

In all cases the canonical ring is recovered from composition of morphisms along the orbit of one object under the inverse Serre functor. For a category $\cA$ with Serre functor $\SSf_\cA$, the \emph{Hochschild--Serre algebra} collects the derived natural transformations
\[
\mathrm{HS}^{p,q}(\cA)=\Hom\bigl(\id_\cA,\SSf_\cA^q[p]\bigr),
\]
with composition as product \cite{LZ23,BFK23}. For $\cA=\Db(X)$ of dimension $n$, its diagonal $\bigoplus_m\mathrm{HS}^{-mn,m}$ is the canonical ring \cite[\S3.1.1]{LZ23}. Closest to the present work is \cite[Appendix~A]{LZ26a}. For a Fano variety $X$ and $\cC_X=\cO_X^\perp$ with rotation functor $\mathsf R\simeq\SSf_{\cC_X}^{-1}[n]$, a section $s$ of $\omega_X^{-m}$ gives a class $\theta_m(s)\in\Hom(\id,\mathsf R^m)=\mathrm{HS}^{mn,-m}(\cC_X)$; the maps $\theta_m$ form a ring homomorphism that is bijective for $m\le n-2$, and $X$ is the $\Proj$ of a quotient of $\mathrm{Sym}\,\mathrm{HS}^{qn,-q}(\cC_X)$ when its equations have low degree.

We follow the same principle, with three changes (\cref{subsec:HSorbit}).
\begin{itemize}
\item \emph{The canonical ring lies on the opposite ray and is needed in all high degrees.} For a surface of general type the canonical ring lies on the ray $\mathrm{HS}^{-mn,m}=\Hom(\id,\Tf^{-m})$, where $\Tf=\SSf_\cA^{-1}[n]$, and it is needed in all sufficiently high degrees rather than in low degrees.
\item \emph{We use one object instead of the identity functor.} We cannot compute natural transformations of a phantom. We replace the identity functor by an object $F$ and use the \emph{Serre-orbit algebra}
\[
R(F)=\bigoplus_{m\ge0}\Hom\bigl(\Tf^mF,F\bigr),\qquad R(F)_m\cong\Hom\bigl(F,\SSf_\cA^mF[-mn]\bigr),\qquad a\cdot b=a\circ\Tf^m(b),
\]
which every equivalence preserves. Evaluation at $F$ maps the diagonal Hochschild--Serre algebra to $R(F)$, and its Serre-invariant part into the centre (\cref{prop:HSeval}).
\item \emph{We reverse the comparison map, going from the category to sheaves.} Instead of mapping sections into the category, we restrict along the units of the projection, from $R(F)$ to the sections of a sheaf of algebras. For $F$ the projection of an auxiliary vector bundle $M$, this is surjective with nilpotent kernel onto a matrix algebra over the canonical ring, although $F$ has rank zero. The canonical ring is then the centre of $R(F)$ modulo its largest nilpotent ideal (\cref{cor:centre}).
\end{itemize}
Like those of \cite{LZ26a}, our theorems hold for arbitrary $\C$-linear exact equivalences.

\subsection{From the Hochschild--Serre algebra to the Serre-orbit algebra}\label{subsec:history}

In our previous work the Hochschild--Serre algebra proved to be an effective tool for categorical Torelli problems. For Fano hypersurfaces we computed it for the Kuznetsov component through graded matrix factorizations, found the Jacobian ring inside it, and deduced categorical Torelli theorems \cite{LZ23}; the same algebra also gave a new approach to Kuznetsov's Fano threefold conjecture \cite{LZ23b}. Jointly with Rennemo we extended the method to Fano weighted hypersurfaces \cite{LRZ24}.

We then applied it to Perry's conjecture, which predicts that $\cO_X^\perp$ determines a Fano variety $X$. For del Pezzo surfaces of degree at most four, jointly with Rampazzo, the diagonal of $\mathrm{HS}(\cO_X^\perp)$ turned out to be an orbifold canonical ring that determines the surface \cite{LRaZ26}. For a large class of Fano varieties, the classes $\theta_m(s)\in\mathrm{HS}^{mn,-m}(\cO_X^\perp)$ attached to sections $s$ of $\omega_X^{-m}$ build the anticanonical coordinate ring of $X$ inside $\mathrm{HS}(\cO_X^\perp)$, and $X$ is recovered as its $\Proj$ \cite[Appendix~A]{LZ26a}.

These successes led us to believe that the Hochschild--Serre algebra should also recover the canonical ring of a surface of general type from a phantom category. We asked ChatGPT Astra~6.2 to carry out this strategy. The attempt made clear why the naive version cannot work.
\begin{itemize}
\item \emph{A phantom has no model in which the algebra can be computed.} In all previous cases the Hochschild--Serre algebra was computed in a model: graded matrix factorizations for hypersurfaces \cite{LZ23,LRZ24}, and kernels of mutation functors controlled by Kodaira vanishing for Fano varieties \cite{LZ26a}. A phantom has no such model, and natural transformations of its identity functor are out of reach.
\item \emph{Part of the algebra vanishes identically.} The column $\mathrm{HS}^{*,1}(\cA)$ is dual to the Hochschild homology of $\cA$, which is zero for a phantom.
\item \emph{The canonical ring lies on the wrong ray.} It lives on the ray $\mathrm{HS}^{-mn,m}(\cA)=\Hom(\id,\Tf^{-m})$ and is needed in all high degrees. The comparison maps $\theta_m$ of \cite{LZ26a} go to the opposite ray, are built from the units $\id\to\Pj$ of the projection, which do not transpose to the canonical ray, and they are known to be bijective only for $m\le n-2$, which for surfaces means only $m=0$.
\end{itemize}
ChatGPT Astra~6.3 then proposed the variant of the Hochschild--Serre algebra that solves the problem: the Serre-orbit algebra $R(F)$ described above. Instead of natural transformations from the identity functor to powers of the Serre functor, it uses morphisms along the Serre orbit of a single object. It is preserved by every equivalence, it receives the diagonal Hochschild--Serre algebra by evaluation at $F$, and, unlike natural transformations, it can be computed one object at a time. For a suitable object $F$ its centre modulo nilpotents is the canonical ring in high degrees. Its relation with the Hochschild--Serre algebra is made precise in \cref{subsec:HSorbit,subsec:HSpartI}.

\subsection{Organization}

\begin{figure}[ht]
\centering
\begin{tikzpicture}[
  box/.style={draw,rounded corners=2pt,font=\scriptsize,text width=4.4cm,align=center,inner sep=3pt,minimum height=0.85cm},
  thm/.style={box,very thick,fill=gray!12},
  hdr/.style={font=\footnotesize\bfseries,text width=4.4cm,align=center},
  >={Stealth[length=4pt]},
  every path/.style={->,thin}]
\node[hdr] at (-5.5,0.95) {Part II: ample $K_X$};
\node[hdr] at (0,0.95) {Part I: framework};
\node[hdr] at (5.5,0.95) {Part III: Barlow surfaces};
\node[box] (M0) at (0,0) {Lemmas \ref{lem:Tserre}, \ref{lem:intrinsic}\\ $\Tf\cong\SSf_\cA^{-1}[n]$; $R(F)\cong R(\Phi F)$};
\node[box] (M1) at (0,-1.5) {Lemmas \ref{lem:chains}, \ref{lem:orbitsurj}\\ evaluation chains; restriction to the leading term};
\node[box] (M2) at (0,-3.0) {Lemma \ref{lem:twoprojections}, Corollary \ref{cor:matrixalgebra}\\ two projections give a matrix algebra};
\node[box] (M3) at (0,-6.0) {Lemma \ref{lem:algebra}, Remark \ref{rem:proj}\\ recognizing the canonical ring};
\node[box] (L1) at (-5.5,-1.5) {Lemmas \ref{lem:monotone}, \ref{lem:orbitbound}, Proposition \ref{prop:polbound}\\ degree bound and orbit bound};
\node[box] (L2) at (-5.5,-3.0) {Proposition \ref{prop:testobject}\\ the test object $\Pj M$};
\node[thm] (L3) at (-5.5,-6.0) {Theorem \ref{thm:A} (\S\ref{sec:proofA})\\ reconstruction criterion};
\node[thm] (L4) at (-5.5,-7.5) {Theorems \ref{thm:B}, \ref{thm:C} (\S\ref{sec:applications})\\ Burniat surfaces, fake projective planes, equivariant phantoms};
\node[box] (R0) at (5.5,0) {\S\S\ref{sec:barlowgeom}--\ref{sec:divisors}\\ genus-two pencil, cohomology, divisors};
\node[box] (R1) at (5.5,-1.4) {Proposition \ref{prop:collections}\\ exceptional collections on the whole family};
\node[box] (R2) at (5.5,-2.8) {Proposition \ref{prop:arrows}\\ degree-one arrows};
\node[box] (R3) at (5.5,-4.3) {Proposition \ref{prop:barlowbound}, Lemmas \ref{lem:node}, \ref{lem:barlow-orbitbound}\\ degree and orbit bounds at the nodes};
\node[box] (R4) at (5.5,-6.0) {Proposition \ref{prop:barlowtest}\\ the test object on a Barlow surface};
\node[thm] (R5) at (5.5,-7.5) {Theorem \ref{thm:D} (\S\ref{sec:barlowproof})\\ global categorical Torelli for Barlow phantoms};
\draw (M0) -- (L1);
\draw (M1) -- (L1);
\draw (M1) -- (L2);
\draw (M2) -- (L2);
\draw (M3) -- (L3);
\draw (L1) -- (L2);
\draw (L2) -- (L3);
\draw[overlay] (L1.west) to[bend right=28] (L3.west);
\draw (L3) -- (L4);
\draw (R0) -- (R1);
\draw (R1) -- (R2);
\draw (R2) -- (R3);
\draw (R3) -- (R4);
\draw (R4) -- (R5);
\draw[overlay] (R2.east) to[bend left=28] (R4.east);
\draw[overlay] (R3.east) to[bend left=30] (R5.east);
\draw (M1.east) -- ++(0.3,0) |- ([yshift=4pt]R4.west);
\draw (M2.east) -- ++(0.55,0) |- ([yshift=-4pt]R4.west);
\draw (M3) -- (R5);
\end{tikzpicture}
\caption{Logical dependence of the main results. Lemmas~\ref{lem:intrinsic} and~\ref{lem:orbitsurj} are also used directly in the final proofs of \cref{thm:A,thm:D}, and \cref{prop:collections} also enters the proof that $\cA_S$ is a phantom.}
\label{fig:leitfaden}
\end{figure}
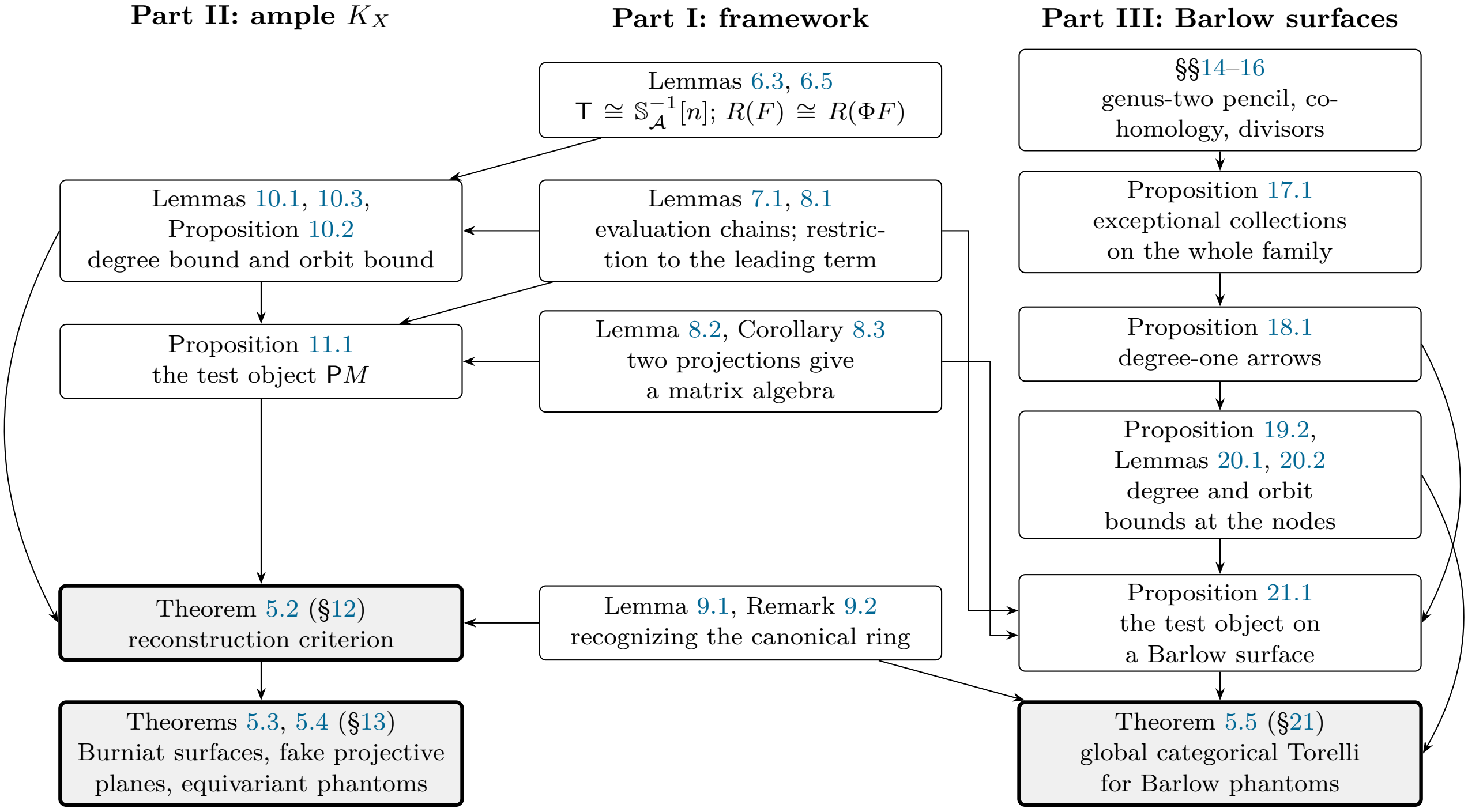

\Cref{sec:literature} reviews categorical Torelli theorems by method, \cref{sec:phantoms} recalls phantom categories, and \cref{sec:difficulty} explains why the previous methods fail for them. \Cref{sec:results} states the main results and outlines the proofs. Part~I (\cref{sec:framework,sec:expansion,sec:orbitalgebra,sec:algebra}) develops the common framework, Part~II (\cref{sec:polbounds,sec:testobject,sec:proofA,sec:applications}) treats canonically polarized varieties, and Part~III (\cref{sec:barlowgeom,sec:cohbounds,sec:divisors,sec:collections,sec:arrows,sec:barlowmutation,sec:nodes,sec:barlowproof}) treats determinantal Barlow surfaces. \Cref{sec:questions} lists open questions. \Cref{fig:leitfaden} shows how the main results depend on each other.

\subsection*{Conventions}
We work over $\C$. All categories are $\C$-linear, and an \emph{equivalence} of triangulated categories means a $\C$-linear exact equivalence; no Fourier--Mukai kernel or dg enhancement is assumed. For a variety $X$ we write $F(j)=F\otimes\omega_X^{\otimes j}$; on a canonical model $Y$ we use the same notation for twists by $\omega_Y$. For a collection $E=(E_1,\dots,E_d)$ we write $E^\perp$ for the full subcategory of objects $F$ with $\RHom(E_i,F)=0$ for all $i$, and ${}^\perp E$ for the objects $F$ with $\RHom(F,E_i)=0$ for all $i$. For a complex $K$ of vector spaces or of sheaves we write $\topd K$ for the largest degree in which $K$ has nonzero cohomology, with $\topd 0=-\infty$.

\subsection*{Use of AI tools}
Large language models were used in this work as described in \cref{subsec:history}. The strategy of recovering the canonical ring of a surface of general type from the Hochschild--Serre algebra of a phantom category is due to the authors. We asked ChatGPT Astra~6.2 to carry out this strategy; the attempt identified the obstructions to a direct use of the Hochschild--Serre algebra explained in \cref{subsec:history}. ChatGPT Astra~6.3 proposed the Serre-orbit algebra, the variant of the Hochschild--Serre algebra on which our proofs are based. The authors take full responsibility for the content of this paper. We are now reworking the proofs according to our own understanding, with the aim of simplifying them and making the paper more readable, so that every argument can be followed completely by a human reader. We will make this available shortly in a separate note.

\subsection*{Acknowledgements}
We thank Dmitrii Pirozhkov for interesting discussions on related topics, and Ziqi Liu for his interest in this work. Xun Lin is supported by a start-up grant of The Chinese University of Hong Kong, Shenzhen. Shizhuo Zhang is supported by the Sun Yat-sen University Starting Grant No.~34000-12256019.

\section{Categorical Torelli theorems: a review by method}\label{sec:literature}

We survey categorical Torelli theorems according to the structure on the category that each method uses; the survey of Pertusi and Stellari \cite{PS22} covers the Fano and Enriques cases up to 2022, and \cref{tab:methods} summarizes. Kuznetsov studied decompositions of the form \eqref{eq:intro-sod} systematically \cite{Kuz09F,Kuz10,Kuz14}. Typical examples are Fano threefolds of index one and two; cubic fourfolds, whose Kuznetsov components are noncommutative K3 surfaces \cite{Kuz10}; hypersurfaces $X\subset\PP^{n+1}$ of degree $d\le n+1$, with $\Ku(X)=\langle\cO,\dots,\cO(n+1-d)\rangle^\perp$; generic Enriques surfaces, with the orthogonal of ten line bundles; and del Pezzo surfaces, with $\cO_X^\perp$. In \cref{sec:difficulty} we shall see that phantoms carry none of the structures used below.

\subsection{The whole derived category}\label{subsec:BO}

Let $X$ be smooth projective of dimension $n$ with $\omega_X$ or $\omega_X^{-1}$ ample. The Serre functor $\SSf_X=(-)\otimes\omega_X[n]$ is intrinsic to $\Db(X)$ \cite{BK89}. Bondal and Orlov characterize skyscraper sheaves of points, up to shift, as the objects $P$ with $\SSf_X P\cong P[n]$, $\Hom(P,P)=\C$ and no negative self-extensions, and line bundles by their Hom spaces to points \cite{BO01}. The canonical ring is then recovered as
\[
  \bigoplus_{m\ge 0}\Hom\bigl(\cO_X,\ \SSf_X^{m}\cO_X[-mn]\bigr)=\bigoplus_{m\ge0}H^0(X,\omega_X^{\otimes m}),
\]
with multiplication given by composition along the Serre orbit of $\cO_X$. Our method descends from this construction, but works inside a subcategory without point objects or line bundles. For trivial $\omega_X$ see \cite{Orl97,Orl03,BM01,Huy06}; derived equivalent varieties of general type are $K$-equivalent \cite{Kaw02}.

\subsection{Method I: Hodge theory}\label{subsec:methodHodge}

The most direct approach extracts from $\cA_X$ the Hodge-theoretic invariant used by a classical Torelli theorem, and then applies that theorem. Perry's framework makes this possible for every admissible subcategory $\cA\subset D^b(X)$ of a smooth projective complex variety: Blanc's topological $K$-theory $K_i^{\mathrm{top}}(\cA)$ carries a pure Hodge structure of weight $-i$ whose Hodge decomposition is computed by Hochschild homology, $K_1^{\mathrm{top}}(\cA)$ defines an intermediate Jacobian $J(\cA)$, and equivalences of Fourier--Mukai type induce isomorphisms of these structures \cite{Per22}. Earlier, Bernardara and Tabuada recovered intermediate algebraic Jacobians with their principal polarizations from semiorthogonal components through Jacobians of noncommutative motives, and deduced categorical Torelli theorems \cite{BT16}. If the complement of $\cA_X$ is generated by exceptional objects, it contributes only Hodge structures of Tate type, so $\cA_X$ carries all the nontrivial Hodge theory of $X$. The method has been applied as follows.
\begin{itemize}
\item \emph{Cubic fourfolds.} Addington and Thomas made $K^{\mathrm{top}}(\cA_X)$ a weight-two Hodge lattice of K3 type \cite{AT14}. A Fourier--Mukai equivalence $\cA_X\simeq\cA_{X'}$ induces a Hodge isometry of these lattices. If the isometry preserves the distinguished $A_2$ sublattice, whose orthogonal complement is $H^4(X,\Z)_{\mathrm{prim}}$, then Voisin's global Torelli theorem gives $X\cong X'$ \cite{Huy17,Voi86}.
\item \emph{Fano threefolds.} If $D^b(X)=\langle\Ku(X),E_1,\dots,E_n\rangle$ with $E_i$ exceptional, then $J(\Ku(X))\cong J(X)$ compatibly with the polarizations \cite{Per22}, \cite[Lem.~3.9]{JLLZ23}. A Fourier--Mukai equivalence $\Ku(X)\simeq\Ku(X')$ thus gives $J(X)\cong J(X')$, and hence $X\cong X'$ whenever the classical Torelli theorem holds, for example for cubic threefolds \cite{CG72}. At first order, the differential of the classical period map factors through that of the categorical period map \cite{JLLZ23}; see \cref{subsec:methodInf}.
\item \emph{Gushel--Mukai threefolds.} Here the intermediate Jacobian does not determine the threefold, so Hodge theory yields birational information. Bayer and Perry described the periods of Gushel--Mukai varieties categorically, and deduced that two Gushel--Mukai threefolds have equivalent Kuznetsov components if and only if they are period partners or period duals; in particular they are birational \cite{BP23}.
\end{itemize}

\subsection{Method II: stability conditions}\label{subsec:methodStab}

Bridgeland stability conditions \cite{Bri07} on $\cA_X$ allow one to recover varieties attached to $X$ as moduli spaces of stable objects. Bernardara, Macr\`i, Mehrotra and Stellari recovered the Fano surface of lines of a cubic threefold, and with it the intermediate Jacobian \cite{BMMS12}. Bayer, Lahoz, Macr\`i and Stellari constructed stability conditions on Kuznetsov components in great generality, with a new proof for very general cubic fourfolds \cite{BLMS23}. Further results cover quartic double solids \cite{APR22}, Fano threefolds of index two \cite{PY20,FLZ23}, Gushel--Mukai threefolds \cite{JLLZ24}, prime Fano threefolds of index one through Brill--Noether loci \cite{JLZ22}, and cubic threefolds through the theta divisor \cite{BBFHMRS24}.

\subsection{Method III: Hochschild cohomology and Hochschild--Serre algebras}\label{subsec:methodHH}

Huybrechts and Rennemo recovered the Jacobian ring of a hypersurface $X\subset\PP^{n+1}$ from the Hochschild cohomology of its Kuznetsov component together with the rotation functor induced by $\otimes\cO_X(1)$, proving categorical Torelli for $d\mid n+2$ with $2\le d\le(n+2)/2$, including cubic fourfolds \cite{HR19}. Pirozhkov extended this to all smooth Fano hypersurfaces with $d>3$, or $d=3$ and $n>3$; for $d=n+1$ the rotation functor is a shift of the inverse Serre functor, so the component alone suffices \cite{Pir22}. In \cite{LZ23,LZ23b} we introduced the \emph{Hochschild--Serre algebra}
\[
\mathrm{HS}(\cA)=\bigoplus_{p,q}\mathrm{HS}^{p,q}(\cA),\qquad \mathrm{HS}^{p,q}(\cA)=\Hom\bigl(\id_\cA,\SSf_\cA^{q}[p]\bigr),
\]
of a category with Serre functor, where $\Hom$ denotes derived natural transformations and the product is composition; Belmans, Fu and Krug introduced it independently as Hochschild--Serre cohomology \cite{BFK23}. For $\cA=\Db(X)$ the diagonal $\bigoplus_m\mathrm{HS}^{-mn,m}$ is the canonical ring \cite[\S3.1.1]{LZ23}. Computing $\mathrm{HS}$ of Kuznetsov components through graded matrix factorizations, we identified a subalgebra with the Jacobian ring and proved categorical Torelli, for Fourier--Mukai equivalences, for Fano hypersurfaces $X\subset\PP^n$ of degree $d$ with $\gcd(n+1,d)=1$ \cite{LZ23}; with Rennemo we extended this to weighted hypersurfaces and the Veronese double cone \cite{LRZ24}; see also \cite{Lin26}. With Rampazzo we proved Perry's conjecture, that $\cO_X^\perp$ determines a Fano variety $X$, for del Pezzo surfaces of degree at most four \cite{LRaZ26}; in degree four the diagonal of $\mathrm{HS}(\cO_X^\perp)$ is the orbifold canonical ring of a weighted projective line with five marked points, which determines the surface (the degree-four case was first settled by Elagin \cite{Ela26}). Most relevant here is \cite[Appendix~A]{LZ26a}: the anticanonical ring of a Fano variety maps by ring homomorphisms $\theta_m$ to the ray $\mathrm{HS}^{mn,-m}(\cO_X^\perp)$, bijectively for $m\le n-2$, and $X$ is recovered as a $\Proj$ when its equations have low degree (\cref{subsec:HSorbit}).

\subsection{Method IV: extending equivalences}\label{subsec:methodExtend}

One can try to extend $\cA_X\simeq\cA_{X'}$ to $\Db(X)\simeq\Db(X')$ by finding special objects in $\cA_X$ that rebuild the exceptional part and its gluing. For Enriques surfaces, Li, Nuer, Stellari and Zhao \cite{LNSZ21} (generic case) and Li, Stellari and Zhao \cite{LSZ22} (in general) classified spherical and pseudoprojective objects in the Kuznetsov component, matched the ten line bundles and concluded by Bridgeland--Maciocia \cite{BM01}; see also \cite{MST18}. Gluing objects also drive refined Torelli theorems for Fano threefolds \cite{JLZ22,FLZ23}, and Elagin solved the problem for quartic del Pezzo surfaces, also equivariantly and over perfect fields \cite{Ela26}.

\subsection{Method V: infinitesimal categorical Torelli}\label{subsec:methodInf}

Infinitesimal categorical Torelli asks that $H^1(X,T_X)\to\HH^2(\cA_X)$ be injective; with Jacovskis and Liu we related it to the classical and the categorical Torelli theorems \cite{JLLZ23}. For the Burniat quasiphantoms, Kuznetsov's theory of heights shows that $\HH^{\le 2}(X)\to\HH^{\le 2}(\cA_X)$ is an isomorphism \cite[Prop.~5.3, Cor.~5.4]{Kuz15}. This is first-order information; a global theorem needs different arguments.

\subsection{Method VI: hyperplane sections inside the category}\label{subsec:methodHyp}

In \cite{LZ26a} we showed that a Kuznetsov component with its rotation functor contains the residual categories of all hyperplane sections of $X$, as modules over \emph{noncommutative divisors}. Singular sections are detected by homological smoothness and form the projective dual, which recovers $X$. This proves Perry's conjecture for instance for Fano varieties of dimension at least three with very ample anticanonical bundle \cite[Thm.~1.5, Cor.~1.6]{LZ26a}. Ma independently proved the corresponding statement for Fourier--Mukai equivalences between orthogonals of exceptional sheaves \cite{Ma26}.

\begin{table}[ht]
\centering
\small
\renewcommand{\arraystretch}{1.12}
\begin{tabularx}{\textwidth}{>{\raggedright\arraybackslash}p{3.0cm} >{\raggedright\arraybackslash}X >{\raggedright\arraybackslash}p{4.3cm}}
\toprule
Method & Structure on $\cA_X$ that is used & Representative results \\
\midrule
I. Hodge theory & Hodge structures on $K^{\mathrm{top}}_*(\cA_X)$; intermediate Jacobian $J(\cA_X)$; lattices & \cite{Per22,BT16,AT14,Huy17,JLLZ23,BP23} \\
II. Stability conditions & $\Stab(\cA_X)\neq\emptyset$; moduli of stable objects in given numerical classes & \cite{BMMS12,BLMS23,APR22,PY20,JLLZ24,FLZ23,BBFHMRS24} \\
III. Hochschild (--Serre) algebras & Jacobian ring, orbifold canonical ring, or low-degree section ring inside $\HH^*$ or $\mathrm{HS}$ & \cite{HR19,Pir22,LZ23,LRZ24,LZ26,LRaZ26,LZ26a} \\
IV. Extension of equivalences & special objects that rebuild the exceptional part & \cite{LNSZ21,LSZ22,MST18,Ela26} \\
V. Infinitesimal & $\HH^2(\cA_X)$ versus $H^1(T_X)$ & \cite{JLLZ23,Kuz15} \\
VI. Hyperplane sections & ample sections acting as $\id\to\mathsf R$; noncommutative divisors & \cite{LZ26a,Ma26} \\
\bottomrule
\end{tabularx}
\vspace{2pt}
\caption{Methods for categorical Torelli theorems and the structures they need.}
\label{tab:methods}
\end{table}

\section{Phantom categories}\label{sec:phantoms}

\subsection{Definitions}\label{subsec:phantom-def}

Let $\cD$ be $\Db(X)$ or the equivariant derived category $\DbG(X)$ of a smooth projective variety with an action of a finite group $G$. An exceptional collection $(E_1,\dots,E_d)$ in $\cD$ gives semiorthogonal decompositions
\[
\cD=\langle E^\perp,\ E_1,\dots,E_d\rangle=\langle E_1,\dots,E_d,\ {}^\perp E\rangle ,
\]
and the two orthogonals are equivalent by mutation (\cref{sec:framework}). The Grothendieck group and Hochschild homology are additive for semiorthogonal decompositions \cite{Kuz09HH}, and an exceptional object contributes $\Z$ to $\Kz$ and $\C$, in degree zero, to $\HH_*$.

\begin{definition}\label{def:phantom}
Let $\cA$ be a nonzero admissible subcategory of $\Db(X)$ or $\DbG(X)$, with $X$ smooth and projective.
\begin{enumerate}
\item $\cA$ is an \emph{$H$-phantom} if $\HH_*(\cA)=0$ \cite{GKMS13}.
\item $\cA$ is a \emph{quasiphantom} if $\HH_*(\cA)=0$ and $\Kz(\cA)$ is finite \cite{GO13}.
\item $\cA$ is a \emph{phantom} if $\HH_*(\cA)=0$ and $\Kz(\cA)=0$ \cite{GO13}.
\item $\cA$ is a \emph{universal phantom} if $\Kz(\cA\boxtimes\Db(Y))=0$ for every smooth projective variety $Y$ \cite{GO13}.
\end{enumerate}
\end{definition}

The $K$-motive of a universal phantom vanishes, and so does every additive invariant of it in the sense of Tabuada \cite{Tab05,GO13}.

\subsection{Why surfaces with \texorpdfstring{$p_g=q=0$}{pg=q=0}}\label{subsec:pg0}

Let $X$ be a smooth projective surface with $p_g=q=0$. Then every line bundle $L$ is exceptional, since $\RHom(L,L)=H^*(X,\cO_X)=\C$. The Hodge numbers $h^{p,q}$ with $p\neq q$ vanish, so by the Hochschild--Kostant--Rosenberg isomorphism $\HH_*(X)$ is concentrated in degree zero, of dimension $\sum_p h^{p,p}=12-K_X^2$ by Noether's formula. Hence an exceptional collection has length at most $12-K_X^2$, and the orthogonal $\cA$ of a collection of maximal length satisfies $\HH_*(\cA)=0$. If moreover Bloch's conjecture $\CH_0(X)=\Z$ holds, as in all the examples below, the codimension filtration gives $\Kz(X)\cong\Z^2\oplus\Pic(X)$, and since $\Pic(X)\cong H^2(X,\Z)$,
\[
\Kz(\cA)\cong\Pic(X)_{\mathrm{tors}}\cong H_1(X,\Z).
\]
So the orthogonal is a quasiphantom unless the collection is full, and a phantom when $X$ is simply connected. Fullness is excluded when $H_1(X,\Z)\neq0$; in general one can use Kuznetsov's height criteria \cite{Kuz15}, as for Barlow surfaces in \cite{BBKS15}. In our results the nonvanishing of the orthogonal also follows from the reconstruction argument.

\subsection{Known constructions}\label{subsec:examples}

\Cref{tab:phantoms} lists the constructions most relevant to us. Phantoms were long expected not to exist on varieties with a full exceptional collection \cite[Conj.~1.10]{Kuz14}. Efimov realized every universal phantom on an iterated projective bundle \cite{Efi20}, and Krah found one on the blowup of $\PP^2$ in ten general points \cite{Kra24}; del Pezzo surfaces carry none \cite{Pir23}, and further non-existence results are in \cite{BK24,MXY25}. Deciding whether two phantoms are equivalent is subtle: those of \cite{KKLLMMPRV25,MXY26} are distinguished by their Hochschild cohomology. Explicit objects in quasiphantoms and phantoms were constructed in \cite{BGvBS13,Mat25}.

\begin{table}[ht]
\centering
\small
\renewcommand{\arraystretch}{1.12}
\begin{tabularx}{\textwidth}{>{\raggedright\arraybackslash}p{4.4cm} c >{\raggedright\arraybackslash}X >{\raggedright\arraybackslash}p{3.2cm}}
\toprule
Variety & $K^2$ & Orthogonal of the collection & References \\
\midrule
classical Godeaux surface & $1$ & quasiphantom, $\Kz=\Z/5$ & \cite{BGvBS13} \\
primary Burniat surfaces & $6$ & quasiphantoms, $\Kz=(\Z/2)^6$; constant exceptional part over the $4$-dimensional family & \cite{AO13} \\
Beauville and other surfaces isogenous to a higher product; further surfaces with $p_g=0$ & $3$--$8$ & quasiphantoms & \cite{GS13,Lee15,Cou15} \\
products of surfaces with quasiphantoms of coprime torsion & -- & universal phantoms & \cite{GO13} \\
determinantal Barlow surfaces & $1$ & phantoms (near special points) & \cite{BBKS15} \\
\ \ \ \ every surface of the ordinary locus & $1$ & phantoms & \cref{thm:D} \\
fake projective planes & $9$ & $H$-phantoms (triples of line bundles) & \cite{GKMS15,GKMS13,Fak15,Keu14,LY21} \\
Keum's fake projective planes, equivariant & $9$ & phantoms in $\DbG(S)$ & \cite{GKMS13} \\
$\PP^2$ blown up in $10$ general points & $-1$ & universal phantom & \cite{Kra24} \\
$\PP^2$ blown up in $11$ points; $\mathbf F_2$ blown up in $9$ points & & phantoms & \cite{KKLLMMPRV25,MXY25} \\
$\PP^2$ blown up in $10$ points & $-1$ & infinitely many pairwise inequivalent universal phantoms & \cite{MXY26} \\
\bottomrule
\end{tabularx}
\vspace{2pt}
\caption{Some constructions of phantoms and quasiphantoms.}
\label{tab:phantoms}
\end{table}

\subsection{Phantoms are invisible to the usual invariants}\label{subsec:invisible}

\begin{lemma}\label{lem:noclasses}
Let $\cA\subset\Db(X)$ be an admissible subcategory with $\Kz(\cA)$ torsion. Then every object of $\cA$ has torsion class in $\Kz(X)$ and vanishing Chern character. In particular $\cA$ contains no nonzero coherent sheaf and no object of nonzero rank.
\end{lemma}

\begin{proof}
The class of every object of $\cA$ is the image of a torsion class under $\Kz(\cA)\to\Kz(X)$, so its Chern character in $H^*(X,\Q)$ vanishes. A nonzero coherent sheaf has nonzero Chern character, since its leading term is a positive multiple of the class of a component of its support of maximal dimension.
\end{proof}

\begin{lemma}\label{lem:nostab}
A nonzero triangulated category $\cA$ with $\Kz(\cA)$ torsion admits no Bridgeland stability condition.
\end{lemma}

\begin{proof}
The central charge of a stability condition $(Z,\mathcal P)$ is a homomorphism $Z\colon\Kz(\cA)\to\C$, possibly factoring through a quotient lattice, so $Z=0$. But the Harder--Narasimhan filtration of a nonzero object has a nonzero semistable factor $E\in\mathcal P(\phi)$, and then $Z(E)\in\RR_{>0}e^{i\pi\phi}$ is nonzero.
\end{proof}

Hochschild \emph{cohomology} need not vanish. It distinguishes some phantoms \cite{KKLLMMPRV25,MXY26}, and for the Burniat quasiphantoms it recovers the first-order deformations of the surface \cite{Kuz15}, but it is an infinitesimal invariant.

\section{Why reconstruction from phantoms is difficult}\label{sec:difficulty}

Let $X$ be a surface of general type with $p_g=q=0$, $E$ an exceptional collection of maximal length and $\cA=E^\perp$ a phantom or quasiphantom. We are given only an abstract equivalence $\Phi\colon\cA\xrightarrow{\ \sim\ }\cA'$ with the corresponding category on another surface $X'$. None of the methods of \cref{sec:literature} applies.

\subsection{Hodge theory and stability conditions}
Since $\HH_*(\cA)=0$ and the topological $K$-theory of $\cA$ is torsion, every Hodge structure built from $\cA$ vanishes, and the Hodge structure of $X$ itself is constant in moduli. By \cref{lem:nostab} there are no stability conditions, hence no moduli spaces of stable objects, and the numerical Grothendieck group is zero. Methods I and II therefore have nothing to work with.

\subsection{Jacobian rings, section rings and hyperplane sections}
Our surfaces are not hypersurfaces: there is no ambient $\cO(1)$ inducing a rotation functor on $\cA$, and no Jacobian ring. The Hochschild--Serre algebra is computed in \cite{LZ23,LRZ24} through matrix factorizations of the defining equation, a model that a phantom does not have, and its components $\mathrm{HS}^{*,1}$ are, up to regrading, the Hochschild homology of $\cA$ \cite{Kuz09HH}, which vanishes. The section-ring and hyperplane-section methods of \cite{LZ26a} use sections of an ample line bundle $H$ with $\omega_X^{-1}\cong H^{\otimes r}$, acting as natural transformations $\id\to\mathsf R^m$. On a surface of general type $\omega_X^{-1}$ has no sections, while the sections of $\omega_X^m$ live on the opposite ray $\Hom(\id,\Tf^{-m})$. The kernel estimate of \cite[Prop.~3.2]{LZ26a} rests on Kodaira vanishing for a Fano polarization and controls only the degrees $m\le n-1$, whereas $\Proj$ of a canonical ring needs all high degrees. Hochschild cohomology survives, but it gives first-order information only.

\subsection{The equivalence need not extend}
Method IV would extend $\Phi$ to $\Db(X)\simeq\Db(X')$ and conclude by Bondal--Orlov. But the collections on $X$ and $X'$ are chosen independently, and in \cref{thm:A} they may have different lengths; $\Phi$ need not respect the embeddings, be of Fourier--Mukai type or lift to enhancements; the gluing functor $\langle E\rangle\to\cA$ is not intrinsic to $\cA$; and no classification of special objects in a phantom is available.

\subsection{Phantoms contain no point objects and no line bundles}
By \cref{lem:noclasses}, $\cA$ contains no sheaves and no objects of nonzero rank, so the Bondal--Orlov characterizations of points and line bundles have nothing to detect. The Serre functor of $\cA$ is not a twist followed by a shift: $\SSf_\cA^{-1}=\Pj\circ\SSf_X^{-1}$ involves the whole collection (\cref{lem:Tserre}).

\subsection{A non-ample canonical class}
For a determinantal Barlow surface $S$ the canonical model $Y$ has four ordinary double points, resolved by four $(-2)$-curves on $S$. Three further problems arise.
\begin{enumerate}[label=(\alph*)]
\item Some groups $\Ext^1(L_i,L_j(-a))$ with $a\ge1$ are nonzero, so condition \eqref{eq:cond2} of \cref{sec:results}, which drives the canonically polarized case, fails. We control these \emph{degree-one arrows} in \cref{sec:arrows}.
\item The highest cohomology of the relevant complexes on $Y$ may be supported at the nodes, where different line bundles have different degrees on the exceptional curves. This requires a computation over the skew group algebra $\C[[x_1,x_2]]\rtimes\mu_2$ (\cref{sec:nodes}).
\item Exceptionality of the collection of \cite{BBKS15} is known near special surfaces only; openness does not extend it to the whole family. We construct exceptional collections on every surface of the ordinary locus in \cref{sec:collections}.
\end{enumerate}

Our arguments use only composition, shifts and the Serre functor, which every equivalence preserves; \cref{subsec:strategy} explains how the obstacles are overcome.

\section{Main results}\label{sec:results}

Let $X$ be a minimal surface of general type and $f\colon X\to Y$ its canonical model, so that $\omega_X=f^*\omega_Y$ with $\omega_Y$ ample. We distinguish two types.
\begin{itemize}
\item[\textbf{Type I.}] $\omega_X$ is ample, as for primary Burniat surfaces and fake projective planes. Our results for this type hold for canonically polarized varieties of any dimension $n\ge2$, possibly with a finite group action.
\item[\textbf{Type II.}] $\omega_X$ is nef and big but not ample, so $f$ contracts $(-2)$-curves. This holds for determinantal Barlow surfaces, whose canonical models have four ordinary double points.
\end{itemize}

\subsection{Canonically polarized varieties}\label{subsec:resultsI}

\begin{setting}\label{set:polarized}
Let $X$ be a smooth connected projective variety of dimension $n\ge2$ with $\omega_X$ ample, and let $G$ be a finite group acting faithfully on $X$ (possibly $G=1$). Let $E=(E_1,\dots,E_d)$, $d\ge1$, be an exceptional collection in $\Db(X)$ of $G$-linearized vector bundles such that
\begin{align}
\Hom(E_i,E_j)&=0 && (i<j), \label{eq:cond1}\\
\Ext^q\bigl(E_i,E_j(-a)\bigr)&=0 && (a\ge1,\ i,j \text{ arbitrary},\ q=0,1). \label{eq:cond2}
\end{align}
If $G\neq1$, assume moreover that for all $x,y\in X$ one can replace $y$ by a point of its $G$-orbit so that
\begin{equation}\label{eq:cond3}
H=G_x\cap G_y \text{ is cyclic and acts faithfully on at least one of the fibres } (\omega_X)_x,\ (\omega_X)_y .
\end{equation}
Put
\[
\cA=\cA(X,E,G)=\bigl\langle E_i\otimes V\ :\ 1\le i\le d,\ V\in\Irr G\bigr\rangle^{\perp}\subset\DbG(X),
\]
which is $E^\perp\subset\Db(X)$ when $G=1$.
\end{setting}

Condition \eqref{eq:cond1} excludes forward morphisms in the collection, and \eqref{eq:cond2} excludes morphisms and first extensions to negative canonical twists. In our applications both follow from Kodaira or Kawamata--Viehweg vanishing (\cref{sec:applications}).

\begin{mainthm}[Reconstruction criterion]\label{thm:A}
Let $(X,E,G)$ and $(X',E',G')$ be as in \cref{set:polarized}, and suppose there is an equivalence $\cA(X,E,G)\simeq\cA(X',E',G')$. Then $\dim X=\dim X'$, and for every positive common multiple $q$ of $|G|$ and $|G'|$ there is an isomorphism of graded algebras, in all sufficiently high degrees,
\[
\bigoplus_{m\ge N}H^0\bigl(X,\omega_X^{qm}\bigr)^G\;\cong\;\bigoplus_{m\ge N}H^0\bigl(X',\omega_{X'}^{qm}\bigr)^{G'} .
\]
Consequently $X/G\cong X'/G'$; in particular $X\cong X'$ when $G$ and $G'$ are trivial. The two collections may have different lengths, and the equivalence need not respect any object, group action or embedding.
\end{mainthm}

\emph{The proof is given in \cref{sec:proofA}.}

On a primary Burniat surface, Alexeev and Orlov constructed two exceptional collections $\Upsilon$, $\Upsilon'$ of six line bundles; the categories they generate are constant over the $4$-dimensional family, and the orthogonals are quasiphantoms with $\Kz=(\Z/2)^6$ \cite[Table~2, Thm.~4.12]{AO13}. On fake projective planes, Lai and Yeung construct exceptional triples on thirty of them \cite{LY21}, and their orthogonals are $H$-phantoms.

\begin{mainthm}[Burniat surfaces and fake projective planes]\label{thm:B}
\leavevmode
\begin{enumerate}
\item Let $X$ and $X'$ be primary Burniat surfaces, with either Alexeev--Orlov collection chosen independently on each. If the two quasiphantoms are equivalent, then $X\cong X'$.
\item Let $S$ and $S'$ be fake projective planes with exceptional collections of line bundles of length $1\le d\le 3$, in particular exceptional triples. If the orthogonals are equivalent, then $S\cong S'$.
\end{enumerate}
\end{mainthm}

\emph{The proof is given in \cref{subsec:burniat,subsec:fpp}.}

In particular, non-isomorphic primary Burniat surfaces give inequivalent quasiphantoms, although the exceptional parts of their derived categories are equivalent.

Let $S$ be one of the six fake projective planes with automorphism group $G_{21}=C_7\rtimes C_3$ (Keum's fake projective planes), and $L$ the unique cube root of $\omega_S$. For $G=C_7$ or $G=G_{21}$ put
\[
\mathcal P(S,G)=\bigl\langle L^{-i}\otimes V\ :\ 0\le i\le2,\ V\in\Irr(G)\bigr\rangle^\perp\subset\DbG(S),
\]
with the linearizations of \cite[Thm.~1.2, (3.4) and Appendix]{GKMS13}.

\begin{mainthm}[Equivariant phantoms]\label{thm:C}
An equivalence $\mathcal P(S,G)\simeq\mathcal P(S',G')$ implies an isomorphism of the covers $S\to S/G$ and $S'\to S'/G'$, up to an isomorphism of deck groups. In particular, the eight phantoms obtained from the two classes of \cite[Prop.~3.10]{GKMS13}, their complex conjugates and the two choices of $G$ are pairwise inequivalent.
\end{mainthm}

\emph{The proof is given in \cref{subsec:keum}.}

\subsection{Determinantal Barlow surfaces}\label{subsec:resultsII}

Barlow constructed the first simply connected surface of general type with $p_g=0$ \cite{Bar85}. It belongs to the two-dimensional family of \emph{determinantal Barlow surfaces}, the minimal resolutions of quotients of canonical double covers of dihedrally symmetric determinantal quintics in $\PP^3$ \cite{Cat81,Lee01,BBKS15}; see \cref{sec:barlowgeom}. We work on the \emph{ordinary locus}, where the quintic has exactly twenty ordinary double points and no other singularities, its canonical double cover is smooth, the order-five action is free, and the twisted dihedral quotient has four ordinary double points. Then $K_S^2=1$, $p_g=q=0$, $\pi_1(S)=1$ and $\Pic(S)\cong\Z^9$, and the canonical model $Y$ has four ordinary double points.

\begin{mainthm}[Global categorical Torelli for Barlow phantoms]\label{thm:D}
\leavevmode
\begin{enumerate}
\item Every Barlow surface $S$ in the ordinary locus admits a semiorthogonal decomposition
\[
\Db(S)=\langle\cA_S,\ L_1,\dots,L_{11}\rangle,
\]
where the $L_i$ are line bundles forming an exceptional collection and $\cA_S$ is a phantom.
\item Let $S,S'$ be two such surfaces, with the collections chosen independently as in \cref{sec:collections}. If $\cA_S\simeq\cA_{S'}$, then $S\cong S'$.
\item The same holds if, on either surface, one uses instead any parallel transport, within the ordinary determinantal family, of the collection of \cite[Prop.~4.22]{BBKS15}, provided it is exceptional on that surface.
\end{enumerate}
\end{mainthm}

\emph{The proof is given in \cref{sec:barlowproof}.}

Left orthogonals may be used equally. Since $\omega_S$ is not ample and \eqref{eq:cond2} can fail, \cref{thm:A} does not apply.

\subsection{The Serre-orbit algebra and the Hochschild--Serre algebra}\label{subsec:HSorbit}

Let $\cA$ be one of our categories, of dimension $n$, and put $\Tf=\SSf_\cA^{-1}[n]$. The Hochschild--Serre algebra \cite{BFK23,LZ23,LZ23b} contains two distinguished rays,
\[
\mathrm{HS}^{mn,-m}(\cA)=\Hom\bigl(\id_\cA,\Tf^{m}\bigr),\qquad \mathrm{HS}^{-mn,m}(\cA)=\Hom\bigl(\id_\cA,\Tf^{-m}\bigr)\qquad(m\ge0).
\]
For a Fano variety and $\cA=\cO_X^\perp$, $\Tf$ is the rotation functor of \cite{LZ26a}. The anticanonical ring maps to the first ray by the comparison maps $\theta_m\colon H^0(X,\omega_X^{-m})\to\mathrm{HS}^{mn,-m}(\cA)$, which compose multiplication by a section with the units of the projection; they form a ring homomorphism, bijective for $m\le n-2$ \cite[Lemma~A.2, Prop.~3.2]{LZ26a}, and recover the low-degree equations of pluri-anticanonical embeddings. For a variety of general type the canonical ring lies on the second ray: the \emph{diagonal Hochschild--Serre algebra}
\[
\mathrm{HS}^\Delta(\cA)=\bigoplus_{m\ge0}\Hom\bigl(\id_\cA,\Tf^{-m}\bigr)
\]
is the canonical ring when $\cA=\Db(X)$ \cite[\S3.1.1]{LZ23}, \cite{BFK23}; compare the orbifold canonical ring found in \cite{LRaZ26}. Our method differs from that of \cite{LZ26a} in three ways, summarized in \cref{tab:HSorbit}.

\emph{We replace natural transformations of the identity by morphisms along the orbit of a single object.} The Serre-orbit algebra $R(F)=\bigoplus_m\Hom(\Tf^mF,F)$, with product $a\cdot b=a\circ\Tf^mb$, is a pointwise version of $\mathrm{HS}^\Delta(\cA)$: the evaluation $\varphi\mapsto\Tf^m(\varphi_F)$ is a homomorphism $\mathrm{ev}_F\colon\mathrm{HS}^\Delta(\cA)\to R(F)$ mapping the $\Tf$-invariant part into the centre, and for $\cA=\Db(X)$ and $F=\cO_X$ it is the isomorphism behind the Bondal--Orlov reconstruction (\cref{prop:HSeval}). Since $R(F)\cong R(\Phi F)$ for every equivalence $\Phi$, by uniqueness of Serre functors, no model of the phantom and no enhancement is needed.

\emph{We compare in the opposite direction, restricting from the Serre-orbit algebra to sections of sheaves.} The construction of $\theta_m$ uses the units $\id\to\Pj$ and does not transpose to the canonical ray. We reverse the arrow. The units of the successive projections give natural maps $\sigma_t\colon G\otimes\omega_X^{-t}\to\Tf^tG$. For $A=\Tf^rF$, $B=\Tf^{-s}F$ and $k=r+s$, restriction along $\sigma_{m-k}$ maps
\[
R(F)_m\cong\Hom\bigl(\Tf^{m-k}A,B\bigr)\longrightarrow\Hom\bigl(A\otimes\omega_X^{k-m},B\bigr)
\]
to sheaf-theoretic data (\cref{lem:orbitsurj}). For $F=\Pj M$, the projection of an auxiliary vector bundle, this is in high degrees a surjection with nilpotent kernel onto the section algebra of $\cEnd(M)$ over the canonical ring (\cref{lem:twoprojections}). If $\mathcal N$ is the largest nilpotent graded ideal of $R(F)_{\ge N}$, then
\[
Z\bigl(R(F)_{\ge N}/\mathcal N\bigr)\cong\bigoplus_{m\ge N}H^0\bigl(X,\omega_X^{m}\bigr)\qquad(N\gg0)
\]
(\cref{cor:centre,rem:centre}); in the equivariant case one takes invariants and degrees divisible by $|G|$.

\emph{Our bounds work in all high degrees and also control the unknown object on the second variety.} The kernel estimate of \cite{LZ26a} controls $m\le n-1$, which suffices for equations of low degree; $\Proj$ of a canonical ring needs all high degrees. Our bounds on evaluation chains (\cref{prop:polbound,prop:barlowbound}) become effective precisely for large twists, where Serre vanishing on the canonical model takes over. On the second variety, the Hochschild--Serre algebras are identified by the isomorphisms $\Phi_*$ of \cite[Thm.~3.4]{LZ23}, available here by \cite[Rem.~1.7]{LZ26a}; for the Serre-orbit algebra we must instead control the unknown object $\Phi F$, which is the role of the orbit bound and of \cref{lem:algebra}.

\begin{table}[ht]
\centering
\small
\renewcommand{\arraystretch}{1.12}
\begin{tabularx}{\textwidth}{>{\raggedright\arraybackslash}p{2.4cm} >{\raggedright\arraybackslash}X >{\raggedright\arraybackslash}X}
\toprule
 & Hochschild--Serre algebra of $\cO_X^\perp$, Fano $X$ \cite[App.~A]{LZ26a} & Serre-orbit algebra, phantoms on surfaces of general type \\
\midrule
Algebra & $\bigoplus_m\Hom(\id,\mathsf R^{qm})=\bigoplus_m\mathrm{HS}^{qmn,-qm}(\cO_X^\perp)$ & $R(F)=\bigoplus_m\Hom(\Tf^mF,F)$; receives $\bigoplus_m\Hom(\id,\Tf^{-m})$ \\
Attached to & the category & one object $F=\Pj M$ \\
Ring recovered & anticanonical ring & canonical ring \\
Comparison map & $\theta_m$, from sections to the category & restriction along $\sigma_t$, from $R(F)$ onto sections, nilpotent kernel \\
Degrees & $m\le n-1$ (kernel estimate) & all $m\gg0$ (evaluation chains, Serre vanishing) \\
Key computation & cube of mutation kernels; Kodaira vanishing & evaluation chains; two projections of $M$ \\
Second variety & $\Phi_*$ identifies the algebras & orbit bound for the unknown $\Phi F$ \\
Final step & low-degree equations; $\Proj$ & centre modulo nilpotents; $\Proj$ \\
\bottomrule
\end{tabularx}
\vspace{2pt}
\caption{The Hochschild--Serre approach of \cite[Appendix~A]{LZ26a} and the Serre-orbit algebra.}
\label{tab:HSorbit}
\end{table}

\subsection{Strategy of the proofs}\label{subsec:strategy}

We ignore the group action and the difference between $X$ and its canonical model, and let $\cA=E^\perp\subset\Db(X)$.

\emph{Step 0: We construct a functor on $\cA$ that every equivalence preserves and that plays the role of twisting by $\omega_X^{-1}$.} Let $\Pj\colon\Db(X)\to\cA$ be the left adjoint of the inclusion and $\Tf=\Pj\circ(-\otimes\omega_X^{-1})$: twist by $\omega_X^{-1}$, then project back to $\cA$. It plays the role of $-\otimes\omega_X^{-1}$ in the Bondal--Orlov reconstruction. On $\cA$, $\Tf\cong\SSf_\cA^{-1}[n]$, with inverse $F\mapsto(\Rj F)\otimes\omega_X$, where $\Rj$ is the right projection onto ${}^\perp E$ (\cref{lem:Tserre}). Hence an equivalence $\Phi\colon\cA\simeq\cA'$ intertwines $\Tf$ and $\Tf'$ once $n=n'$, and $R(F)\cong R(\Phi F)$ (\cref{lem:intrinsic}). The dimension is read off from the growth of $\topd\RHom(\SSf_\cA^{-m}F,F')$.

\emph{Step 1: We write $\Tf^tA$ as the twist $A(-t)$ plus correction terms, and bound the corrections.} The object $\Tf^tA$ is obtained from $A(-t)$ by $t$ projections, each a sequence of cones of evaluation maps $\RHom(E_i,-)\otimes E_i\to(-)$. The cone of the natural map $\sigma_t\colon A(-t)\to\Tf^tA$ is filtered by terms indexed by \emph{evaluation chains} \eqref{eq:chainterm}. After applying $\RHom(-,B)$, the length-zero piece is $R\Gamma(X,A^\vee\otimes B\otimes\omega_X^{t})$, which for large $t$ consists of the sections of $\cHom(A,B)\otimes\omega_X^t$. Longer chains are corrections, whose degrees are bounded by \eqref{eq:cond1}--\eqref{eq:cond2}, or by the analysis of degree-one arrows for Barlow surfaces, in terms of two numbers $u,v$ measuring the highest cohomology of the objects involved.

\emph{Step 2: We construct a test object whose Serre-orbit algebra maps onto a matrix algebra over the canonical ring.} For $b\gg a\gg0$, let $M$ be the kernel of a general surjection from $\cO_X(a)^{\oplus(n+1)}$ onto $\cO_X(b)$, and put $A=\Pj M$ and $B=(\Rj M)(1)=\Tf^{-1}A$. The units of the two adjunctions give a natural map
\[
\eta\colon\ B=(\Rj M)(1)\xrightarrow{\ \alpha\ }M(1)\xrightarrow{\ \beta\ }(\Pj M)(1)=A(1),
\]
where $\alpha$ has local sections and $\beta$ local retractions. Hence the sheaf of algebras $\cHom(A(1),B)$, with product $(z,z')\mapsto z\eta z'$, maps onto $\cEnd(M)$ with nilpotent kernel: the factorization through $M$ produces a matrix algebra, although $A$ and $B$ have rank zero. For this $M$ the corrections are negligible, and $R(\Pj M)_{\ge N}$ maps onto $\bigoplus_{m\ge N}H^0(X,\cEnd(M)\otimes\omega_X^m)$ with nilpotent kernel.

\emph{Step 3: We show that the image of the test object on the second surface has the same property, up to nilpotents.} The image $F'=\Phi(\Pj M)$ is an unknown object, but the vanishing $\Ext^{>0}(\Tf^mF',F')=0$ for $m\gg0$ is preserved. The \emph{orbit bound} (\cref{lem:orbitbound,lem:barlow-orbitbound}) shows that this vanishing forces $u+v\le n-1$ along the orbit of $F'$: otherwise sections of ample bundles would produce classes in $\Ext^{>0}(\Tf^mF',F')$ for infinitely many $m$. Then $R(F')_{\ge N}$ maps, with nilpotent kernel, onto the section algebra of a coherent algebra $\cB'$ on $X'$ whose generic product is composition through a fixed map.

\emph{Step 4: We compare the two descriptions of the Serre-orbit algebra and recover the canonical ring.} The algebra $R(F)\cong R(F')$ now has two descriptions modulo nilpotent ideals: sections of the prime algebra $\cEnd(M)$ on $X$, and sections of $\cB'$ on $X'$. \Cref{lem:algebra} uses primeness and the growth of dimensions to identify the centres, hence the canonical rings, in high degrees, and $\Proj$ gives $X\cong X'$, or $X/G\cong X'/G'$. For Keum's planes a fundamental group argument recovers the covers; for Barlow surfaces, uniqueness of minimal resolutions gives $S\cong S'$.

For Barlow surfaces Steps 1--3 are harder. Some groups $\Ext^1(L_i,L_j(-a))$ with $a\in\{1,2\}$ are nonzero; we order the collection so that these degree-one arrows go in one direction and a chain of them has total twist at most two (\cref{prop:arrows}). In the orbit bound the highest cohomology may sit at a node of $Y$, and a computation over $\C[[x_1,x_2]]\rtimes\mu_2$ (\cref{lem:node}) shows that a nonzero class of positive degree is still produced.

\mypart{Part I. Framework and Techniques}

\section{Mutations and the twisted inverse Serre functor}\label{sec:framework}

\subsection{The general setting}

The following setting covers all our applications.

\begin{setting}\label{set:general}
Let $X$ be a smooth connected projective variety of dimension $n\ge2$ such that $\omega_X$ is nef and big, and let $f\colon X\to Y$ be a birational morphism onto a normal projective variety with
\[
\omega_X=f^*\omega_Y,\qquad \omega_Y \text{ an ample line bundle},\qquad Rf_*\cO_X=\cO_Y .
\]
Let $G$ be a finite group acting faithfully on $X$, and assume that $G=1$ or $f=\id$. Let $E=(E_1,\dots,E_d)$ be an exceptional collection of $G$-linearized vector bundles in $\Db(X)$, and put
\[
\cA=\bigl\langle E_i\otimes V:\ 1\le i\le d,\ V\in\Irr G\bigr\rangle^\perp\subset\DbG(X).
\]
\end{setting}

When $\omega_X$ is ample we take $f=\id$; this is the situation of \cref{set:polarized} and Part II. For Barlow surfaces (Part III), $G=1$, $Y$ is the canonical model and $f$ contracts four $(-2)$-curves. We write $F(j)=F\otimes\omega_X^{j}$ on $X$, and similarly on $Y$. By the projection formula, $Rf_*(F(j))\cong(Rf_*F)(j)$. We write $\RHom$ for derived Hom on $X$ with its induced $G$-action, and $\RHom_G$ for the invariant part, which computes morphisms in $\DbG(X)$. Since taking invariants is exact in characteristic zero, all cohomological degree bounds may be checked after forgetting the group.

\subsection{Mutations and projections}

For an exceptional object $E$ we use the left and right mutations
\[
\LL_EF=\Cone\bigl(\RHom(E,F)\otimes E\to F\bigr),\qquad
\RR_EF=\fib\bigl(F\to\RHom(F,E)^*\otimes E\bigr).
\]
These formulas are $G$-equivariant when $E$ is linearized. If we decompose the representation $\RHom(E,F)$ into isotypical summands, we see that $\LL_E$ is the simultaneous mutation through all the objects $E\otimes V$ with $V\in\Irr G$. In particular, an object of $\DbG(X)$ lies in $\cA$ if and only if, after forgetting the equivariant structure, it is right orthogonal to every $E_i$. Put
\[
\Pj=\LL_{E_1}\LL_{E_2}\cdots\LL_{E_d},\qquad \Rj=\RR_{E_d}\cdots\RR_{E_2}\RR_{E_1},
\]
where the rightmost factor acts first.

\begin{lemma}\label{lem:projections}
\leavevmode
\begin{enumerate}
\item $\Pj$ takes values in $\cA=E^\perp$ and is left adjoint to the inclusion $\cA\into\DbG(X)$. For every $F$ the cone of the unit $F\to\Pj F$ lies in $\langle E\rangle$.
\item $\Rj$ takes values in ${}^\perp E$ and is right adjoint to the inclusion ${}^\perp E\into\DbG(X)$. For every $F$ the cone of the counit $\Rj F\to F$ lies in $\langle E\rangle$.
\item $\Pj$ and $\Rj$ restrict to mutually inverse equivalences between ${}^\perp E$ and $E^\perp$.
\item For every $M$, the counit $\Rj M\to M$ induces an isomorphism $\Pj\Rj M\cong\Pj M$.
\end{enumerate}
\end{lemma}

\begin{proof}
(1) $\LL_{E_d}F$ is right orthogonal to $E_d$ by construction. Since $\RHom(E_j,E_i)=0$ for $j>i$, applying $\LL_{E_i}$ with $i<j$ does not destroy orthogonality to $E_j$. Hence $\Pj F\in E^\perp$. The cone of $F\to\Pj F$ is built from shifts of the $E_i$, so $\Hom(\Pj F,A)=\Hom(F,A)$ for $A\in E^\perp$. Part (2) is dual. For (3) and (4), the cone of $\Rj M\to M$ lies in $\langle E\rangle$ and is therefore killed by $\Pj$; this gives (4), and (3) follows from (4) and its dual. See also \cite{BK89}.
\end{proof}

\begin{lemma}\label{lem:Tserre}
Define $\Tf=\Pj\circ(-1)$ on $\DbG(X)$, that is, $\Tf F=\Pj(F\otimes\omega_X^{-1})$. On $\cA$ there are isomorphisms
\begin{equation}\label{eq:T}
\Tf\cong\SSf_\cA^{-1}[n],\qquad \Tf^{-1}F\cong(\Rj F)(1).
\end{equation}
In particular $\Tf$ restricts to an autoequivalence of $\cA$.
\end{lemma}

\begin{proof}
The Serre functor of $\DbG(X)$ is $\SSf=(-)\otimes\omega_X[n]$. For $A,B\in\cA$,
\[
\Hom(\Pj\SSf^{-1}A,B)=\Hom(\SSf^{-1}A,B)=\Hom(B,A)^*,
\]
so $\Pj\circ\SSf^{-1}$ is the inverse Serre functor of $\cA$. That is, $\SSf_\cA^{-1}=\Tf[-n]$. For the second formula, let $F\in\cA$. Then $\Rj F\in{}^\perp E$, and Serre duality gives
\[
\Hom\bigl(E_i,(\Rj F)(1)[k]\bigr)=\Hom\bigl(\Rj F,E_i[n-k]\bigr)^*=0 ,
\]
so $(\Rj F)(1)\in\cA$. Moreover $\Tf((\Rj F)(1))=\Pj\Rj F\cong\Pj F=F$ by \cref{lem:projections}(4). Since $\Tf$ is an equivalence on $\cA$, $\Tf^{-1}F\cong(\Rj F)(1)$.
\end{proof}

\subsection{The Serre-orbit algebra}

\begin{definition}\label{def:orbitalgebra}
For an object $F$ of $\cA$ the \emph{Serre-orbit algebra} is the graded algebra
\[
R(F)=\bigoplus_{m\ge0}R(F)_m,\qquad R(F)_m=\Hom_G(\Tf^mF,F),\qquad ab=a\circ\Tf^m b\quad (a\in R(F)_m).
\]
For $N\ge 1$ we write $R(F)_{\ge N}$ for the tail $\bigoplus_{m\ge N}R(F)_m$, a graded algebra without unit.
\end{definition}

\begin{lemma}\label{lem:intrinsic}
Let $\Phi\colon\cA\to\cA'$ be an exact $\C$-linear equivalence between two categories as in \cref{set:general}, of dimensions $n$ and $n'$. Then $\Phi\circ\SSf_\cA\cong\SSf_{\cA'}\circ\Phi$. If $n=n'$, then for every $F\in\cA$ there is an isomorphism of graded algebras $R(F)\cong R(\Phi F)$.
\end{lemma}

\begin{proof}
The first statement is the uniqueness of Serre functors \cite{BK89}. If $n=n'$, it gives an isomorphism $\theta\colon\Tf'\Phi\cong\Phi\Tf$. Its iterates $\theta_m\colon(\Tf')^m\Phi\cong\Phi\Tf^m$ satisfy $\theta_{m+l}=(\theta_m\Tf^l)\circ((\Tf')^m\theta_l)$. Define $R(F)_m\to R(\Phi F)_m$ by $a\mapsto\Phi(a)\circ\theta_m(F)$. For $a\in R(F)_m$ and $b\in R(F)_l$, naturality of $\theta_m$ with respect to $b\colon\Tf^lF\to F$ gives $\Phi(\Tf^m b)\circ\theta_m(\Tf^lF)=\theta_m(F)\circ(\Tf')^m\Phi(b)$. Hence
\[
\Phi(a\circ\Tf^mb)\circ\theta_{m+l}(F)=\bigl(\Phi(a)\circ\theta_m(F)\bigr)\circ(\Tf')^m\bigl(\Phi(b)\circ\theta_l(F)\bigr),
\]
which is the product of the images. The map is bijective because $\Phi$ is fully faithful.
\end{proof}

\subsection{Relation with the Hochschild--Serre algebra}\label{subsec:HSpartI}

We make precise the relation described in \cref{subsec:HSorbit}. To simplify notation we treat $\Tf$ as an automorphism of $\cA$, suppressing the canonical isomorphisms $\Tf^{a}\Tf^{b}\cong\Tf^{a+b}$ given by a fixed adjoint quasi-inverse.

\begin{definition}\label{def:HSdiag}
Equip $\cA$ with its standard dg enhancement, so that $\Tf$ and its powers are given by dg bimodules. The \emph{diagonal Hochschild--Serre algebra} of $\cA$ is
\[
\mathrm{HS}^\Delta(\cA)=\bigoplus_{m\ge0}\mathrm{HS}^{-mn,m}(\cA)=\bigoplus_{m\ge0}\Hom\bigl(\id_\cA,\Tf^{-m}\bigr),
\]
where $\Hom$ denotes derived natural transformations, that is, morphisms of bimodules, as in \cite{LZ23}. For $\varphi$ of degree $m$ and $\psi$ of degree $l$ we use the product
\[
\varphi\cdot\psi=(\Tf^{-l}\varphi)\circ\psi\colon\ \id_\cA\to\Tf^{-l}\to\Tf^{-l}\Tf^{-m}=\Tf^{-(m+l)},
\]
which by the interchange law also equals $(\psi\Tf^{-m})\circ\varphi$. This is the product of \cite[Def.~3.3]{LZ23} and \cite[(A.2)]{LZ26a} with the two factors in the opposite order; with this convention the evaluation maps below are homomorphisms rather than anti-homomorphisms. We call $\varphi$ \emph{$\Tf$-invariant} if it is fixed by the conjugation action $\varphi\mapsto\Tf\varphi\Tf^{-1}$, so that $\varphi_{\Tf G}=\Tf(\varphi_G)$ for all objects $G$, and we write $\mathrm{HS}^\Delta(\cA)^{\Tf}$ for the subalgebra of $\Tf$-invariant elements. On this subalgebra the two orders of multiplication agree.
\end{definition}

Every derived natural transformation induces a natural transformation between the underlying exact functors, compatibly with both kinds of composition. The evaluation maps below only use these induced transformations.

\begin{proposition}\label{prop:HSeval}
For $F\in\cA$ and $\varphi\in\Hom(\id_\cA,\Tf^{-m})$ put
\[
\mathrm{ev}_F(\varphi)=\Tf^m(\varphi_F)\ \in\ \Hom\bigl(\Tf^mF,\Tf^m\Tf^{-m}F\bigr)=R(F)_m .
\]
\begin{enumerate}
\item $\mathrm{ev}_F\colon\mathrm{HS}^\Delta(\cA)\to R(F)$ is a homomorphism of graded algebras.
\item $\mathrm{ev}_F$ maps $\mathrm{HS}^\Delta(\cA)^{\Tf}$ into the centre of $R(F)$.
\item For $\cA=\Db(X)$ with $\omega_X$ ample (the case of the empty collection), $\mathrm{HS}^\Delta(\Db(X))$ is the canonical ring $\bigoplus_mH^0(X,\omega_X^m)$, acting by multiplication; every element is $\Tf$-invariant, and $\mathrm{ev}_{\cO_X}$ is an isomorphism onto $R(\cO_X)$.
\end{enumerate}
\end{proposition}

\begin{proof}
(1) Let $\varphi$ have degree $m$ and $\psi$ degree $l$. Then
\[
\mathrm{ev}_F(\varphi)\cdot\mathrm{ev}_F(\psi)=\Tf^m(\varphi_F)\circ\Tf^{m+l}(\psi_F)=\Tf^{m+l}\bigl(\Tf^{-l}(\varphi_F)\circ\psi_F\bigr)=\mathrm{ev}_F(\varphi\cdot\psi).
\]

(2) Let $\varphi$ be $\Tf$-invariant of degree $m$, and let $b\in R(F)_l$, so $b\colon\Tf^lF\to F$. Naturality of $\varphi$ with respect to $b$ gives $\varphi_F\circ b=\Tf^{-m}(b)\circ\varphi_{\Tf^lF}$. Applying $\Tf^m$ and using invariance,
\[
\mathrm{ev}_F(\varphi)\cdot b=\Tf^m(\varphi_F\circ b)=b\circ\Tf^m(\varphi_{\Tf^lF})=b\circ\Tf^{l}\bigl(\Tf^m(\varphi_F)\bigr)=b\cdot\mathrm{ev}_F(\varphi).
\]

(3) Here $\Tf=-\otimes\omega_X^{-1}$, and the kernel of $\Tf^{-m}$ is $\Delta_*\omega_X^m$. By adjunction and the Hochschild--Kostant--Rosenberg isomorphism $L\Delta^*\Delta_*\cO_X\cong\bigoplus_p\Omega_X^p[p]$,
\[
\Hom_{X\times X}\bigl(\Delta_*\cO_X,\Delta_*\omega_X^m\bigr)=\Hom_X\Bigl(\textstyle\bigoplus_p\Omega^p_X[p],\omega_X^m\Bigr)=H^0\bigl(X,\omega_X^m\bigr),
\]
since $\Ext^{-p}(\Omega^p_X,\omega_X^m)=0$ for $p>0$; see also \cite[\S3.1.1]{LZ23}. A section $s$ corresponds to the transformation $\mu_s\colon\id\to-\otimes\omega_X^m$ given by multiplication by $s$. It commutes with twisting, so it is $\Tf$-invariant, and $\mu_s\cdot\mu_t=\mu_{st}$. Finally $\mathrm{ev}_{\cO_X}(\mu_s)$ is the map $s\colon\omega_X^{-m}\to\cO_X$, which is the element $s$ of $R(\cO_X)_m=\Hom(\omega_X^{-m},\cO_X)=H^0(X,\omega_X^m)$.
\end{proof}

In a phantom neither $\cO_X$ nor any object of nonzero rank is available. For the objects $F=\Pj M$ of \cref{prop:testobject,prop:barlowtest}, the conclusion of (3) survives in the form of \cref{cor:centre,rem:centre}.

\section{Expansion of iterated projections by evaluation chains}\label{sec:expansion}

\subsection{The comparison map}

For $M\in\DbG(X)$ and $t\ge0$, the units of the successive projections give a natural transformation
\[
\sigma^M_t\colon M(-t)\longrightarrow\Tf^tM,\qquad \sigma^M_0=\id ,
\]
defined inductively as the composite
\[
M(-t)\xrightarrow{\ \sigma^M_{t-1}(-1)\ }(\Tf^{t-1}M)(-1)\xrightarrow{\ \text{unit}\ }\Pj\bigl((\Tf^{t-1}M)(-1)\bigr)=\Tf^tM .
\]
These maps satisfy
\begin{equation}\label{eq:sigmacocycle}
\sigma^M_{i+j}=\sigma^{\Tf^jM}_i\circ\sigma^M_j(-i).
\end{equation}

\subsection{The evaluation filtration}

Represent each mutation by its two-term cone, either of complexes on the individual variety or of Fourier--Mukai kernels, and expand the resulting iterated convolution. In every factor we either keep the identity term or choose the evaluation term. We filter by the number $\ell$ of evaluation terms chosen. The cone maps send evaluation terms to identity terms, so the terms of length at most $\ell$ form a subcomplex. The subcomplex of length zero is $M(-t)$, and its inclusion is $\sigma^M_t$.

\begin{lemma}\label{lem:chains}
For $t\ge1$ and $\ell\ge1$, the graded pieces of length $\ell$ of this filtration of $\Tf^tM$ are direct sums of the terms
\begin{equation}\label{eq:chainterm}
\RHom\bigl(E_{i_1},M(-j_1)\bigr)\otimes\bigotimes_{\nu=2}^{\ell}\RHom\bigl(E_{i_\nu},E_{i_{\nu-1}}(-j_\nu)\bigr)\otimes E_{i_\ell}(-b)\,[\ell],
\end{equation}
where $j_1\ge1$, the remaining $j_\nu$ and $b$ are nonnegative, $\sum_\nu j_\nu+b=t$, and a gap $j_\nu=0$ with $\nu\ge2$ requires $i_\nu<i_{\nu-1}$.
\end{lemma}

\begin{proof}
This follows by induction on $t$. The functor $\Tf$ twists by $\omega_X^{-1}$ and then mutates successively through $E_d,E_{d-1},\dots,E_1$. Each choice of an evaluation term replaces the current bundle by some $E_{i_\nu}$, tensored with the Hom space from $E_{i_\nu}$ to the previous bundle, and shifts by $[1]$. The integer $j_\nu$ counts the twists between two consecutive evaluations, and $b$ the twists after the last one. The first evaluation can only occur after at least one twist, so $j_1\ge1$. Within a single projection the mutations occur in the order $E_d,\dots,E_1$, so two consecutive evaluations with no twist between them have decreasing indices.
\end{proof}

We call a sequence $(i_1,j_1;\dots;i_\ell,j_\ell;b)$ as in \cref{lem:chains} an \emph{evaluation chain} of length $\ell$ and total twist $t$.

\subsection{Computing morphisms along a Serre orbit}\label{subsec:counting}

Let $F,F'\in\cA$. Fix $r,s\ge0$, put $A=\Tf^rF$ and $B=\Tf^{-s}F'$, and let $m>r+s$ and $t=m-r-s$. Since $\Tf$ is an autoequivalence of $\cA$,
\begin{equation}\label{eq:shiftorbit}
\RHom_G(\Tf^mF,F')\cong\RHom_G(\Tf^tA,B).
\end{equation}
We compute the right-hand side by applying $\RHom_G(-,B)$ to the evaluation filtration of $\Tf^tA$. This gives a spectral sequence whose $E_1$ page consists of the following.
\begin{itemize}
\item \emph{Length zero:} $\RHom_G(A(-t),B)=R\Gamma\bigl(Y,Rf_*(A^\vee\otimes^{L}B)(t)\bigr)^G$, by the projection formula.
\item \emph{Length $\ell\ge1$:} the complexes $\RHom_G(\text{term \eqref{eq:chainterm}},B)$. Those with $b=0$ vanish, since $B\in\cA$ is right orthogonal to every $E_i$.
\end{itemize}
The differentials of the spectral sequence increase the length and raise the total degree by one. In particular, the only differential that can enter length one comes from length zero.

The correction terms of positive length are controlled by two numbers, $u(B)$ and $v(A)$, which measure the highest cohomology of $B$ and of $A^\vee$ against the bundles $E_i$. Their precise definitions depend on the case: see \cref{subsec:polar-uv} for Part II and \cref{sec:barlowmutation} for Part III.

\section{The Serre-orbit algebra and the two projections}\label{sec:orbitalgebra}

Let $F\in\cA$, fix $r,s\ge0$, and put $k=r+s$, $A=\Tf^rF$, $B=\Tf^{-s}F$, so that $A=\Tf^kB$. Set
\[
U=A(k),\qquad V=B,\qquad \eta=\sigma^B_k(k)\colon V\longrightarrow U .
\]
Let $\cB=H^0\bigl(Rf_*\RcHom(U,V)\bigr)$, a coherent $G$-equivariant sheaf on $Y$. Over an affine open subset $W\subset Y$ its sections are $\Hom_{f^{-1}W}(U,V)$. We make $\cB$ into a sheaf of algebras, possibly without identity, by the product
\[
a\cdot b=a\circ\eta\circ b\qquad(a,b\in\Hom_{f^{-1}W}(U,V)).
\]
This is ordinary relative composition, taken through $\eta$.

\begin{lemma}\label{lem:orbitsurj}
Suppose that for all $t\gg0$, every term of positive length in the expansion of $\RHom_G(\Tf^tA,B)$ has $\topd\le0$. Then there is a surjection of graded algebras
\[
R(F)_{\ge N}\ \onto\ \bigoplus_{m\ge N}H^0\bigl(Y,\cB(m)\bigr)^G\qquad(N\gg0).
\]
If moreover every term of length at least $h$ has $\topd<0$, then the kernel of this surjection has $h$-th power zero.
\end{lemma}

\begin{proof}
\emph{Step 1: We define the map by restricting a morphism to the leading term $A(k-m)$.} For $a\in R(F)_m$ with $m>k$, restrict along the length-zero term and twist:
\[
a_0=(\Tf^{-s}a)\circ\sigma^A_{m-k}\colon A(k-m)\to B,\qquad \hat a=a_0(m)\colon U\to V(m).
\]
Here $\Tf^{-s}a$ is a morphism $\Tf^{m-k}A=\Tf^{m-s}F\to\Tf^{-s}F=B$.

\emph{Step 2: We show that the map is surjective in high degrees.} The cone of $\sigma^A_{m-k}$ is filtered by the terms of positive length. By hypothesis these have no $\Ext^1$ to $B$, so restriction along $\sigma^A_{m-k}$ is surjective onto $\Hom_G(A(k-m),B)=\Hom_G(U,V(m))$. For $m\gg0$, Serre vanishing on $Y$ identifies this space with $H^0(Y,\cB(m))^G$.

\emph{Step 3: We show that the map is multiplicative.} Let $b\in R(F)_l$. Using naturality and the cocycle identity \eqref{eq:sigmacocycle}, split $\sigma^A_{m+l-k}$ at $l-k$, move $\Tf^m(\Tf^{-s}b)$ past $\sigma_m$, and then split $\sigma^B_m$ at $k$. This gives
\[
(ab)_0=(\Tf^{-s}a)\circ\sigma^B_m\circ b_0(-m)=a_0\circ\sigma^B_k(k-m)\circ b_0(-m).
\]
Twisting by $m+l$ yields $\widehat{ab}=\hat a(l)\circ\eta(l)\circ\hat b$, which is the product in the section algebra of $\cB$.

\emph{Step 4: We show that the kernel is nilpotent.} Let $\Qf_j$ be the functorial cone of $\sigma_j$ on the ambient category. We use the quotient of the filtered kernel by its subcomplex of length zero, so that the map $\Tf^j\to\Qf_j$ is functorial. If $a_0=0$, then $\Tf^{-s}a$ factors through $\Qf_{m-k}(A)$. For two elements of the kernel, write $\Tf^{-s}b$ as a composite $\Tf^{l-k}A\to\Qf_{l-k}(A)\xrightarrow{z}B$. Moving $\Tf^{m-k}(\Tf^kz)$ through the quotient map $\Tf^{m-k}\to\Qf_{m-k}$ by naturality, we see that the translated product factors through $\Qf_{m-k}\bigl(\Tf^k\Qf_{l-k}(A)\bigr)$. Iterating, a product of $h$ elements of the kernel factors through a composite of $h$ functors $\Qf$ separated by copies of $\Tf^k$. In the expansion of this composite each $\Qf$ contributes at least one evaluation. All its filtration terms are therefore terms of the form \eqref{eq:chainterm} with total length at least $h$, and with total twist equal to the sum of the degrees minus $k$. By the strict bound they have no morphisms of degree zero to $B$, so the translated product vanishes.
\end{proof}

The next lemma isolates the mechanism by which a matrix algebra appears.

\begin{lemma}[The two projections of a bundle]\label{lem:twoprojections}
Let $M$ be a $G$-equivariant vector bundle on $X$, and put $A=\Pj M$ and $B=(\Rj M)(1)$, so that $A=\Tf B$ (take $r=0$, $s=1$, $k=1$ above). Assume:
\begin{enumerate}[label=\textup{(\alph*)}]
\item the cone of the unit $M\to\Pj M$ has a filtration with subquotients of the form $W\otimes E_i[-c]$, $c\ge0$;
\item the cone of the counit $\Rj M\to M$ has a filtration with subquotients of the form $W\otimes E_i[c]$, $c\ge1$;
\item $R^{>0}f_*\cHom(E_i,M)=0$ and $R^{>0}f_*\cHom(M,E_i)=0$ for all $i$ (automatic if $f=\id$),
\end{enumerate}
where the $W$ are finite-dimensional vector spaces. Then the map $\eta$ factors as
\[
\begin{tikzcd}[column sep=large]
B=(\Rj M)(1)\arrow[r,"\alpha"] & M(1)\arrow[r,"\beta"] & (\Pj M)(1)=U,
\end{tikzcd}
\]
where $\alpha$ and $\beta$ are induced by the counit and the unit. Over $f^{-1}W$, for every affine open subset $W\subset Y$, $\alpha$ has a section and $\beta$ has a retraction. Consequently
\[
\cB\longrightarrow f_*\cEnd(M),\qquad z\longmapsto\alpha z\beta,
\]
is a surjective homomorphism of sheaves of algebras whose kernel has cube zero.
\end{lemma}

\begin{proof}
The factorization $\eta=\beta\alpha$ follows from naturality of the unit of $\Pj$, together with $\Pj\Rj M\cong\Pj M$ (\cref{lem:projections}(4)). Over $f^{-1}W$, the obstruction to a retraction of $M\to\Pj M$ is a map from its cone to $M[1]$. By (a) and (c), such maps are built from
\[
\Hom_{f^{-1}W}(E_i[-c],M[1])=H^0\bigl(W,R^{1+c}f_*\cHom(E_i,M)\bigr)=0\qquad(c\ge0).
\]
Similarly, the obstruction to a section of $\Rj M\to M$ is a map from $M$ to its cone, built from
\[
\Hom_{f^{-1}W}(M,E_i[c])=H^0\bigl(W,R^cf_*\cHom(M,E_i)\bigr)=0\qquad(c\ge1).
\]
Twisting by $\omega_X$ gives the assertions for $\alpha$ and $\beta$.

The map $z\mapsto\alpha z\beta$ is multiplicative, because $(\alpha z\beta)(\alpha z'\beta)=\alpha z(\beta\alpha)z'\beta=\alpha(z\eta z')\beta$. It is surjective, since for a local section $s$ of $\alpha$ and a local retraction $r$ of $\beta$ any local endomorphism $\varphi$ of $M(1)$ equals $\alpha(s\varphi r)\beta$. If $z,z',z''$ lie in the kernel, then
\[
z\eta z'\eta z''=z\beta(\alpha z'\beta)\alpha z''=0 ,
\]
so the kernel has cube zero.
\end{proof}

When $M=f^*M_Y$ for a vector bundle $M_Y$ on $Y$, the projection formula and $Rf_*\cO_X=\cO_Y$ give $f_*\cEnd(M)=\cEnd(M_Y)$. Taking invariant sections after sufficiently high twists preserves surjectivity, because taking invariants is exact. Combining \cref{lem:orbitsurj} and \cref{lem:twoprojections}, and using that an extension of two nilpotent ideals is nilpotent, we obtain the following.

\begin{corollary}\label{cor:matrixalgebra}
In the situation of \cref{lem:twoprojections}, suppose that the hypotheses of \cref{lem:orbitsurj} hold for $A=\Pj M$ and $B=(\Rj M)(1)$, including the strict bound for lengths at least $h$. Then there is a surjection of graded algebras with nilpotent kernel
\[
R(\Pj M)_{\ge N}\ \onto\ \bigoplus_{m\ge N}H^0\bigl(Y,f_*\cEnd(M)(m)\bigr)^G\qquad(N\gg0).
\]
\end{corollary}

\section{Recognizing the canonical ring}\label{sec:algebra}

The following purely algebraic lemma turns the comparison of Serre-orbit algebras into an isomorphism of canonical rings. It allows torsion, for instance at singular points, and multiplications without unit.

\begin{lemma}\label{lem:algebra}
Let $Y$ and $Z$ be integral normal projective varieties of the same dimension $n$, with ample line bundles, both denoted by $(1)$. Let $\cQ$ be a coherent algebra on $Y$ which is torsion-free, unital, and generically a nonzero full matrix algebra over $\C(Y)$. Let $\cB$ be a coherent algebra on $Z$ whose generic fibre has the form
\[
\bigoplus_i\Hom(U_i,V_i),\qquad (ab)_i=a_i\eta_ib_i,\qquad \eta_i\colon V_i\to U_i,
\]
for finitely many finite-dimensional $\C(Z)$-vector spaces $U_i,V_i$. If there is a surjection of graded $\C$-algebras
\[
D=\bigoplus_{m\ge N}H^0\bigl(Z,\cB(m)\bigr)\ \onto\ Q=\bigoplus_{m\ge N}H^0\bigl(Y,\cQ(m)\bigr),
\]
then the section rings $\bigoplus_mH^0(Y,\cO_Y(m))$ and $\bigoplus_mH^0(Z,\cO_Z(m))$ are isomorphic as graded rings in all sufficiently high degrees.
\end{lemma}

\begin{proof}
Throughout the proof, quotients of coherent sheaves induce surjections on sections after sufficiently high twists, by Serre vanishing, so we may enlarge $N$ finitely many times.

\emph{Step 1: We show that $Q$ is graded prime and that multiplication in $Q$ has maximal growth.} Let $a,b\in Q$ be nonzero and homogeneous. Then $acb\neq0$ for some homogeneous $c$. Indeed, at the generic point $\cQ$ is a full matrix algebra, which is prime, and for high degrees the sections of $\cQ(m)$ span the generic fibre. Hence two nonzero graded ideals of $Q$ have nonzero product, and every nilpotent graded ideal of $Q$ vanishes. Moreover, multiplication by a fixed nonzero homogeneous $a$ on $Q_m$ has rank at least a positive constant times $m^n$. To see this, choose $b$ of some fixed degree $l$ with $ab\neq0$. Multiplying $b$ by sections of $\cO_Y(m-l)$ gives elements $bs$ with $a(bs)=(ab)s$, and $s\mapsto(ab)s$ is injective because $\cQ$ is torsion-free.

\emph{Step 2: We show that the torsion of $\cB$ maps to zero, so that $\cB$ may be taken torsion-free.} Let $\tau$ be a section of the torsion ideal of $\cB$. Multiplication by $\tau$ on $D_m$ has image in the sections of a sheaf supported in dimension less than $n$, so it has rank $O(m^{n-1})$. If the image of $\tau$ in $Q$ were nonzero, Step 1 would give rank at least a constant times $m^n$, because $D\to Q$ is surjective. Hence the torsion ideal maps to zero, and we may replace $\cB$ by its torsion-free quotient.

\emph{Step 3: We reduce to the case where the generic fibre of $\cB$ is a product of full matrix algebras.} On each generic summand consider the map $a_i\mapsto\eta_ia_i|_{\operatorname{im}\eta_i}$ to $\End(\operatorname{im}\eta_i)$. It is multiplicative, since $\eta_i(a_i\eta_ib_i)|=(\eta_ia_i|)(\eta_ib_i|)$, and surjective, because an endomorphism of $\operatorname{im}\eta_i$ lifts to a map $\operatorname{im}\eta_i\to V_i$, which extends to $U_i$. Its kernel consists of the $a_i$ with $\eta_ia_i\eta_i=0$, and therefore has cube zero. The intersection of $\cB$ with the generic kernel is a coherent ideal, locally the intersection of a finite module with a vector subspace of its localization. Its cube vanishes because $\cB$ is torsion-free. Its image in $Q$ is a nilpotent graded ideal, hence zero by Step 1. Passing to the image, we may assume that $\cB$ is torsion-free with generic fibre a finite product of full matrix algebras.

\emph{Step 4: Only one matrix factor survives, so the generic fibre may be taken to be a single full matrix algebra.} Intersect $\cB$ with each generic factor. The resulting ideals annihilate one another, so by Step 1 at most one of them has nonzero image in $Q$. At least one does: their sum has torsion cokernel in $\cB$, so its sections have codimension $O(m^{n-1})$ in $D_m$, whereas $\dim Q_m$ grows like a positive multiple of $m^n$. The kernel of the projection to the surviving factor annihilates that factor's ideal, so its image in $Q$ annihilates a nonzero ideal and is zero by Step 1. We are reduced to the case where $\cB$ is torsion-free with a single generic full matrix factor.

\emph{Step 5: We show that the surjection onto $Q$ is injective in high degrees.} Suppose a nonzero homogeneous section $a$ of $\cB$ maps to zero. Products $bac$, with $b,c$ of a fixed high degree, span the generic matrix algebra. Choose finitely many such products, all of degree $l$, which give a sheaf map from a sum of copies of $\cO_Z(-l)$ to $\cB$ with torsion cokernel. In degree $m\gg0$ the image on sections has codimension $O(m^{n-1})$. It lies in the kernel, because any scalar section of degree $m-l$ can be absorbed into $b$. This contradicts the growth of $\dim Q_m$. Hence $D\cong Q$ in high degrees.

\emph{Step 6: The centre of each section algebra consists of the sections of its centre sheaf.} The centre of a section algebra in degree $m$ consists of the sections of the twisted centre sheaf. Indeed, high-degree sections span the generic algebra and the sheaf is torsion-free. After locally trivializing the twist, a central element is a scalar rational function at the generic point. It is regular by normality: multiplication by it preserves a finite faithful lattice, so by the determinant trick it is integral. On $Y$ the centre sheaf is therefore $\cO_Y$, by unitality. On $Z$ the centre is a nonzero coherent ideal $\cI\subset\cO_Z$, since the generic identity can be multiplied locally by a denominator.

\emph{Step 7: We show that the centre sheaf on $Z$ is all of $\cO_Z$, so the two section rings agree.} Fix $a\ge N$ such that $\cO_Y(a)$ is globally generated. Its evaluation sequence shows that, for $m\gg0$, every section of $\cO_Y(m)$ is a sum of products of sections of degrees $a$ and $m-a$. The isomorphism of centres therefore forces every section of $\cI(m)$ to lie in $\cI^2(m)$ for $m\gg0$. By global generation $\cI=\cI^2$, and Nakayama's lemma together with nonzero generic rank gives $\cI=\cO_Z$. The isomorphism of centres is then an isomorphism of the section rings of $\cO_Y(1)$ and $\cO_Z(1)$ in high degrees.
\end{proof}

\begin{remark}\label{rem:proj}
A graded isomorphism of section rings in high degrees gives, after passing to a sufficiently divisible Veronese subring and adjoining the degree-zero field, an isomorphism $Y\cong Z$ by taking $\Proj$.
\end{remark}

Steps~1 and~6 of the proof identify the canonical ring inside any graded algebra that maps onto a prime section algebra with nilpotent kernel.

\begin{corollary}\label{cor:centre}
Let $R=\bigoplus_{m\ge N}R_m$ be a graded algebra, possibly without unit, and let $p\colon R\to Q=\bigoplus_{m\ge N}H^0(Y,\cQ(m))$ be a surjective homomorphism of graded algebras with nilpotent kernel, where $Y$ and $\cQ$ are as in \cref{lem:algebra}. Then $\ker p$ is the largest nilpotent graded ideal $\mathcal N(R)$ of $R$, and, after enlarging $N$,
\[
Z\bigl(R/\mathcal N(R)\bigr)\cong\bigoplus_{m\ge N}H^0\bigl(Y,\cO_Y(m)\bigr)
\]
as graded rings.
\end{corollary}

\begin{proof}
By Step~1 of the proof of \cref{lem:algebra}, $Q$ has no nonzero nilpotent graded ideals. The image of a nilpotent graded ideal of $R$ is a nilpotent graded ideal of $Q$, hence zero. So every nilpotent graded ideal of $R$ lies in $\ker p$, which is itself nilpotent. Thus $\ker p=\mathcal N(R)$ and $R/\mathcal N(R)\cong Q$. By Step~6 of the same proof, the centre of $Q$ in high degrees consists of the sections of the twisted centre sheaf of $\cQ$, which is $\cO_Y$.
\end{proof}

\begin{remark}\label{rem:centre}
Applied to the test objects of \cref{prop:testobject,prop:barlowtest}, \cref{cor:centre} gives the following. For a canonically polarized $X$ with $G=1$, and $F=\Pj M$,
\[
Z\bigl(R(F)_{\ge N}/\mathcal N\bigr)\cong\bigoplus_{m\ge N}H^0\bigl(X,\omega_X^m\bigr).
\]
With a group $G$, the same holds for the $q$-th Veronese subalgebra with $q$ divisible by $|G|$, with $H^0(X,\omega_X^{qm})^G$ on the right (\cref{subsec:descent}). For a Barlow surface $S$ with canonical model $Y$, the right side is $\bigoplus_mH^0(Y,\omega_Y^m)=\bigoplus_mH^0(S,\omega_S^m)$.
\end{remark}

\subsection{Descent to the quotient}\label{subsec:descent}

In the equivariant situation of \cref{set:general} with $f=\id$, let $\pi\colon X\to X/G$ be the quotient and let $q$ be divisible by $|G|$. Then $\omega_X^q$ descends to an ample line bundle $L_{X/G}$ on $X/G$. Indeed, each stabilizer $G_x$ acts on the fibre of $\omega_X^q$ at $x$ through a character whose order divides $|G_x|$, hence divides $q$, so the action is trivial. Near any orbit one may prescribe compatible nonzero values at the points of the orbit, extend to a local section on the inverse image of an affine neighbourhood, and average over $G$. This gives an invariant frame after shrinking. Ampleness follows by finite pullback. For an equivariant coherent algebra $\cB$ on $X$ put $\bar\cB=(\pi_*\cB)^G$. Its sections twisted by $L_{X/G}^m$ are precisely $H^0(X,\cB(qm))^G$. Over the generic point, finite Galois descent identifies invariant homomorphisms of equivariant vector spaces with homomorphisms of their descents. Thus \cref{lem:algebra} can be applied on $X/G$ to the algebras $\bar\cB$.

\mypart{Part II. Canonically polarized varieties}

Throughout this part we are in \cref{set:polarized}: $\omega_X$ is ample, $f=\id$, $Y=X$, and $E$ satisfies \eqref{eq:cond1}--\eqref{eq:cond3}.

\section{Bounds on iterated mutation}\label{sec:polbounds}

\subsection{The numbers \texorpdfstring{$u$}{u} and \texorpdfstring{$v$}{v}}\label{subsec:polar-uv}

For objects $A,B\in\DbG(X)$ set
\[
u(B)=\sup_{i,\ l\ge1}\topd\RHom\bigl(E_i,B(l)\bigr),\qquad
v(A)=\sup_{i,\ l\ge1}\topd\RHom\bigl(A,E_i(l+1)\bigr),
\]
where $1\le i\le d$. The suprema are bounded above. Indeed, for $l\gg0$ Serre vanishing bounds the top degree of $\RHom(E_i,B(l))$ by $\topd B$, and only finitely many smaller $l$ remain. By Serre duality, $\topd\RHom(E_i,B(l))$ for large $l$ is controlled by the top cohomology sheaf of $B$, and similarly for $v$ and $A^\vee$.

\begin{lemma}\label{lem:monotone}
Let $F\in\cA$. The sequences $s\mapsto u(\Tf^{-s}F)$ and $r\mapsto v(\Tf^rF)$ are nonincreasing. If one of them stabilizes at a finite integer, then for all sufficiently large $s$, respectively $r$,
\[
u(\Tf^{-s}F)=\topd\bigl(\Tf^{-s}F\bigr),\qquad\text{respectively}\qquad v(\Tf^rF)=\topd\bigl((\Tf^rF)^\vee\bigr).
\]
\end{lemma}

\begin{proof}
Let $B\in\cA$. By \cref{lem:Tserre}, $\Tf^{-1}B=(\Rj B)(1)$, and there is a triangle
\[
(\Tf^{-1}B)(l)\longrightarrow B(l+1)\longrightarrow C(l),
\]
where $C$ is the twist by $\omega_X$ of the cone of $\Rj B\to B$. Expanding the right mutations, $C$ has a filtration with terms indexed by $j_1<\dots<j_h$, $h\ge1$, of the form
\[
\RHom(B,E_{j_1})^*\otimes\bigotimes_{\nu=2}^{h}\RHom(E_{j_{\nu-1}},E_{j_\nu})^*\otimes E_{j_h}(1)\,[1-h].
\]
By Serre duality $\RHom(B,E_{j_1})^*\cong\RHom(E_{j_1},B(1))[n]$, so the first factor has $\topd\le u(B)-n$. Each further factor is the dual of a forward Ext space; it has $\topd\le-1$ by \eqref{eq:cond1}, which cancels the extra shift $[-1]$. Finally, for $l\ge1$, Serre duality and \eqref{eq:cond2} give
\[
\Ext^q\bigl(E_k,E_j(1+l)\bigr)\cong\Ext^{n-q}\bigl(E_j,E_k(-l)\bigr)^*=0\qquad(q\ge n-1),
\]
so applying $\RHom(E_k,-(l))$ to the last factor adds at most $n-2$. Altogether
\[
\topd\RHom\bigl(E_k,C(l)\bigr)\le u(B)-2\qquad(l\ge1).
\]
The long exact sequence of the triangle now gives $u(\Tf^{-1}B)\le u(B)$, and, when $u(B)$ is finite, an isomorphism
\[
\Ext^{u}\bigl(E_k,(\Tf^{-1}B)(l)\bigr)\cong\Ext^{u}\bigl(E_k,B(l+1)\bigr),\qquad u=u(B),\ l\ge1 .
\]
Suppose $u(\Tf^{-s}F)=u$ for all $s\ge s_0$, and let $B=\Tf^{-s}F$ with $s\ge s_0$. Iterating the isomorphism gives
\[
\Ext^u\bigl(E_i,(\Tf^{-a}B)(l)\bigr)\cong\Ext^u\bigl(E_i,B(l+a)\bigr)\qquad(a\ge0,\ l\ge1).
\]
For each $a$ some group on the left is nonzero, because $u(\Tf^{-a}B)=u$. Hence $\Ext^u(E_i,B(N))\neq0$ for arbitrarily large $N$. By Serre vanishing and global generation, for $N\gg0$ and every $q$ we have $\Ext^q(E_i,B(N))=H^0(X,E_i^\vee\otimes\mathcal H^q(B)(N))$, which is nonzero exactly when $\mathcal H^q(B)\neq0$. Hence $\mathcal H^u(B)\neq0$, so $\topd B\ge u$; and $\topd B\le u(B)=u$ by definition of $u$. Therefore $u=\topd B$.

For $v$ we use the dual collection $(E_d^\vee,\dots,E_1^\vee)$, which is again exceptional and satisfies \eqref{eq:cond1} and \eqref{eq:cond2}, together with the contravariant duality $D(F)=F^\vee(1)$. Serre duality shows that $D$ takes $\cA$ to the right orthogonal of the dual collection. Dualizing the mutation triangles gives $D\Tf\cong(\Tf^\vee)^{-1}D$, where $\Tf^\vee$ is the functor of the dual collection. Moreover $\RHom(E_i^\vee,D(A)(l))\cong\RHom(A,E_i(l+1))$, so $v(A)$ is the number $u$ of $D(A)$ for the dual collection. The first part applied to $D(F)$ gives the assertions for $v$.
\end{proof}

\subsection{The degree bound for evaluation chains}

\begin{proposition}\label{prop:polbound}
Let $F,F'\in\cA$, and let $r,s,t,A,B$ be as in \cref{subsec:counting}. Put $w=u(B)+v(A)$. For a term \eqref{eq:chainterm} of length $\ell\ge1$, let $p$ be the number of strictly positive gaps among $j_2,\dots,j_\ell$. Then
\begin{equation}\label{eq:polbound}
\topd\RHom_G(\text{term},B)\le w-(n-1)-p,\qquad \ell\le d(p+1).
\end{equation}
The length-zero part is
\[
R\Gamma\bigl(X,A^\vee\otimes^LB(t)\bigr)^G .
\]
In particular, for fixed $F,F'$ the top degree of $\RHom_G(\Tf^mF,F')$ is bounded above independently of $m$.
\end{proposition}

\begin{proof}
Up to the shift $[-\ell]$, the complex $\RHom(\text{term},B)$ is the tensor product of three kinds of factors:
\[
\RHom\bigl(E_{i_1},A(-j_1)\bigr)^*,\qquad \RHom\bigl(E_{i_\nu},E_{i_{\nu-1}}(-j_\nu)\bigr)^*\ (2\le\nu\le\ell),\qquad \RHom\bigl(E_{i_\ell}(-b),B\bigr),
\]
and we may assume $b\ge1$. By Serre duality, $\RHom(E_{i_1},A(-j_1))\cong\RHom(A,E_{i_1}(j_1+1))^*[-n]$ starts in degree at least $n-v(A)$, because $j_1\ge1$. An intermediate factor $\RHom(E_{i_\nu},E_{i_{\nu-1}}(-j_\nu))$ starts in degree at least $1$ if $j_\nu=0$, since it is then a forward Ext space, by \eqref{eq:cond1}. It starts in degree at least $2$ if $j_\nu\ge1$, by \eqref{eq:cond2}. The last factor has $\topd\le u(B)$. Adding up,
\[
\topd\le(v(A)-n)-(\ell-1)-p+u(B)+\ell=w-(n-1)-p .
\]
Between two consecutive positive gaps the indices strictly decrease, so each of the $p+1$ maximal runs with zero gaps has at most $d$ members, and $\ell\le d(p+1)$. The final statement follows because the length-zero part has $\topd\le\topd(A^\vee\otimes B)$ for large $t$.
\end{proof}

\subsection{The orbit bound}

The next lemma is the heart of the comparison on the second side. It extracts a strong bound on cohomological degrees from the mere vanishing of positive Ext groups along a Serre orbit, a property that every equivalence preserves.

\begin{lemma}[Orbit bound]\label{lem:orbitbound}
Let $F,F'\in\cA$ and suppose that $\Ext^a_G(\Tf^mF,F')=0$ for all $a>0$ and all $m\gg0$. Then there exist $r,s\ge0$ such that
\[
u(\Tf^{-s}F')+v(\Tf^rF)\le n-1 .
\]
\end{lemma}

\begin{proof}
If either sequence tends to $-\infty$ there is nothing to prove. Otherwise both stabilize by \cref{lem:monotone}. Take $r,s$ in the stable range and put $A=\Tf^rF$, $B=\Tf^{-s}F'$, $u=u(B)$, $v=v(A)$, $w=u+v$. By \cref{lem:monotone} the sheaves
\[
\cC=\mathcal H^u(B),\qquad \cD=\mathcal H^v(A^\vee)
\]
are nonzero. Suppose, for a contradiction, that $w\ge n$. Choose $x\in\Supp\cD$ and $y\in\Supp\cC$, and replace $y$ by a point of its orbit as in \eqref{eq:cond3}. In the following two cases, subscripts at points denote ordinary fibres.

\emph{Case 1: the points $x$ and $y$ coincide.} The top cohomology sheaf of $A^\vee\otimes^LB$ is $\cD\otimes\cC$, in degree $w$, by right exactness of the tensor product in the top degree. Its fibre at $x$ is a nonzero representation of the cyclic stabilizer $H=G_x$, so it contains some character $\chi$. Since $H$ acts faithfully on $(\omega_X)_x$, the character of $(\omega_X)_x$ generates the character group of $H$. Hence for $t$ in a suitable residue class the fibre of $(\cD\otimes\cC)(t)$ at $x$ contains the trivial character. For arbitrarily large such $t$, Serre vanishing and the exactness of invariants show that invariant global sections surject onto invariant sections over the orbit of $x$. So the length-zero part has a nonzero class in degree $w$. Nothing enters length zero. Every outgoing differential lands in a term of positive length and total degree $w+1$, which vanishes by \eqref{eq:polbound} because $w-(n-1)-p<w+1$. Thus $\Ext^w_G(\Tf^mF,F')\neq0$ for infinitely many $m$, which contradicts the hypothesis since $w\ge n>0$.

\emph{Case 2: the points $x$ and $y$ are distinct.} Fix an index $i$. For $t=j+b$ with $j,b\gg0$, the summand of length one, in total degree $w-n+1$, indexed by $(i,j,b)$ is
\begin{equation}\label{eq:lengthone}
\Bigl[H^0\bigl(X,\cD\otimes E_i(j+1)\bigr)\otimes H^0\bigl(X,E_i^\vee\otimes\cC(b)\bigr)\Bigr]^G .
\end{equation}
Indeed, $\RHom(E_i,A(-j))^*\cong\RHom(A,E_i(j+1))[n]$ has its top cohomology in degree $v-n$, equal to $H^0(\cD\otimes E_i(j+1))$ for $j\gg0$; and $\RHom(E_i,B(b))$ has top cohomology $H^0(E_i^\vee\otimes\cC(b))$ in degree $u$. Consider $X^2$ with the diagonal action, and restrict the external product to the orbit of $(x,y)$, which does not meet the diagonal. The invariant sections over this orbit form the $H$-invariant part of the fibre at $(x,y)$, where $H=G_x\cap G_y$. This part is nonzero for suitable arbitrarily large $j,b$, since by \eqref{eq:cond3} one of the characters of $(\omega_X)_x,(\omega_X)_y$ generates the character group of the cyclic group $H$. The restriction from \eqref{eq:lengthone} is surjective: each factor surjects onto its sections over a finite orbit, and one then restricts to the orbit of the pair and takes invariants.

Only a differential from length zero can enter length one, and we claim that its image in \eqref{eq:lengthone} restricts to zero on the chosen orbit. Write $\Delta\colon X\into X^2$ for the diagonal. Before taking sections and before twisting by $\omega_X^j\boxtimes\omega_X^b$, the relevant map is
\begin{equation}\label{eq:diagmap}
\Delta_*\bigl(A^\vee\otimes^LB\bigr)\longrightarrow\bigl((A^\vee\otimes E_i(1))\boxtimes(E_i^\vee\otimes B)\bigr)[n],
\end{equation}
obtained by inserting the identity of $E_i$ on the diagonal and using the trace $\Delta_*\cO_X\to p_2^!\cO_X=p_1^*\omega_X[n]$, where $p_2\Delta=\id$. After twisting, duality identifies the induced map on sections with precomposition by the evaluation map $\RHom(E_i,A(-j))\otimes E_i(-b)\to A(-t)$, which is the cone map up to sign. In degree $w-n$ the target of \eqref{eq:diagmap} has its top cohomology sheaf, and the restriction of the map to the orbit is zero because the source is supported on the diagonal. Taking top cohomology and sections of high twists is compatible with the restriction used above.

Hence a nonzero class of degree $w-n+1$ survives the incoming differential. No outgoing differential is possible by \eqref{eq:polbound}, and no higher differential reaches length one. Since $w-n+1\ge1$, we again obtain nonzero positive Ext groups for arbitrarily large $m$, a contradiction.
\end{proof}

\section{The test object}\label{sec:testobject}

\begin{proposition}\label{prop:testobject}
There exist a positive-rank $G$-equivariant vector bundle $M$ on $X$ and the object $F=\Pj M\in\cA$ such that $\Ext^a_G(\Tf^mF,F)=0$ for all $a>0$ and $m\gg0$. Moreover, there is a surjection of graded algebras with nilpotent kernel
\[
R(F)_{\ge N}\ \onto\ \bigoplus_{m\ge N}H^0\bigl(X,\cEnd(M)(m)\bigr)^G\qquad(N\gg0).
\]
\end{proposition}

\begin{proof}
\emph{Step 1: We construct the vector bundle $M$.} Choose $a$ so large that $E_i^\vee(l)$ has no higher cohomology for all $i$ and all $l\ge a$. For $b\gg a$ take a general map
\[
0\longrightarrow M_0\longrightarrow\cO_X(a)^{\oplus(n+1)}\xrightarrow{\ \mu\ }\cO_X(b)\longrightarrow0 .
\]
It is surjective, because $n+1$ general sections of the globally generated line bundle $\omega_X^{b-a}$ have no common zero. So $M_0$ is a vector bundle of rank $n$.

\emph{Step 2: We choose the map $\mu$ so that $\Hom(E_i,M_0(-j))=0$ for all $i$ and all $j\ge0$.} Only finitely many $j$ have $H^0(E_i^\vee(a-j))\neq0$. For each of them, $\Hom(E_i,M_0(-j))$ is the space of tuples in $H^0(E_i^\vee(a-j))^{n+1}$ killed by $\mu$. For a fixed nonzero tuple, the maps $\mu$ that kill it form a linear subspace of codimension at least $h^0(\omega_X^{b-a})$: vary the coefficient of $\mu$ in front of a nonzero entry, and use that multiplication by a nonzero section is injective. For $b\gg a$ this exceeds the dimension of the projective space of tuples. An incidence argument gives the vanishing simultaneously for the finite list of pairs $(i,j)$. Now put $M=\bigoplus_{g\in G}g^*M_0$ with its permutation linearization. The same vanishing holds for $M$, because each $E_i$ is linearized.

\emph{Step 3: We determine the degrees in which $M$ has morphisms to and from the exceptional collection.} The defining sequence, its dual and Serre duality give
\begin{align}
&\RHom(E_i,M)\text{ is concentrated in degree }1,\qquad \RHom(M,E_i)\text{ in degrees }n-1,n; \label{eq:Mdeg}\\
&\topd\RHom\bigl(E_i,M(l+1)\bigr)\le1,\qquad \topd\RHom\bigl(M,E_i(l+1)\bigr)\le n-1\qquad(l\ge1). \label{eq:Mtop}
\end{align}
Indeed $\RHom(E_i,\cO(a))$ and $\RHom(E_i,\cO(b))$ are concentrated in degree $0$, so $\RHom(E_i,M(c))$ lives in degrees $0,1$ for $c\ge0$, and its degree-zero part vanishes for $c=0$. The statements for $\RHom(M,E_i)$ follow by Serre duality. The last bound is dual to the vanishing of $\Hom(E_i,M(-l))$.

\emph{Step 4: We bound the cohomology of the two projections $\Pj M$ and $(\Rj M)(1)$.} Take $A=\Pj M=F$ and $B=(\Rj M)(1)=\Tf^{-1}F$, so $r=0$ and $s=1$. The cone of $M\to\Pj M$ is filtered by the terms of positive length with $t=0$, namely $\RHom(E_{i_1},M)\otimes\RHom(E_{i_2},E_{i_1})\otimes\cdots\otimes E_{i_\ell}[\ell]$. The first Ext factor starts in degree $1$ by \eqref{eq:Mdeg}, and each further forward Ext factor starts in degree at least $1$, compensating the shift of each evaluation. Hence the correction terms of $A$ are bundles $E_i$ placed in cohomological degrees $\ge0$. Dually, the terms that $\Rj M$ adds to $M$ are bundles placed in degrees at most $2-n$, by \eqref{eq:Mdeg} and the dual calculation. In particular
\[
A^\vee\in D^{\le0},\qquad B\in D^{\le0},\qquad v(A)\le n-1,\qquad u(B)\le1 .
\]
For the $M$-terms the last two inequalities are \eqref{eq:Mtop}. For the other terms we use the bound $\topd\RHom(E_i,E_j(l+1))\le n-2$ for $l\ge0$, which follows from \eqref{eq:cond2} and duality. For $B$ these terms then give $\topd\le(2-n)+(n-2)=0$.

\emph{Step 5: No correction term contributes positive Ext groups, so $\Ext^{>0}_G(\Tf^mF,F)=0$ for $m\gg0$.} The length-zero part has $\topd\le0$ for $t\gg0$. For positive length, $w\le n$, so \eqref{eq:polbound} gives $\topd\le1-p$. When $p=0$ we have $j_1+b=t$, so one of $j_1,b$ is at least $t/2$. If $b$ is large, the bound $u(B)\le1$ for the last factor can be replaced by $\topd B\le0$, using Serre vanishing. If $j_1$ is large, the bound $v(A)\le n-1$ for the first factor can be replaced by $\topd A^\vee\le0$. In either case $\topd\le0$. For length $>2d$ we have $p\ge2$, so the bound is strict. Hence all terms have $\topd\le0$, which proves the vanishing of $\Ext^{>0}_G(\Tf^mF,F)$ for $m\gg0$. The hypotheses of \cref{lem:orbitsurj} hold with $h=2d+1$.

\emph{Step 6: The factorization through $M$ gives the surjection onto a matrix algebra.} The filtrations just described satisfy hypotheses (a) and (b) of \cref{lem:twoprojections}: the cone of $M\to\Pj M$ involves $E_i[-c]$ with $c\ge0$, and the cone of $\Rj M\to M$ involves $E_i[c]$ with $c\ge n-1\ge1$. Hypothesis (c) is automatic since $f=\id$. \Cref{cor:matrixalgebra} gives the asserted surjection.
\end{proof}

\section{Proof of the reconstruction criterion}\label{sec:proofA}

\begin{mainproof}{Proof of \cref{thm:A}}
Let $\Phi\colon\cA=\cA(X,E,G)\to\cA'=\cA(X',E',G')$ be an equivalence, and let $n=\dim X$, $n'=\dim X'$.

\emph{Step 1: We show that the dimension can be read off from $\cA$, so that $\dim X=\dim X'$.} We claim that
\[
\sup_{F,F'\in\cA}\ \limsup_{m\to\infty}\ \frac{\topd\RHom_\cA(\SSf_\cA^{-m}F,F')}{m}=-n .
\]
Indeed $\SSf_\cA^{-m}=\Tf^m[-mn]$ by \eqref{eq:T}, so $\topd\RHom(\SSf_\cA^{-m}F,F')=\topd\RHom(\Tf^mF,F')-mn$, and the first term is bounded above independently of $m$ by \cref{prop:polbound}. This gives the upper bound. For equality, take $F=F'$ as in \cref{prop:testobject}. In degrees divisible by $|G|$, the target algebra contains the scalar sections of high powers of $\omega_X^{|G|}$, which descend to an ample bundle on $X/G$ (\cref{subsec:descent}), so $\Hom(\Tf^mF,F)\neq0$ for infinitely many $m$. The left-hand side is invariant under equivalences, since these commute with Serre functors. Hence $n=n'$. (Compare \cite[Lemma~A.3]{LZ26a}, where the dimension of a Fano variety is read off from the first nonzero bidegree of the Hochschild--Serre algebra of $\cO_X^\perp$.)

\emph{Step 2: We transport the Serre-orbit algebra of the test object to $X'$.} By \cref{lem:intrinsic} we may now fix an isomorphism $\Tf'\Phi\cong\Phi\Tf$. Let $F=\Pj M$ be as in \cref{prop:testobject} and put $F'=\Phi(F)$. Then $R(F)\cong R(F')$ as graded algebras, and in particular $\Ext^a(\Tf'^mF',F')=0$ for $a>0$ and $m\gg0$.

\emph{Step 3: We show that on $X'$ the same Serre-orbit algebra maps onto a section algebra with nilpotent kernel.} Apply \cref{lem:orbitbound} on $X'$ with $F'$ in both slots. For the resulting $r,s$, the bound \eqref{eq:polbound} is at most $-p\le0$, and it is negative for $\ell>d'$, since then $p\ge1$. By \cref{lem:orbitsurj} we obtain a surjection with nilpotent kernel from $R(F')_{\ge N}$ onto $\bigoplus_mH^0(X',\cB'(m))^{G'}$ for a coherent equivariant algebra $\cB'$. At the generic point, the multiplication of $\cB'$ is composition through $\eta'$ of morphisms of degree zero between two complexes. Over a field, a complex is isomorphic to its cohomology, so degree-zero morphisms are direct sums of morphisms between cohomology spaces of the same degree. This gives exactly the generic description in \cref{lem:algebra}, also after Galois descent.

\emph{Step 4: We compare the two section algebras and conclude that $X/G\cong X'/G'$.} Pass to the common $q$-th Veronese subalgebra. By \cref{subsec:descent}, on the first side the target algebra of \cref{prop:testobject} becomes the section algebra of $\cQ=(\pi_*\cEnd(M))^G$ on $X/G$. This algebra is torsion-free and unital, with full generic matrix algebra. Write $p_1$ and $p_2$ for the two surjections from the common Serre-orbit algebra $R=R(F)\cong R(F')$. The image under $p_1$ of the nilpotent kernel of $p_2$ is a nilpotent graded ideal of the section algebra of $\cQ$, hence zero by graded primeness (Step 1 of the proof of \cref{lem:algebra}). So $p_1$ factors through the image of $p_2$, which gives a surjection from the section algebra of $\bar\cB'=(\pi'_*\cB')^{G'}$ onto that of $\cQ$. \Cref{lem:algebra}, applied with $Y=X/G$ and $Z=X'/G'$, identifies the section rings of $L_{X/G}$ and $L_{X'/G'}$ in high degrees. These are the invariant canonical rings in the statement. \Cref{rem:proj} gives $X/G\cong X'/G'$.
\end{mainproof}

\section{Burniat surfaces, fake projective planes and equivariant phantoms}\label{sec:applications}

\subsection{Primary Burniat surfaces}\label{subsec:burniat}

Let $X$ be a primary Burniat surface and $\pi\colon X\to Y_0$ its degree-four map to the del Pezzo surface $Y_0$ obtained by blowing up three noncollinear points of $\PP^2$ \cite{Pet77,BC11}. The isometry $\tfrac12\pi^*$ identifies $\Pic(Y_0)$ with $\Pic(X)/\mathrm{tors}$ and carries $-K_{Y_0}$ to $K_X$ \cite[Lemma~2.1]{AO13}. In particular $K_X$ is ample and $K_X^2=6$. Let $L_1,\dots,L_6$ be the members of either collection in \cite[Thm.~4.3 and Table~2]{AO13}. They satisfy \eqref{eq:cond1} by \cite[Lemma~4.6]{AO13}.

We check \eqref{eq:cond2}. The six toric boundary curves of $Y_0$ generate its cone of curves. By \cite[Table~2]{AO13}, the six numerical classes corresponding to the $L_i$ are the two plane classes, the three pencils and zero, and each has intersection $0$ or $1$ with every boundary curve. Since $-K_{Y_0}$ has degree one on each boundary curve,
\[
K_X+L_i-L_j\quad\text{is nef for all } i,j
\]
(in additive notation). For $i<j$ put $D=L_i-L_j$ and $e=K_X\cdot D$. The canonical degrees of the collection are, in order, $3,3,2,2,2,0$, so $0\le e\le3$. Semiorthogonality gives $\chi(D)=0$, hence $D^2=e-2$ by Riemann--Roch. Consequently
\[
(K_X-D)^2=4-e\ge1,\qquad (K_X+D)^2=4+3e>0 .
\]
All these nef classes are therefore big, and the same holds after adding any nonnegative multiple of $K_X$. Kawamata--Viehweg vanishing for $(a+1)K_X+L_i-L_j$ and Serre duality give
\[
\Ext^q\bigl(L_i,L_j(-a)\bigr)\cong H^{2-q}\bigl(X,K_X+(aK_X+L_i-L_j)\bigr)^*=0\qquad(q=0,1,\ a\ge1),
\]
which is \eqref{eq:cond2}.

\subsection{Fake projective planes}\label{subsec:fpp}

A fake projective plane is a surface of general type with the same Betti numbers as $\PP^2$; the first example is due to Mumford \cite{Mum79}, and there are exactly $100$ of them, forming $50$ complex conjugate pairs \cite{PY07,CS10}. Let $S$ be a fake projective plane and $H$ the positive numerical generator, with $H^2=1$. Then $K_S\equiv3H$ and $\chi(\cO_S)=1$. If $L_i,L_j$ occur in this order in an exceptional collection of line bundles, write $L_i-L_j\equiv aH$. Riemann--Roch gives
\[
0=\chi(L_i-L_j)=1+\frac{a(a-3)}2,\qquad\text{so}\qquad a\in\{1,2\}.
\]
Thus the forward Hom vanishes, and $bK_S\pm(L_i-L_j)$ is ample for every $b\ge1$. Kodaira vanishing and duality give \eqref{eq:cond2}. The argument applies to exceptional collections of line bundles of any length.

\begin{mainproof}{Proof of \cref{thm:B}}
In both cases $G=1$, $K$ is ample, and \eqref{eq:cond1}--\eqref{eq:cond2} were just verified. \Cref{thm:A} gives the isomorphism.
\end{mainproof}

\subsection{Equivariant phantoms on Keum's fake projective planes}\label{subsec:keum}

We use the numbering of the preprint \cite{GKMS13}. Theorem~1.2 and (3.4) there give the linearized triple described in \cref{subsec:resultsI}. Proposition~3.7 there gives vanishing Hochschild homology, and Proposition~3.10 gives $\Kz=0$ for the two classes
\[
\bigl(\Q(\sqrt{-7}),\ p=2,\ T_1=\{7\}\bigr)\quad\text{and}\quad\mathcal C_{20}
\]
(in the notation of Cartwright--Steger \cite{CS10}), with $G=C_7$ or $G_{21}$. Both conditions \eqref{eq:cond1} and \eqref{eq:cond2} hold by the preceding calculation.

\emph{Condition \eqref{eq:cond3} holds because all stabilizers are cyclic and act faithfully on the canonical fibres.} The action is free away from finitely many points. For $C_7$ the quotient has three points of type $\frac17(1,3)$; for $G_{21}$ it has one point of this type and three of type $\frac13(1,2)$ \cite[Thm.~1.1, Cor.~1.3]{Ke08}. The stabilizers are cyclic \cite[Prop.~3.7, Rem.~3.9]{GKMS13}. An order-seven stabilizer acts faithfully on the canonical fibre, because $1+3$ is prime to seven. If two points have order-three stabilizers in $G_{21}$, move the second point within its orbit so that its stabilizer is a different conjugate of the first; the two stabilizers then intersect trivially. Stabilizers of different prime orders also intersect trivially. This verifies \eqref{eq:cond3} in every case.

\begin{mainproof}{Proof of \cref{thm:C}}
By \cref{thm:A} we obtain $S/G\cong S'/G'$. To lift this isomorphism to the covers, let $U=(S/G)_{\mathrm{reg}}$ and let $S^0\subset S$ be its inverse image; $S^0$ is exactly the locus where $G$ acts freely. Removing finitely many points from a smooth complex surface does not change its fundamental group, so there is an exact sequence
\[
1\longrightarrow\pi_1(S)\longrightarrow\pi_1(U)\longrightarrow G\longrightarrow1 .
\]
The appendix table of \cite{GKMS13} gives $H_1(S,\Z)=(\Z/2)^e$ with $e=4,3,6$ for the three conjugate pairs with automorphism group $G_{21}$. Hence every homomorphism from $\pi_1(S)$ to a finite solvable group of odd order is trivial, because a nontrivial image would have a nontrivial abelian quotient of odd order. Since $G$ is itself solvable of odd order, we obtain the intrinsic description
\[
\pi_1(S)=\bigcap_{\substack{\varphi\colon\pi_1(U)\to J\\ J\text{ finite, solvable, of odd order}}}\ker\varphi .
\]
Hence the isomorphism of the smooth loci identifies the finite \'etale covers $S^0\to U$, by the Riemann existence theorem. Taking normalizations over the quotients recovers the covers everywhere, including their deck groups. The appendix of \cite{GKMS13} records that each of the two classes in its Proposition~3.10 gives a pair of nonisomorphic complex conjugate surfaces. This gives $2\cdot2\cdot2=8$ distinct phantom categories. Conversely, an isomorphism of covers identifies the two collections of blocks: the cube root of $\omega_S$ is unique, and changing its linearization permutes the irreducible representations by tensoring with a character.
\end{mainproof}

\mypart{Part III. Determinantal Barlow surfaces}

\newcommand{\Fc}{\mathfrak F}
\newcommand{\Ga}{\Gamma}

In this part $S$ is a determinantal Barlow surface in the ordinary locus, $f\colon S\to Y$ its canonical model, and $G=1$. We use the construction of \cite[\S2]{BBKS15} (see also \cite{Bar85,Cat81,Lee01}), with the notation fixed below. To avoid clashes with Part I we write $\Fc$ for the fibre class of the genus-two pencil, $\Ga$ for components of its reducible fibres, and $R$ for a particular curve of canonical degree one. The letters $\Pj,\Rj,\Tf$ always denote the functors of \cref{sec:framework}.

\section{The two double covers and the genus-two pencil}\label{sec:barlowgeom}

\subsection{The quotient diagram}

Let $Q\subset\PP^3$ be the invariant determinantal quintic of \cite[\S2]{BBKS15}, let $P\to Q$ be its canonical double cover, and let $V=P/\langle\sigma\rangle$ be the smooth Catanese surface. The generator $\sigma$ acts on the four coordinates with weights $1,2,3,4$ modulo five, the reflection $\tau$ reverses their order, and $\iota$ is the covering involution. On $V$ we write
\[
a=\tau\iota,\qquad b=\iota,\qquad c=\tau=ab
\]
for the three commuting involutions. The minimal resolutions of $V/a$ and $V/b$ are denoted $S$ and $S^\natural$ respectively. The surface $S^\natural$ resolves $Q/\langle\sigma\rangle$. We write $K=K_S$ and $K^\natural=K_{S^\natural}$.

\emph{The quotient construction gives a smooth family of resolutions over the whole ordinary locus.} Work in the affine space of the six matrix parameters of \cite[\S2]{BBKS15}. At a node of $Q$ the defining symmetric matrix has rank three. Rank at most two would give multiplicity at least three, whereas at rank four the adjugate equations would make the double cover \'etale over a singular point. Near a rank-three point, taking the Schur complement of an invertible three-by-three block gives a symmetric two-by-two matrix with entries $u,v,w$, and up to a unit the equation of $Q$ is $uw-v^2=0$. The node condition says precisely that $u,v,w$ are local coordinates. After taking a square root of a unit \'etale locally, the double cover is given by $(x,y)\mapsto(x^2,xy,y^2)$ in these coordinates.

Consider the open set of parameters where the matrix has rank at least three and meets the rank-three stratum transversely, the quintic is smooth elsewhere, and $\langle\sigma\rangle$ acts freely on the cover. It is connected and contains the original Barlow parameter \cite[Rem.~2.1]{BBKS15}. The local description above gives smooth proper families of the surfaces $P$ and $V$ over this open set. The relative fixed locus of $a$ on $V$ is smooth and proper over the base, by linearization of the involution, so each connected component surjects onto the base. On the original fibre the fixed locus consists of four isolated points \cite[Rem.~2.3]{BBKS15}, so it is finite \'etale of degree four throughout. Blowing up this locus and taking the quotient by $a$ gives a simultaneous smooth resolution. In particular $K^2=1$, $p_g=q=0$ and simple connectedness persist from the original surface \cite[Rem.~2.2]{BBKS15}.

\emph{The surfaces $S$ and $S^\natural$ have $K^2=1$, and their only curves of canonical degree zero are the four exceptional $(-2)$-curves.} As in \cite[\S2]{BBKS15}, $K_V$ is ample, $K_V^2=2$ and $p_g(V)=q(V)=0$. Both $a$ and $b$ act freely in codimension one, so the canonical classes of the quotients are ample and pull back to $K_V$. Since the resolutions are crepant, this gives the assertion. Also $p_g(S^\natural)=q(S^\natural)=0$, by pullback to a blowup of $V$.

\emph{The involutions $a$ and $b$ have disjoint fixed loci, and the fixed points of $b$ lie over nodes.} Indeed, at a common fixed point both differentials would be $-1$, and linearization would make their product $c$ the identity. The fixed points of $b$ lie over the nodes of $Q/\langle\sigma\rangle$, so the reflection on that surface has no fixed node. Every reflection-fixed point on the order-five quotient has a unique lift to $Q$ fixed by the specified reflection, since multiplication by two is invertible modulo five.

\emph{A line on the quintic lifts to two curves $R_\pm$ fixed pointwise by $c$, and a second line accounts for the isolated fixed points.} The \emph{minus line} $\ell_-=\{(-t:-s:s:t)\}$ lies on $Q$, by odd degree and reflection invariance. The \emph{plus line} $\ell_+=\{(t:s:s:t)\}$ meets $Q$ in five distinct points: the derivative of the equation in the two transverse directions vanishes by reflection symmetry, so a multiple root would be a singular point on this line. The five translates of the minus line are disjoint, since a common point would be fixed by a nonidentity rotation. The double cover splits over the minus line, because the line avoids the nodes. Its two lifts give disjoint curves $R_+,R_-$ on $V$, exchanged by $b$, and also by $a$ since $a$ has no fixed curve. Thus $c$ fixes $R_\pm$ pointwise. Two of the five points of the plus line account for the four fixed points of $a$. The involution $c$ fixes both lifts of each of the other three points, which gives its six isolated fixed points.

\emph{The involution $g$ of $S$ induced by $b$ fixes a curve $R$ with $K\cdot R=1$ and exchanges the four $(-2)$-curves in two pairs.} Here $g$ is also induced by $c$, and $R$ is the image of $R_\pm$. Its five isolated fixed points are the images of the four fixed points of $b$ and of the six isolated fixed points of $c$, which $a$ pairs off. The canonical map of $P$ gives $K\cdot R=1$, so $R^2=-3$ by adjunction. The involution $g$ exchanges the four exceptional curves in two pairs, which we denote $C^\pm_{\mathrm I}$ and $C^\pm_{\mathrm{II}}$. Put
\[
h_n=-\tfrac12\bigl(C^+_n+C^-_n\bigr)\quad(n=\mathrm I,\mathrm{II}),\qquad \rho=-h_{\mathrm I}-h_{\mathrm{II}}=\tfrac12\textstyle\sum C .
\]
The class $\rho$ is integral, since blowing up the four fixed points of $a$ on $V$ gives the double cover of $S$ branched over $\sum C^\pm_n$. We write $R^\natural$ for the corresponding curve on $S^\natural$. The four exceptional curves can be labelled \'etale locally in the family. The inverse image of the minus line defines a relative curve $R$ on the resolutions, since $a$ exchanges its two lifts.

\begin{lemma}\label{lem:bicanonical}
On both $S$ and $S^\natural$ the bicanonical pencil has four simple base points, which lie away from the contracted curves. At each of them every nonzero bicanonical section vanishes to order exactly one.
\end{lemma}

\begin{proof}
The sections $x_1x_4$ and $x_2x_3$ descend to both surfaces. They are invariant for the canonical action in degree two, since any character of the dihedral group on the canonical coordinates squares to one. They span the bicanonical system, by Riemann--Roch and Kawamata--Viehweg vanishing. Their common zero locus in $\PP^3$ consists of the four coordinate lines joining one index in $\{1,4\}$ to one in $\{2,3\}$. No coordinate point lies on $Q$, since otherwise the order-five action on a fibre of size at most two would have a fixed point. On each of these lines, the invariant quintic restricts to $\lambda x_i^5+\mu x_j^5$ with $\lambda\mu\neq0$, by the weights, so the five intersection points are transverse and smooth. A reflection changes the support of such a point, so the lifts lie away from all ramification of the maps involved. The twenty points on $Q$ therefore give four simple points on each surface, at which the two sections have independent linear parts. In particular every nonzero bicanonical section vanishes there to order exactly one.
\end{proof}

\subsection{The common rational ruling}

Let $Z$ be the minimal resolution of $V/\langle a,b\rangle$. Its seven disjoint exceptional curves, each of square $-2$, are: two curves $U_{\mathrm I},U_{\mathrm{II}}$ over the images of the fixed points of $a$; two curves $J_{\mathrm I},J_{\mathrm{II}}$ over the images of the fixed points of $b$; and three curves $T_1,T_2,T_3$ over the images of the isolated fixed points of $c$. Let $R_Z$ be the common image of $R_\pm$. Blowing up the five isolated fixed points of $g$ on $S$ gives a double cover of $Z$ branched over $R_Z$, the $J$'s and the $T$'s. For $S^\natural$ the roles of $U$ and $J$ are interchanged. This follows locally by resolving the quotient of the scalar action of $-1$ on a smooth surface. Over each unbranched exceptional curve of $Z$ there are two disjoint copies.

We now give the ruling argument, a special case of \cite[Lemma~6.1, Cor.~6.2]{CCM}. Write $p\colon\hat S\to Z$ and $\epsilon\colon\hat S\to S$ for the two maps. The five exceptional curves of $\epsilon$ occur once both in the blowup formula and in the ramification divisor of $p$. Cancelling them gives
\[
p^*K_Z=\epsilon^*(K-R),\qquad H:=2K_Z+R_Z,\qquad p^*H=\epsilon^*(2K).
\]
In particular $H$ is nef, $H^2=2$, $K_Z^2=-2$, $K_Z\cdot H=0$, and the seven exceptional curves are exactly the $H$-null curves.

Put $\Xi=K_Z+H$. Then $\Xi^2=0$ and $\Xi\cdot K_Z=-2$. Riemann--Roch gives $h^0(\Xi)\ge2$, since $p_g(Z)=q(Z)=0$ and $K_Z-\Xi=-H$ is not effective. The moving part of $|\Xi|$ has $H$-degree at least two. Indeed, it pulls back and pushes down to a moving system of the same canonical degree on $S$. A moving divisor of canonical degree one on $S$ would have nonnegative square, hence square one by parity and the index theorem. It would then be numerically equivalent to $K$, hence linearly equivalent to $K$, which is impossible because $p_g=0$. Here we use that $\Pic(S)$ is torsion-free, so that numerical and linear equivalence coincide. Any fixed part of $|\Xi|$ is therefore supported on the seven null curves and orthogonal to $\Xi$; it would leave a moving part of negative square. Since $\Xi^2=0$, the system $|\Xi|$ is base point free and defines a morphism to a curve. The base of its Stein factorization is $\PP^1$, since $q(Z)=0$. If $\Xi\sim d\Xi_0$ for a general connected fibre $\Xi_0$, then $dK_Z\cdot\Xi_0=-2$, and $K_Z\cdot\Xi_0$ is even by adjunction. Thus $d=1$ and $\Xi_0$ is a smooth rational curve. The classes
\[
\Fc=3K-R,\qquad \Fc^\natural=3K^\natural-R^\natural
\]
are the corresponding fibre classes on the two surfaces. One checks $\Fc^2=0$ and $K\cdot\Fc=2$. The covers of a general fibre of the ruling are connected of genus two, since $R_Z\cdot\Xi=6$.

\emph{Every reducible fibre of the ruling contains either two $(-1)$-curves of multiplicity one or one $(-1)$-curve of multiplicity two.} Indeed, each component $A$ is a smooth rational curve of negative square, by the description of a ruling by blowups, and adjunction gives $H\cdot A=-K_Z\cdot A=2+A^2\ge0$. So each $(-1)$-curve contributes its multiplicity to $H\cdot\Xi=2$, and the remaining components are among the seven disjoint $(-2)$-curves. Each $(-1)$-component meets $R_Z$ with degree three, so by parity it must also meet a branch exceptional curve for each of the two double covers. Intersecting the fibre with its components now gives exactly the fibres
\[
2A_n+U_n+J_n\quad(n=\mathrm I,\mathrm{II}),\qquad A_i^++T_i+A_i^-\quad(i=1,2,3).
\]
If the fibre has a $(-1)$-component of multiplicity two, every neighbour of it has multiplicity one, and there are two of them; exactly one belongs to each branch set, so they are a $U$ and a $J$. If the fibre has two $(-1)$-components of multiplicity one, each of these end components meets just one neighbour, of multiplicity one. Since the $(-2)$-curves are disjoint, the two ends meet the same $(-2)$-curve, which must be a $T$ by the two parity conditions. All seven null curves are vertical, which accounts for the stated numbers of fibres.

Pulling back and blowing down gives integral curves of canonical degree one and square $-1$ on $S$. We denote them by $\Ga_n$ and $\Ga_i^\pm$, according to the corresponding component $A$. The double cover of each $A$ is integral, because it has a simple branch point at the exceptional neighbour lying in the branch locus. It has square $-2$ before blowing down and meets one exceptional curve of $\epsilon$ once. Thus
\begin{equation}\label{eq:fibres}
\Fc=2\Ga_n+C^+_n+C^-_n=\Ga_i^++\Ga_i^-\qquad(n=\mathrm I,\mathrm{II};\ i=1,2,3).
\end{equation}
In particular $R\cdot\Ga=3$ for each such component $\Ga$, and $\Ga_i^+\cdot\Ga_i^-=1$. The same description holds on $S^\natural$, with $U$ and $J$ interchanged. For an ordinary component $\Ga_i^\pm$, the inverse images on $V$ of this component and of the corresponding component on $S^\natural$ are the same divisor: both are the closure of the inverse image of the generic point of $A_i^\pm$, with multiplicity one. Both components avoid the respective nodes.

\section{Uniform cohomology bounds}\label{sec:cohbounds}

For a divisor $v\perp K$ write $\norm v^2=-v^2$; by the Hodge index theorem this is a positive definite form on $K^\perp$. A \emph{node degree} of a divisor is its intersection number with one of the contracted $(-2)$-curves. The following two lemmas replace the explicit cohomology computations for small twists that were carried out on the original Barlow surface in \cite{BBKS15}. They hold uniformly over the ordinary locus.

\begin{lemma}\label{lem:H1vanish}
Suppose that all node degrees of the divisor $D$ have absolute value at most one. Then $H^1(S,\cO_S(-D))=0$ whenever
\[
(K\cdot D,\ D^2)=(1,-1)\qquad\text{or}\qquad(K\cdot D,\ D^2)=(2,0).
\]
The first assertion also holds on $S^\natural$.
\end{lemma}

\begin{proof}
A nonzero class in $H^1(-D)=\Ext^1(\cO(D),\cO)$ gives a nonsplit extension
\[
0\longrightarrow\cO\longrightarrow W\longrightarrow\cO(D)\longrightarrow0,
\]
with $W$ locally free of rank two, $c_1(W)=D$ and $c_2(W)=0$.

\emph{Step 1: We show that every saturated rank-one subsheaf of $W$ has nonpositive canonical degree.} We claim that every saturated rank-one subsheaf $\cO(A)\subset W$ has $K\cdot A\le0$. It is a line bundle, by saturation on a smooth surface. If $K\cdot A>0$, then $\cO(A)$ maps nontrivially to $\cO(D)$, so $D-A$ has an effective representative $J$. Since the quotient $W/\cO(A)$ has the form $\cO(J)\otimes\cI_\xi$ for a finite subscheme $\xi$, we get $A\cdot J\le c_2(W)=0$. If $K\cdot J=0$, then $J=\sum b_CC$ is supported on the contracted curves, and the node degree bound gives
\[
A\cdot J=D\cdot J-J^2\ \ge\ \sum_C(2b_C^2-b_C),
\]
which is positive unless $J=0$; but $J=0$ would split the extension. The only remaining possibility is $K\cdot A=K\cdot J=1$ and $D^2=0$. Then $A^2\le1$ and $J^2\le-1$, since $J^2=1$ would give $J\sim K$. Equality throughout $0=D^2=A^2+J^2+2A\cdot J\le0$ forces $A\equiv K$ and $A\cdot J=0$, a contradiction.

\emph{Step 2: We show that $W$ is simple and that $\Hom(W,W(K))$ has dimension at least two.} Subtracting an eigenvalue from a nonscalar endomorphism of $W$ would give an endomorphism of rank one. Its kernel and its saturated image would both have nonpositive canonical degree, whereas $K\cdot D>0$. Hence $W$ is simple. Riemann--Roch gives $\chi(\cEnd W)=4\chi(\cO_S)+c_1^2-4c_2=4+D^2$, and therefore
\[
\dim\Hom\bigl(W,W(K)\bigr)=h^2(\cEnd W)\ge\chi(\cEnd W)-h^0(\cEnd W)=3+D^2\ge2 .
\]
All these maps are trace-free, since $p_g=0$.

\emph{Step 3: We show that every nonzero map $W\to W(K)$ has nonzero determinant.} Suppose a nonzero $\varphi\colon W\to W(K)$ has identically vanishing determinant. Then $\varphi^2=0$ by Cayley--Hamilton. Let $\cO(A)$ be the saturated kernel. The induced map from the quotient to $\cO(A+K)$ gives, after taking double duals, an effective divisor $J\sim2A+K-D$. This is impossible if $K\cdot D=2$. If $K\cdot D=1$ it forces $K\cdot A=0$ and $J$ to be supported on contracted curves. Since $A\cdot(D-A)\le0$,
\[
0\ \ge\ 4A\cdot(D-A)=D^2-(K-J)^2=-2-J^2 .
\]
Thus $J=0$ or $J=C$ is a single contracted curve. The first case gives $4A^2=-2$, which is absurd. In the second, $2A=D-K+C$ forces $D\cdot C=0$ by parity and the node degree bound, and then $A^2=-1$, contrary to $A\cdot K=0$ and adjunction parity.

\emph{Step 4: Some nonzero map $W\to W(K)$ vanishes at a base point of the bicanonical pencil, which is impossible.} Let $x$ be one of the simple base points of the bicanonical pencil from \cref{lem:bicanonical}. For every $\varphi$ as above, $\det\varphi\in H^0(2K)$ vanishes at $x$, so the trace-free endomorphism $\varphi(x)$ of the fibre $W_x$ is nilpotent. A linear subspace of trace-free $2\times2$ matrices consisting of nilpotent matrices has dimension at most one, since the determinant is a nondegenerate ternary quadratic form. As $\dim\Hom(W,W(K))\ge2$, some nonzero $\varphi$ vanishes at $x$. Its determinant is then a nonzero bicanonical section vanishing to order at least two at $x$, contradicting \cref{lem:bicanonical}.
\end{proof}

\begin{lemma}\label{lem:H1vanish2}
Let $D$ be a divisor with $K\cdot D=t\ge2$ and $D^2>(t-1)^2$, and suppose $D\cdot C\ge-1$ for every contracted curve $C$. Then $H^1(S,\cO_S(-D))=0$.
\end{lemma}

\begin{proof}
Riemann--Roch gives $\chi(D)=1+(D^2-t)/2>0$, and $K-D$ has negative canonical degree, so $D$ has an effective representative.

\emph{Step 1: We show that $D$ is $1$-connected.} Suppose $D=A+B$ with $A,B$ nonzero effective and $A\cdot B\le0$. One summand, say $A$, has positive square, and the other has $B^2\le0$, since two effective classes of positive square lie in the same positive cone and pair positively. Thus $A^2\ge D^2$, and the index theorem gives $K\cdot A>t-1$, hence $K\cdot B=0$. Writing $B=\sum b_CC$ as a combination of contracted curves gives
\[
A\cdot B=D\cdot B-B^2\ \ge\ \sum_C(2b_C^2-b_C)>0,
\]
a contradiction.

\emph{Step 2: We deduce that $H^0(\cO_D)=\C$, which gives the vanishing.} This also holds for a nonreduced representative. Given a section, subtract its constant value on one reduced component, and take a maximal subdivisor $A\le D$ on which the resulting section vanishes. If $B=D-A$ is nonzero, the section comes from $\cO_B(-A)$ and restricts nontrivially to every reduced component of $B$, by maximality. Thus $-A\cdot B\ge0$, which is impossible by $1$-connectedness. Now the exact sequence $0\to\cO(-D)\to\cO\to\cO_D\to0$ and $q=0$ give $H^1(-D)=0$.
\end{proof}

\section{Divisor classes on the resolution}\label{sec:divisors}

\subsection{Coordinates}

Set
\[
u=\tfrac12(R-K),\qquad e_i=\tfrac12\bigl(\Ga_i^+-\Ga_i^-\bigr)\quad(i=1,2,3).
\]
Then
\[
\Fc=2K-2u,\qquad \Ga_n=K-u+h_n,\qquad \Ga_i^\pm=K-u\pm e_i .
\]
For the positive form on $K^\perp$, the four vectors $u,e_1,e_2,e_3$ are orthonormal and orthogonal to the four node classes, by \eqref{eq:fibres}. For instance $u^2=\frac14(R^2-2K\cdot R+K^2)=-1$. The involution $g$ fixes these four vectors and exchanges the two curves in each node pair.

\emph{The divisor classes orthogonal to $K$ are obtained by gluing the lattice of node classes to a $D_4$ lattice.} The lattice $K^\perp\subset\Pic(S)$ is even and unimodular of rank eight, by Poincar\'e duality, Noether's formula, adjunction parity and $K^2=1$. The four node classes together with $\rho$ generate a primitive sublattice of determinant four. Indeed, its dual consists of the half-integral combinations of node classes with an even number of odd numerators, and every nontrivial discriminant class has odd square modulo two. Its orthogonal complement therefore also has determinant four, and it equals
\[
D_4=\Bigl\{z\in\Z^4:\ \textstyle\sum z_i\ \text{even}\Bigr\}
\]
in the coordinates $(u,e_1,e_2,e_3)$, since the vectors $-u\pm e_i$ already generate this lattice. Recall that in a unimodular lattice the projections onto the duals of primitive sublattices are surjective, by extension of integral linear forms. The quotient of $K^\perp$ by the orthogonal direct sum is therefore the graph of an isomorphism between the two discriminant groups.

On the node side, the discriminant classes are the even subsets of the four labels modulo complement. On the $D_4$ side, the dual lattice consists of vectors whose coordinates are all integral or all half-integral. The odd integral coset is paired with the subset consisting of one entire node pair, since $-u+h_n$ is integral in $K^\perp$. The two half-integral cosets are paired with the two remaining partitions. We can prescribe which is which by interchanging the two nodes of one pair. In particular, we may permute the $e_i$ and change their signs freely, provided we then label the nodes accordingly.

\subsection{Curves of canonical degree one}

We first check that \eqref{eq:fibres} accounts for all integral vertical curves of canonical degree one on $S$. Suppose $A$ is such a curve in a different fibre. It is disjoint from the four node curves and from all the $\Ga_i^\pm$. Since $u,e_1,e_2,e_3$ and the four node classes form a basis of $K^\perp\otimes\Q$, we can write $A\equiv K+au+\sum_{i=1}^3b_ie_i$. Then
\[
0=A\cdot\Ga_i^\pm=1+a\mp b_i\qquad(1\le i\le3),
\]
so $a=-1$ and $b_i=0$ for every $i$. This gives $A^2=0$, contrary to $A^2+K\cdot A\equiv0\pmod2$.

\begin{lemma}\label{lem:noRdeg}
There is no irreducible curve $A$ of canonical degree one with $R\cdot A=0$ or $R\cdot A=2$.
\end{lemma}

\begin{proof}
Write $A=K+v$ with $v\in K^\perp$. By the index theorem, parity and $|K|=\emptyset$, the square of $A$ is $-1$ or $-3$. The $u$-coordinate of $v$ is $(1-R\cdot A)/2=\pm\frac12$. Thus the four non-nodal coordinates of $v$ are half-integral, and by the integrality rule exactly one of the node degrees $m_C=A\cdot C$ in each pair is odd. These degrees are nonnegative. Since $\norm v^2\le4$ and the non-nodal coordinates contribute at least one, the two degrees in each pair differ by exactly one: the odd ones equal one, and the even ones are zero or two. Consequently $A$ and $gA$ are distinct, and
\[
A\cdot gA=A^2+\frac12\sum_{n=\mathrm I,\mathrm{II}}\bigl(m_{C^+_n}-m_{C^-_n}\bigr)^2=A^2+1 .
\]
This forces $A^2=-1$. If $R\cdot A=2$, then $\Fc\cdot A=1$, giving a finite morphism of degree one from the integral curve $A$ to $\PP^1$. It is an isomorphism by normality of $\PP^1$, contrary to $p_a(A)=1$.

It remains to rule out $R\cdot A=0$. Now $\norm v^2=2$, so $A$ meets one node curve from each pair once and avoids the other two, and these intersections are transverse. Let $A_V$ be the image on $V$ of the inverse image of $A$ under the double cover of $S$ branched on the four node curves. It is integral because of the simple branch points. It has $K_V\cdot A_V=2$ and $A_V^2=2A^2+2=0$, the last two units coming from the blowdowns. The divisors $A_V$ and $cA_V$ are distinct and linearly equivalent. Indeed, $gA-A$ is half the sum of the four node curves with suitable signs, which equals $\rho$ modulo integral node classes. The pullback of $\rho$ is the ramification divisor, so the difference becomes linearly trivial after blowing down. Distinctness follows from $gA\neq A$. Thus $A_V$ and $cA_V$ span a base point free pencil.

Since $A_V\cdot R_+=0$, some member of this pencil contains $R_+$. The canonical bundle of $V$ is ample, with $K_V\cdot R_+=1$ and $R_+^2=-3$. That member is therefore $R_++D$ with $D$ an integral curve, $D\cdot R_+=3$ and $D^2=-3$, so $D$ is a smooth rational curve. The involution $c$ preserves the pencil and the unique member through $R_+$. It acts nontrivially on $D$, since its only fixed curves are the disjoint curves $R_+,R_-$. At every intersection point with $R_+$ the tangent line of $D$ has eigenvalue $-1$, so all intersections are transverse. This gives three fixed points of a nontrivial involution of $\PP^1$, a contradiction.
\end{proof}

\emph{Subtracting node curves, we may assume that all node degrees of a divisor are $0$ or $1$ without changing $h^0$.} For any divisor whose node degrees lie in $\{-1,0,1\}$, subtracting a node curve of degree $-1$ leaves $h^0$ unchanged and replaces that degree by $1$. We call this \emph{normalizing the node degrees}, and call the positions of the nonzero node degrees the \emph{marks}. In particular, a divisor of canonical degree one with intersection $0$ or $2$ with $R$ is not effective, by \cref{lem:noRdeg}, since any residual components are nodal. A negative intersection with $R$ for such an effective divisor must equal $-3$.

\begin{lemma}\label{lem:fourmarks}
For every signed coordinate $x\in\{\pm e_1,\pm e_2,\pm e_3\}$,
\[
h^0(K-\rho)=0,\qquad h^0(2K+u+x-\rho)=0 .
\]
\end{lemma}

\begin{proof}
Blow up the four fixed points of $a$ on $V$. By the double cover formula, the canonical sections of this blowup are $H^0(K)\oplus H^0(K+\rho)$, and both summands vanish since $p_g(V)=0$. Multiplication by the section of $2\rho$ embeds $H^0(K-\rho)$ into the second summand, so $h^0(K-\rho)=0$.

For the second assertion put $\Ga=K-u-x$, one of the ordinary vertical components, and $D=3K-\Ga-\rho$. Suppose $D$ were effective. It could not contain $R$. Indeed, $D-R=\Fc-\Ga-\rho$ has fibre degree zero and canonical degree one. A vertical effective divisor of that degree has a unique component of positive canonical degree, occurring once. By \eqref{eq:fibres} it has at most two odd node degrees, and adding nodal components preserves their parity, whereas here all four are odd.

An effective $D$ would give an $a$-anti-invariant tricanonical section on $V$ that vanishes on the inverse image of $\Ga$ and is nonzero along both $R_\pm$. To see this, multiply a section of $3K-\Ga-\rho$ by the section of $\Ga$ and use the anti-invariant summand of the double cover over the complement of the nodes, where the cover is \'etale; sections extend over the missing points of $V$. Taking the $c$-anti-invariant component preserves both properties, since $c$ acts by $-1$ on $3K_V$ along each of its fixed curves and preserves the inverse image of $\Ga$. The resulting section is $b$-invariant, so it descends to a section of $3K^\natural$ on $S^\natural$ by crepancy. It contains the corresponding curve $\Ga^\natural$ and does not contain $R^\natural$.

The divisor $2K^\natural-\Ga^\natural$ has canonical degree one, square $-1$ and zero node degrees. By \cref{lem:H1vanish} and Serre duality, $H^1(3K^\natural-\Ga^\natural)=0$. Riemann--Roch gives $h^0(3K^\natural-\Ga^\natural)=1$, and the unique divisor is $R^\natural+(\Fc^\natural-\Ga^\natural)$. This contradicts the nonvanishing along $R^\natural$.
\end{proof}

\subsection{The choices of signs}\label{subsec:signs}

We refer to the six signed coordinates as $x,y,z$, with signs specified as needed; \emph{distinct axes} means different underlying indices. For $n=\mathrm I,\mathrm{II}$ let
\[
P_n=\bigl\{x\in\{\pm e_1,\pm e_2,\pm e_3\}:\ h^0(K+h_n+x)>0\bigr\}.
\]

\emph{Each $P_n$ has at most one element.} Every integral vertical component $\Ga$ of canonical degree one has $h^0(K+\Ga)=1$, by adjunction and $p_g=q=0$. For $x\in P_n$, the unique divisor of $|K+\Ga_n|$ contains $K-u-x$, since $(K+h_n+x)+(K-u-x)=K+\Ga_n$. Two distinct such components would exhaust the canonical degree of this divisor, leaving only nodal components, whereas its fibre degree is two.

Similarly, for fixed $x$ at most one signed coordinate $y$ on a different axis has $K+x+y$ effective; this follows by applying the same reasoning to $|K+(K-u+x)|$. If $x\in P_n$ there is no such $y$, since the unique member of $|K+(K-u+x)|$ already contains $\Ga_n+C^+_n+C^-_n$, the residual divisor to $K+h_n+x$ in that system.

We need one more choice in the event that $P_{\mathrm I}=\{y\}$ and $P_{\mathrm{II}}=\{-y\}$.

\begin{lemma}\label{lem:extrachoice}
For fixed signed $y$, one can choose $x$ among the four signed coordinates on the other two axes so that
\[
h^0\bigl(2K+u+y+x+h_{\mathrm{II}}\bigr)=0 .
\]
\end{lemma}

\begin{proof}
Put $D_x=2K+u+y+x+h_{\mathrm{II}}$. All four candidates have $R\cdot D_x=0$. An effective representative cannot contain $R$, because $D_x-R$ would be vertical of canonical degree one with two nonzero ordinary coordinates $x,y$, which is impossible by \eqref{eq:fibres}. Thus all representatives are disjoint from $R$, and each has a single component of positive degree, of multiplicity one, by \cref{lem:noRdeg}.

Suppose all four were effective. Pairing the opposite choices on each axis gives two distinct divisors in $|N|$, where
\[
N=4K+2u+2y+2h_{\mathrm{II}} .
\]
They are distinct because their components of positive degree have distinct projections modulo the node classes. Now $g$ fixes every $D_x$ in $\Pic(S)$. Choose the linearization that is trivial on $R$, and average a nonzero section with its transform; the restriction to $R$ remains nonzero. The products of these invariant sections still have distinct divisors, and the induced linearizations on $N$ agree globally, since their ratio is a character trivial on $R$. As $\cO_R(N)$ is trivial, some nonzero invariant linear combination vanishes on $R$. Its image in $H^0(R,\cO_R(N-R))$ is zero, because the conormal character is $-1$. Thus it vanishes to order at least two along $R$, which would make
\[
N-2R=2(K-u+y)-C^+_{\mathrm{II}}-C^-_{\mathrm{II}}
\]
effective. But $|2(K-u+y)|$ consists only of twice the corresponding negative vertical component, which does not contain $C^\pm_{\mathrm{II}}$. This contradiction proves the claim.
\end{proof}

\section{Two exceptional collections covering the family}\label{sec:collections}

\subsection{The two lists}

In both lists put $(d_1,\dots,d_{11})=(0,1,1,0,0,1,0,0,0,0,0)$. For a signed permutation $(x,y,z)$ of the three axes set
\[
L_i=d_iK+v_i,\qquad v_i=\frac{w_{i0}u+w_{i1}x+w_{i2}y+w_{i3}z}{2}-\frac12\sum_{j\in I_i}C_j ,
\]
where $w_i=(w_{i0},w_{i1},w_{i2},w_{i3})$ and $I_i\subset\{1,2,3,4\}$ are given in \cref{tab:lists}. In the table, strings denote individual digits, with $\ob=-1$. The four contracted curves are labelled $C_1,\dots,C_4$. The two node pairs, in the order $\mathrm I,\mathrm{II}$, are labelled $\{1,3\},\{2,4\}$ in List~I and $\{1,2\},\{3,4\}$ in List~II. We label within pairs so that the coset of $(u+x+y+z)/2$ is glued to the subset $\{1,2\}$ in List~I and to $\{1,3\}$ in List~II. The integrality rule of \cref{sec:divisors} then makes every entry integral.

\begin{table}[ht]
\centering
\renewcommand{\arraystretch}{1.15}
\begin{tabular}{c c | c c | c c}
\toprule
 & & \multicolumn{2}{c|}{List I} & \multicolumn{2}{c}{List II}\\
$i$ & $d_i$ & $w_i$ & $I_i$ & $w_i$ & $I_i$\\
\midrule
1 & 0 & $0000$ & $\emptyset$ & $0000$ & $\emptyset$\\
2 & 1 & $2200$ & $1234$ & $2220$ & $34$\\
3 & 1 & $2020$ & $1234$ & $2200$ & $1234$\\
4 & 0 & $1111$ & $12$ & $1111$ & $13$\\
5 & 0 & $0000$ & $1234$ & $0200$ & $34$\\
6 & 1 & $311\ob$ & $34$ & $311\ob$ & $24$\\
7 & 0 & $2000$ & $24$ & $2200$ & $\emptyset$\\
8 & 0 & $2000$ & $13$ & $2000$ & $34$\\
9 & 0 & $1111$ & $34$ & $1111$ & $24$\\
10 & 0 & $111\ob$ & $23$ & $111\ob$ & $23$\\
11 & 0 & $111\ob$ & $14$ & $111\ob$ & $14$\\
\bottomrule
\end{tabular}
\vspace{4pt}
\caption{The two lists of line bundles $L_i=d_iK+v_i$.}
\label{tab:lists}
\end{table}

\begin{proposition}\label{prop:collections}
On every Barlow surface $S$ in the ordinary locus one can make the choices in \cref{tab:lists} so that the sequence $(L_1,\dots,L_{11})$ is exceptional. For either list with these choices, $\Hom(L_i,L_j)=0$ for $i<j$. In each column of node degrees the values are $0,1$, and each pair of distinct columns realizes all four combinations.
\end{proposition}

\begin{proof}
The last assertion follows from the marks. For $i<j$ put $d=d_j-d_i$ and $v=v_j-v_i$. Direct subtraction gives
\[
\norm v^2=\frac14\sum_{\nu=0}^3(w_{j\nu}-w_{i\nu})^2+\frac12\,\bigl|I_i\triangle I_j\bigr|=2+d+d^2 .
\]
Thus $\chi(L_i-L_j)=0$ by Riemann--Roch, so it suffices to show that $\Hom(L_j,L_i)=0$ and $\Ext^2(L_j,L_i)=0$; the remaining reverse $\Ext^1$ then vanishes by the Euler characteristic. We also want the forward Hom to vanish. The tests are as follows.
\begin{itemize}
\item For $d=0$ we need $K+v$ to be ineffective, and for $d=-1$ we need $K-v$ to be ineffective. All additional tests of degree zero involve classes of nonzero norm with node degrees of absolute value at most one, and these cannot be effective.
\item For $d=1$ we need $2K+v$ to be ineffective, by duality, and for the forward Hom we want $K+v$ to be ineffective. Every test with $d=1$ has $(K+v)\cdot R=-1$ or $-2$, so the latter is automatic.
\end{itemize}
This accounts for all Hom conditions, including the reverse $\Ext^2$.

In each list there are fifty tests of the form $K+r$ with $\norm r^2=2$, where $r=v$ for $d=0$ and $r=-v$ for $d=-1$. Their counts by intersection with $R$ are:
\begin{center}
\begin{tabular}{c|cccc}
$(K+r)\cdot R$ & $-1$ & $0$ & $1$ & $2$\\
\hline
number & $9$ & $21$ & $13$ & $7$
\end{tabular}
\end{center}
By \cref{lem:noRdeg} and the remark on normalization, only the tests with intersection one require further attention. The five tests $2K+v$ with $\norm v^2=4$ have intersection $-1$ twice and $0$ three times with $R$. In the former case, subtracting $R$ gives canonical degree one and intersection two with $R$, which is impossible by the same lemma. For the remaining tests, after normalizing the node degrees, the following table records all possibilities without repetition. Here $n$ ranges over both special fibres, and the entries are the vectors to be added to $K$ (rows ``$r$'') or to $2K$ (rows ``$v$'').
\begin{center}
\small
\renewcommand{\arraystretch}{1.2}
\begin{tabular}{l|l|l}
 & List I & List II\\
\hline
$r$ with four marks & $-\rho$ & $-\rho$\\
$r$ with no marks & $y-x$ & $x+y$\\
$r$ with two marks & $h_n+x,\ h_n+y,\ h_n-z$ & $h_n+x,\ h_n-z,\ h_{\mathrm{II}}-x,\ h_{\mathrm{II}}+y,\ h_{\mathrm I}-y$\\
$v$ with four marks & $u+x-\rho,\ u+y-\rho,\ u-z-\rho$ & $u+x-\rho,\ u-z-\rho$\\
$v$ with two marks & none & $u+x+y+h_{\mathrm{II}}$
\end{tabular}
\end{center}
One obtains these entries by taking the indicated signed coordinate differences and replacing the nodal part by $-\frac12\sum_{\alpha\in I_i\triangle I_j}C_\alpha$. All the four-mark cases follow from \cref{lem:fourmarks}.

\emph{Case 1: $P_{\mathrm I}$ and $P_{\mathrm{II}}$ do not contain opposite choices on one axis.} Choose a sign on each axis outside $P_{\mathrm I}\cup P_{\mathrm{II}}$, and designate one of the three resulting vectors as $y$. By the uniqueness proved in \cref{subsec:signs}, at most one of the other two choices of $x$ makes $K+y-x$ effective. Choose the other one as $x$, and the remaining vector as $-z$. Then all tests of List~I are avoided: the two-mark tests because the relevant vectors lie outside $P_n$, and the no-mark test by the choice of $x$.

\emph{Case 2: $P_{\mathrm I}=\{y\}$ and $P_{\mathrm{II}}=\{-y\}$.} Use List~II, with $x$ supplied by \cref{lem:extrachoice} and either sign on the remaining axis for $z$. All two-mark tests are avoided, and $K+x+y$ is ineffective since $y\in P_{\mathrm I}$.
\end{proof}

\subsection{The original collection}\label{subsec:BBKS}

We now check the forward Hom condition for the original sequence of \cite{BBKS15} and for its parallel transports within the ordinary determinantal family. Since $p_g=q=0$, the first Chern class identifies $\Pic(S)$ with $H^2(S,\Z)$. By \cref{sec:barlowgeom}, $R$ and the exceptional curves persist in the family, the latter up to relabelling, so their intersections with the transported classes are constant. In the original indexing, \cite[Props.~4.12, 4.18, 4.19, 4.22]{BBKS15} give \cref{tab:BBKS}.

\begin{table}[ht]
\centering
\renewcommand{\arraystretch}{1.15}
\begin{tabular}{c|cc|cccc}
\toprule
$i$ & $K\cdot L_i$ & $R\cdot L_i$ & $C^+_{\mathrm I}$ & $C^-_{\mathrm I}$ & $C^+_{\mathrm{II}}$ & $C^-_{\mathrm{II}}$\\
\midrule
1 & 0 & 0 & 1 & 1 & $-1$ & $-1$\\
2, 4 & 0 & 0 & 0 & 0 & $-1$ & $-1$\\
3, 7 & 1 & $-1$ & 0 & 0 & 0 & 0\\
5 & 0 & $-1$ & 1 & 0 & 0 & $-1$\\
6 & 0 & $-1$ & 0 & 1 & $-1$ & 0\\
8 & 0 & $-1$ & 1 & 0 & $-1$ & 0\\
9 & 0 & $-1$ & 0 & 1 & 0 & $-1$\\
10 & 0 & 0 & 0 & 0 & 0 & 0\\
11 & 0 & $-2$ & 0 & 0 & $-1$ & $-1$\\
\bottomrule
\end{tabular}
\vspace{4pt}
\caption{Intersection numbers for the collection of \cite{BBKS15}; the last four columns are node degrees.}
\label{tab:BBKS}
\end{table}

For the specialization used in \cite[Rem.~4.13]{BBKS15}, the four exceptional curves specialize to distinct effective roots, by constancy of intersections and the description of the effective roots in \cite[Prop.~5.2]{BBKS15}. The curve $R$ is given by the minus line in the quotient construction. Thus the intersections displayed in \cref{tab:BBKS} of the lifted line bundles with these classes are unchanged. Each pair of node columns realizes all four combinations.

If $i<j$ and $K\cdot(L_j-L_i)=1$, then $R\cdot(L_j-L_i)$ is $-1$ or $0$, and both exclude effectivity by \cref{lem:noRdeg} and the remark following it. In canonical degree zero the norm squared is two and the node degrees have absolute value at most one, which again excludes effectivity. Negative canonical degree is automatic. This proves the vanishing of the forward Hom everywhere in the family, independently of exceptionality.

\section{Degree-one arrows}\label{sec:arrows}

From now on we fix either of the collections constructed in \cref{prop:collections}, or any exceptional transport of the collection of \cite{BBKS15}. We shall only use the following properties: the sequence is exceptional, contains $\cO_S$, has $d_i=K\cdot L_i\in\{0,1\}$, and has vanishing forward Hom; the degrees at each node take two consecutive values; and any two node columns realize all four combinations. We apply Part I with $E_i=L_i$, $d=11$, $X=S$, $G=1$, and $f\colon S\to Y$ the canonical model. Recall that $\omega_S=f^*\omega_Y$ with $\omega_Y$ ample and invertible, and $Rf_*\cO_S=\cO_Y$.

Call a triple $(i,j,a)$ \emph{admissible} if either $a=0$ and $i<j$, or $a\ge1$ and the indices are arbitrary. Write $i\prec j$ if $(d_i,i)<(d_j,j)$ in the lexicographic order. This auxiliary order is used only for bookkeeping; it does not change the order of the mutations.

\begin{proposition}\label{prop:arrows}
Let $(i,j,a)$ be an admissible triple. Then $\Hom(L_i,L_j(-a))=0$, and if $\Ext^1(L_i,L_j(-a))\neq0$, then $i\prec j$. Moreover, if $a>0$ and this group is nonzero, then $(d_i,d_j)=(0,1)$ and $a\le2$.
\end{proposition}

\begin{proof}
For $a=0$ the vanishing of Hom was proved in \cref{sec:collections}. A violation of the order would require $d_i=1$ and $d_j=0$. Then $D=L_i-L_j$ has $K\cdot D=1$ and $D^2=-1$ by semiorthogonality, so \cref{lem:H1vanish} gives the assertion.

For $a\ge1$ and $i=j$ the claim follows from nefness of $K$ and Kawamata--Viehweg vanishing. For distinct indices set
\[
D=aK+L_i-L_j=tK+v,\qquad t=a+d_i-d_j,\qquad v\cdot K=0 ,
\]
so that $\Ext^q(L_i,L_j(-a))=H^q(-D)$. By the Euler characteristic calculation of \cref{prop:collections}, $\norm v^2=2$ or $4$. For $t>0$, $-D$ has negative canonical degree and no sections. For $t=0$ the nonzero norm and the node degrees exclude sections, as before. For $\norm v^2=2$ we have $H^1(-D)=0$ for all $t\ge1$, by \cref{lem:H1vanish} for $t=1$ and by \cref{lem:H1vanish2} for $t\ge2$. For $\norm v^2=4$ the same holds for $t\ge2$, by the second case of \cref{lem:H1vanish} for $t=2$ and by \cref{lem:H1vanish2} for $t\ge3$, using $t^2-4>(t-1)^2$. If $a\ge3$ then $t\ge2$. If $a\ge1$ and $d_i\ge d_j$, then either $t\ge2$, or $d_i=d_j$ and $\norm v^2=2$. This proves both assertions.
\end{proof}

A nonzero group $\Ext^1(L_i,L_j(-a))$ for an admissible triple is called a \emph{degree-one arrow} from $i$ to $j$ of twist $a$. A chain of such arrows has at most ten edges, since the indices increase strictly in the order $\prec$. The degrees $d_i$ never decrease along a chain, and each arrow of positive twist requires a jump from $0$ to $1$. Thus at most one arrow in a chain has positive twist, and
\begin{equation}\label{eq:totaltwist}
\text{the total twist of a chain of degree-one arrows is at most } 2 .
\end{equation}

\section{Mutation and the highest cohomological degree}\label{sec:barlowmutation}

Write $\cA=\cA_S$ and let $\Pj,\Rj,\Tf$ be as in \cref{sec:framework}. All cone calculations can be carried out with the usual enhancement on the individual surface, for example by composing the kernels of the mutation functors. By \cref{lem:Tserre},
\[
\Tf=\SSf_\cA^{-1}[2],\qquad \Tf^{-1}F=(\Rj F)(1)\qquad(F\in\cA).
\]
For an object $B$ set
\[
u_i(B)=\sup_{l\ge1}\topd\RHom\bigl(L_i,B(l)\bigr),\qquad u(B)=\max_iu_i(B),
\]
and for an object $A$ set
\[
v_i(A)=\sup_{l\ge1}\topd\RHom\bigl(A,L_i(l+1)\bigr),\qquad v(A)=\max_iv_i(A).
\]
All these suprema are bounded above. For any bounded coherent complex $D$ on $S$ and $l\gg0$, the projection formula and Serre vanishing give $H^q(S,D(l))\cong H^0\bigl(Y,(\mathcal H^qRf_*D)(l)\bigr)$. By global generation, the largest $q$ with nonzero cohomology is then $\topd Rf_*D$.

The difference from Part II is that we keep track of individual indices $i$. On $Y$ the top cohomology of $Rf_*(L_i^\vee\otimes B)$ may depend on $i$, through the degrees of $L_i$ on the exceptional curves.

\begin{lemma}\label{lem:barlow-monotone}
For $F\in\cA$, both $u(\Tf^{-s}F)$ and $v(\Tf^rF)$ are nonincreasing in $s$ and $r$. If they stabilize at finite values $u$ and $v$ respectively, then for all sufficiently large $s$ and $r$,
\[
u=\max_i\topd Rf_*\bigl(L_i^\vee\otimes\Tf^{-s}F\bigr),\qquad v=\max_i\topd Rf_*\bigl((\Tf^rF)^\vee\otimes L_i\bigr).
\]
Each assertion is independent of the stabilization of the other sequence.
\end{lemma}

\begin{proof}
For $B\in\cA$ consider the triangle $\Tf^{-1}B\to B(1)\to H$. Expanding the right mutations, $H$ has a filtration with terms indexed by $j_1<\dots<j_h$, $h\ge1$, of the form
\[
\RHom(B,L_{j_1})^*\otimes\bigotimes_{\nu=2}^{h}\RHom\bigl(L_{j_{\nu-1}},L_{j_\nu}\bigr)^*\otimes L_{j_h}(1)\,[1-h].
\]
By Serre duality the first factor has $\topd\le u_{j_1}(B)-2$. Each subsequent dual factor has $\topd\le-1$, since forward Hom vanishes, which cancels the increase from one shift $[-1]$. Applying $\RHom(L_i,H(l))$ with $l\ge1$ adds at most one, because the last pairing $\RHom(L_i,L_{j_h}(1+l))$ is dual, up to shift, to $\RHom(L_{j_h},L_i(-l))$, whose $\Hom$ vanishes by \cref{prop:arrows}. Hence the top degree of $\RHom(L_i,H(l))$ is at most $u(B)-1$.

For equality at a finite value we need $u_{j_1}(B)=u(B)$, and every factor must attain its bound. That means every intermediate factor has nonzero $\Ext^1$, and so does the final pairing. Thus there is a chain of degree-one arrows
\[
j_1\prec\cdots\prec j_h\prec i ,
\]
where the final arrow uses the positive gap $l$. The long exact sequence of the triangle gives monotonicity.

Let $B_s=\Tf^{-s}F$ and suppose the values stabilize at $u\in\Z$. Choose the earliest index $i$ in the order $\prec$ that attains $u_i(B_s)=u$ for infinitely many $s$. For all sufficiently large $s$ no earlier index attains $u$, so the equality case above is excluded, and for every $l\ge1$
\[
\Ext^u\bigl(L_i,B_{s+1}(l)\bigr)\cong\Ext^u\bigl(L_i,B_s(l+1)\bigr).
\]
Fixing such an $s$ and iterating shows that arbitrarily high twists of $B_s$ attain $u$ at $i$. Serre vanishing on $Y$ proves the first equality.

For the second, consider the reversed dual collection $L_{11}^\vee,\dots,L_1^\vee$ and write $\Tf'$ for its functor. Serre duality identifies the vanishing of $\RHom(L_i,F)$ with that of $\RHom(L_i^\vee,F^\vee(1))$, so $D(F)=F^\vee(1)$ takes $\cA$ to the new right orthogonal. Dualizing the mutation triangles gives $D\Tf\cong(\Tf')^{-1}D$, and
\[
\RHom\bigl(L_i^\vee,D(F)(l)\bigr)\cong\RHom\bigl(F,L_i(l+1)\bigr).
\]
The degree-one arrows are reversed, so the first argument with the opposite order proves the second equality.
\end{proof}

\subsection{Counting evaluations}

For $F,F'\in\cA$ fix $r,s\ge0$, set $A=\Tf^rF$, $B=\Tf^{-s}F'$ and $t=m-r-s>0$. As in \cref{subsec:counting}, $\RHom(\Tf^mF,F')\cong\RHom(\Tf^tA,B)$ is computed by a spectral sequence with the terms \eqref{eq:chainterm}, now with $E_i=L_i$. Terms with $b=0$ vanish after pairing, since $B\in\cA$. Put $w=u(B)+v(A)$, and let $p$ be the number of intermediate factors of \eqref{eq:chainterm} with vanishing $\Ext^1$.

\begin{proposition}\label{prop:barlowbound}
For a term of length $\ell\ge1$,
\begin{equation}\label{eq:barlowbound}
\topd\RHom(\text{term},B)\le w-1-p,\qquad \ell\le 11(p+1).
\end{equation}
If $p=0$, then $\sum_{\nu=2}^\ell j_\nu\le2$, and hence $j_1+b\ge t-2$. The length-zero part is $R\Gamma\bigl(Y,Rf_*(A^\vee\otimes^LB)(t)\bigr)$.
\end{proposition}

\begin{proof}
By duality, the first factor starts in degree at least $2-v(A)$. Each intermediate factor $\RHom(L_{i_\nu},L_{i_{\nu-1}}(-j_\nu))$ comes from an admissible triple, so its $\Hom$ vanishes by \cref{prop:arrows}. It therefore starts in degree at least one, and in degree at least two if it is counted by $p$. After dualizing, the shift $[\ell]$ contributes $\ell$, so the top degree is at most
\[
(v(A)-2)-(\ell-1)-p+u(B)+\ell=w-1-p .
\]
An intermediate factor with nonzero $\Ext^1$ is a degree-one arrow from $i_\nu$ to $i_{\nu-1}$, so $i_\nu\prec i_{\nu-1}$. Cutting the chain at the $p$ factors with vanishing $\Ext^1$ leaves $p+1$ chains of degree-one arrows, each with at most eleven vertices when read from $i_\ell$ towards $i_1$. Hence $\ell\le11(p+1)$. For $p=0$ the whole chain is a chain of degree-one arrows, and \eqref{eq:totaltwist} gives $\sum_{\nu\ge2}j_\nu\le2$.
\end{proof}

\section{The ordinary double points and the orbit bound}\label{sec:nodes}

\subsection{A calculation at a node}

Fix a node $y\in Y$ and set $R_y=\widehat{\cO}_{Y,y}=\C[[x_1,x_2]]^{\mu_2}$, where the involution negates both coordinates. Write $X_y=S\times_Y\operatorname{Spec}R_y$. This is the base change of the resolution $\operatorname{Tot}\cO_{\PP^1}(-2)$ of the affine quadratic cone: blowing up the vertex resolves the cone with a single exceptional $(-2)$-curve, which gives the minimal resolution. The projection $\pi\colon X_y\to\PP^1$ is affine, since completion on the affine base is affine.

Any line bundle of degree $d$ on the exceptional curve $C$ becomes $\pi^*\cO_{\PP^1}(d)$ on $X_y$. To see this, reduce to degree zero and lift a trivialization on $C$ successively to its thickenings, using $H^1(C,\cO_C(2k))=0$ for $k\ge1$. The powers of the ideal of $C$ give the formal neighbourhood over the closed point, and formal functions and completeness give a section realizing these lifts; its zero set is empty by properness over the local base. Similarly, for a line bundle $N$ of degree at least $-1$ on each contracted curve,
\begin{equation}\label{eq:Rfvanish}
R^{>0}f_*N=0,
\end{equation}
since $H^1(C,\cO_C(d+2k))=0$ for $k\ge0$ and $d\ge-1$. This applies to every $L_i^\vee\otimes L_j$, including the pairings with $\cO_S$, because the node degrees of the collection take two consecutive values.

Choose one representative for each of the two degrees at $y$ and let $W$ be their direct sum on $X_y$. We use the following calculation, with all derived Homs taken on $X_y$. We let $\End(W)$ act on $\RHom(W,B)$ on the right, and on $\RHom(A,W)$ on the left, by composition.

\begin{lemma}\label{lem:node}
Put $\Lambda=\End(W)$. Then $\Lambda\cong\C[[x_1,x_2]]\rtimes\mu_2$, with the two projections of $W$ corresponding to the two characters of $\mu_2$. For perfect complexes $A,B$ on $X_y$, composition gives an isomorphism
\begin{equation}\label{eq:nodetensor}
\RHom(W,B)\otimes^L_\Lambda\RHom(A,W)\ \cong\ \RHom(A,B).
\end{equation}
If the top cohomology modules of the two factors are nonzero, in degrees $u$ and $v$, and are supported on opposite single idempotents, then $H^{u+v-1}\RHom(A,B)\neq0$.
\end{lemma}

\begin{proof}
Up to a common twist, $W=\pi^*(\cO\oplus\cO(1))$. There are no higher self-extensions, by the same calculation as \eqref{eq:Rfvanish}. The diagonal entries of $\Lambda$ are $R_y$, and the two off-diagonal entries are the module of odd power series. Indeed, before completion the entries are the sums of $H^0(\PP^1,\cO(2k+d))$ over $k\ge0$, for $d=0,1,-1$, with multiplication of polynomials, and completion gives the stated entries by flat base change. These are precisely the blocks of the skew group algebra under the idempotents $(1\pm g)/2$, where $g$ is the nontrivial element of $\mu_2$.

The functor $\RHom(W,-)$ detects zero objects. Indeed, after removing the common twist, vanishing says that $R\pi_*F$ and $(R\pi_*F)(-1)$ have zero derived global sections. The resolution of the diagonal on $\PP^1$ then gives $R\pi_*F=0$, hence $F=0$ because $\pi$ is affine. Every finite $\Lambda$-module is perfect: over the regular power series ring it has a finite projective resolution, and it is a direct summand of the module induced from its restriction, by averaging. Thus $\RHom(W,B)$ is a perfect right module, by properness and boundedness. The evaluation map $\RHom(W,B)\otimes^L_\Lambda W\to B$ becomes an isomorphism after applying $\RHom(W,-)$, by the calculation on finite projectives, and is therefore an isomorphism. Applying $\RHom(A,-)$ gives \eqref{eq:nodetensor}.

Both variables interchange the idempotents. A finite module supported on one idempotent is a sum of copies of the corresponding simple module. The equivariant Koszul resolution of the residue field has two copies of the opposite character in homological degree one, and the original character in degrees zero and two. Tensoring with the opposite simple module kills both differentials. In particular the first Tor group of two opposite simples, one right and one left, has dimension two. In the spectral sequence
\[
E_2^{-p,q}=\bigoplus_{i+j=q}\Tor^\Lambda_p\bigl(H^i\RHom(W,B),H^j\RHom(A,W)\bigr)\ \Longrightarrow\ H^{q-p}\RHom(A,B),
\]
the nonzero term at $(-1,u+v)$ has no incoming differential, since there is nothing with $q>u+v$, and no outgoing differential, since the columns with positive index are empty.
\end{proof}

\subsection{The orbit bound}

\begin{lemma}[Orbit bound for Barlow surfaces]\label{lem:barlow-orbitbound}
Let $F,F'\in\cA$ and suppose $\Ext^a(\Tf^mF,F')=0$ for all $a>0$ and $m\gg0$. Then there exist $r,s\ge0$ such that
\[
u(\Tf^{-s}F')+v(\Tf^rF)\le1 .
\]
\end{lemma}

\begin{proof}
If one sequence tends to $-\infty$ there is nothing to show. Otherwise fix $r,s$ in the stable range of \cref{lem:barlow-monotone}, with $A,B,t$ as above. Put $u=u(B)$, $v=v(A)$, $w=u+v$, and
\[
\cC_i=\mathcal H^uRf_*\bigl(L_i^\vee\otimes B\bigr),\qquad \cD_i=\mathcal H^vRf_*\bigl(A^\vee\otimes L_i\bigr).
\]
By \cref{lem:barlow-monotone}, each of the two families has a nonzero member. Suppose, for a contradiction, that $w\ge2$.

\emph{Case 1: some index $i$ has both $\cC_i$ and $\cD_i$ nonzero.} Suppose first that $\cC_i$ and $\cD_i$ are both nonzero for some $i$. Choose a closed point $y\in\Supp\cD_i$, and fix $a$ such that the ideal sheaf $\cI_y(a)$ is globally generated. For $j+b=t$ with $j-a$ and $b$ sufficiently large, the summand of length one and total degree $w-1$ indexed by $(i,j,b)$ is
\begin{equation}\label{eq:barlowlengthone}
H^0\bigl(Y,\cD_i(j+1)\bigr)\otimes H^0\bigl(Y,\cC_i(b)\bigr).
\end{equation}
Indeed, by the degree bounds in \eqref{eq:barlowbound}, the only contribution in this degree is
\[
\Ext^{2-v}\bigl(L_i,A(-j)\bigr)^*\otimes\Ext^u\bigl(L_i,B(b)\bigr),
\]
and Serre duality on $S$ together with Serre vanishing on $Y$ gives \eqref{eq:barlowlengthone}. Evaluate the first factor at $y$, leaving the second unchanged. By global generation this map is surjective with nonzero target for each such splitting $t=j+b$, and the rank of the direct sum of these projections grows at least linearly with $t$.

We show that, after this projection, the image of the differential from length zero has bounded rank. Put $\mathcal G=\mathcal H^{w-2}Rf_*(A^\vee\otimes^LB)$, and denote by $d_{j,b}$ the component of the differential from $\Ext^{w-2}(A,B(t))$ to \eqref{eq:barlowlengthone}. For $\lambda\in H^0(Y,\cI_y(a))$ and $h\in\Ext^{w-2}(A,B(t-a))$ we have, up to the sign of the cone,
\begin{equation}\label{eq:linearity}
d_{j,b}(\lambda h)=(\lambda\otimes1)\,d_{j-a,b}(h).
\end{equation}
Indeed, before Serre duality the differential is precomposition with the evaluation map of the mutation triangle. Evaluating against $\xi\in\Ext^{2-v}(L_i,A(-j))$ gives
\[
(\lambda h)(-j)\circ\xi=h(a-j)\circ(\lambda\xi)\qquad\text{in }\Ext^u\bigl(L_i,B(b)\bigr).
\]
Under Serre duality, the transpose of multiplication by $\lambda$ on $\xi$ is multiplication by $\lambda$ as a map
\[
H^0\bigl(Y,\cD_i(j-a+1)\bigr)\longrightarrow H^0\bigl(Y,\cD_i(j+1)\bigr).
\]
This proves \eqref{eq:linearity}.

Every such product therefore maps to zero after evaluation at $y$. For $t\gg0$ the source of the differential is $H^0(Y,\mathcal G(t))$, and these products span $H^0(Y,(\cI_y\mathcal G)(t))$; this follows by applying Serre vanishing to the kernel of the surjection $H^0(Y,\cI_y(a))\otimes\mathcal G(-a)\to\cI_y\mathcal G$, where $\cI_y\mathcal G$ denotes the image in $\mathcal G$. Thus all the projected components together factor through the single fibre $\mathcal G(t)\otimes\kappa(y)$, whose dimension is bounded, even when $y$ is a node. Consequently, for every large $t$ some class of degree $w-1$ survives the incoming differential. No higher differential reaches length one, and all possible targets of total degree $w$ vanish by \eqref{eq:barlowbound}. Since $w-1>0$, this contradicts the assumed vanishing.

\emph{Case 2: no index is common.} Suppose no index is common. Then all the nonzero $\cC_i$ and $\cD_i$ are supported at nodes, since away from the nodes changing $i$ only tensors by a line bundle. At a node, whether the completed stalk of either sheaf vanishes depends on $i$ only through the degree of $L_i$ on the contracted curve. If some $\cD_i$ and some $\cC_j$ had nonzero stalks at distinct nodes, the property of the node columns would supply a single line bundle of the collection realizing both degrees, hence a common index. Therefore all nonzero sheaves in both families are supported at a single node. At that node, the indices with $\cC_i\neq0$ have one of the two possible degrees on the exceptional curve, and those with $\cD_i\neq0$ have the other.

By flat base change to the completed local ring, the two factors in \eqref{eq:nodetensor} have top cohomology in degrees $u$ and $v$ respectively, supported on disjoint single idempotents. \Cref{lem:node} gives $\mathcal H^{w-1}Rf_*(A^\vee\otimes^LB)\neq0$. By Serre vanishing and global generation, the length-zero part now has nonzero cohomology in degree $w-1$ for every large $t$. It has no incoming differential, and all targets of outgoing differentials vanish by \eqref{eq:barlowbound}. This is again a contradiction.
\end{proof}

\section{The test object and the proof of the Barlow theorem}\label{sec:barlowproof}

\begin{proposition}\label{prop:barlowtest}
There exist a rank-two vector bundle $M_Y$ on $Y$ and an object $F\in\cA$ such that $\Ext^a(\Tf^mF,F)=0$ for all $a>0$ and $m\gg0$. Moreover, there is a surjection of graded algebras with nilpotent kernel
\[
R(F)_{\ge N}\ \onto\ \bigoplus_{m\ge N}H^0\bigl(Y,\cEnd(M_Y)(m)\bigr)\qquad(N\gg0).
\]
\end{proposition}

\begin{proof}
Choose $a$ so large that all $L_i^\vee(l)$ have no higher cohomology for $l\ge a$, using \eqref{eq:Rfvanish} and Serre vanishing. For $b\gg a$ take a general map on $Y$ with kernel $M_Y$:
\[
0\longrightarrow M_Y\longrightarrow\cO_Y(a)^{\oplus3}\xrightarrow{\ \mu\ }\cO_Y(b)\longrightarrow0 .
\]
It is surjective, since three general sections of the ample and globally generated $\omega_Y^{b-a}$ have no common zero. Put $M=f^*M_Y$.

We may arrange that $\Hom(L_i,M(-j))=0$ for every $i$ and every $j\ge0$. Indeed, only finitely many $j$ have $H^0(L_i^\vee(a-j))\neq0$, by nefness of $K$. For a nonzero triple of such sections, the condition that $f^*\mu$ kills the triple has codimension at least $h^0(Y,\omega_Y^{b-a})$, by varying a coefficient of a nonzero entry. For large $b$ this exceeds the dimension of the projective space of triples, and an incidence argument gives the claim simultaneously for this finite list.

The sequence on $S$, its dual and Serre duality give
\begin{align}
&\RHom(L_i,M)\text{ is concentrated in degree }1,\qquad \RHom(M,L_i)\text{ in degrees }1,2; \label{eq:barlowMdeg}\\
&\topd\RHom\bigl(L_i,M(l+1)\bigr)\le1,\qquad \topd\RHom\bigl(M,L_i(l+1)\bigr)\le1\qquad(l\ge1). \label{eq:barlowMtop}
\end{align}
Indeed, the sequence gives the upper bound for the first pairing in both lines. For the second pairing in \eqref{eq:barlowMdeg} one uses $\Hom(M,L_i)=\Ext^2(L_i,M(1))^*=0$. The last bound in \eqref{eq:barlowMtop} is dual to $\Hom(L_i,M(-l))=0$.

Take $A=\Pj M=F$ and $B=(\Rj M)(1)=\Tf^{-1}F$, so $r=0$ and $s=1$. Indeed $\Tf((\Rj M)(1))=\Pj\Rj M\cong\Pj M$, and $(\Rj M)(1)\in\cA$. In $A$ the correction terms to $M$ are shifts of the $L_i$ placed in cohomological degrees at least zero: the first Ext factor starts in degree one by \eqref{eq:barlowMdeg}, and each further forward Ext factor starts in degree one, compensating the shift of each evaluation. Dually, in $\Rj M$ the terms added to $M$ are shifts of the $L_i$ placed in degrees at most zero. Consequently
\[
v(A)\le1,\qquad u(B)\le1 .
\]
For the $M$-terms this is \eqref{eq:barlowMtop}. For the remaining terms we use $\topd\RHom(L_i,L_j(l+1))\le1$ for $l\ge1$, by duality and \cref{prop:arrows}.

Every pairwise sheaf $\cHom$ among $M,L_1,\dots,L_{11}$ has vanishing higher direct images, by \eqref{eq:Rfvanish} and the projection formula. The filtrations just described therefore give
\[
\topd Rf_*\bigl(A^\vee\otimes^LB\bigr)\le0,\qquad \topd Rf_*\bigl(A^\vee\otimes L_i\bigr)\le0,\qquad \topd Rf_*\bigl(L_i^\vee\otimes B\bigr)\le0 .
\]
The length-zero part has $\topd\le0$ for $t\gg0$. For positive lengths, \eqref{eq:barlowbound} gives at most $1-p$. When $p=0$, one of $j_1,b$ in \eqref{eq:chainterm} is at least $(t-2)/2$, by \cref{prop:barlowbound}. The corresponding endpoint bound can then be improved from one to zero, by the last display and Serre vanishing. Hence every term has $\topd\le0$ for large $t$. For length $>22$ we have $p\ge2$, which gives a strict bound. This proves the Ext assertion and shows that \cref{lem:orbitsurj} applies with $h=23$.

Finally, we verify the hypotheses of \cref{lem:twoprojections}. The cone of $M\to\Pj M$ is filtered by shifts $L_i[-c]$ with $c\ge0$, and the cone of $\Rj M\to M$ by shifts $L_i[c]$ with $c\ge1$. Condition (c) holds by \eqref{eq:Rfvanish} and the projection formula. Since $f_*\cEnd(M)=\cEnd(M_Y)$, \cref{lem:twoprojections} gives a surjection of sheaves of algebras $\cB\to\cEnd(M_Y)$ with kernel of cube zero. If $\cI$ is the kernel of the composite surjection of graded algebras, then $\cI^3$ lies in the kernel of \cref{lem:orbitsurj}, so $\cI^{69}=0$.
\end{proof}

\begin{mainproof}{Proof of the reconstruction assertion of \cref{thm:D}}
Write $Y$ and $Z$ for the canonical models of $S$ and $S'$, and $\Tf,\Tf'$ for the corresponding functors. Let $\Phi\colon\cA_S\to\cA_{S'}$ be an equivalence. Both surfaces have dimension two, so by \cref{lem:intrinsic} we may fix an isomorphism $\Tf'\Phi\cong\Phi\Tf$. Let $F$ be as in \cref{prop:barlowtest} and $F'=\Phi(F)$. By \cref{lem:intrinsic}, $R(F)\cong R(F')$ as graded algebras. This step takes place entirely in the triangulated categories.

In particular, $\Ext^a(\Tf'^mF',F')=0$ for $a>0$ and $m\gg0$. Apply \cref{lem:barlow-orbitbound} on $S'$ with $F'$ in both slots. For the resulting $r,s$, the bound \eqref{eq:barlowbound} is at most zero, and it is negative for $\ell>11$. \Cref{lem:orbitsurj} gives a surjection from the common Serre-orbit algebra, in high degrees, onto the sections of a coherent algebra $\cB'$ on $Z$, with nilpotent kernel. At the generic point the resolution is an isomorphism. Taking cohomology of complexes over the function field identifies the degree-zero morphisms with the direct sum of the morphisms between cohomology spaces of the same degree, and the product is composition through the corresponding component of $\eta'$. Thus the generic algebra has exactly the form required in \cref{lem:algebra}.

On $Y$, \cref{prop:barlowtest} gives a surjection onto the section algebra of the unital torsion-free algebra $\cEnd(M_Y)$. By graded primeness (Step 1 of the proof of \cref{lem:algebra}) it kills the image of the nilpotent kernel on the $Z$ side, so it factors through the section algebra of $\cB'$. \Cref{lem:algebra} gives an isomorphism of the canonical rings of $Y$ and $Z$ in all sufficiently high degrees, compatible with multiplication. Passing to a sufficiently divisible Veronese subring and adjoining the degree-zero field gives $Y\cong Z$ by \cref{rem:proj}. By uniqueness of the minimal resolution of a normal surface, $S\cong S'$.
\end{mainproof}

\begin{mainproof}{Completion of the proof of \cref{thm:D}}
\Cref{prop:collections} provides the required collections. For every choice in the theorem, \cref{prop:barlowtest} shows $\cA_S\neq0$, since $\cEnd(M_Y)(m)$ has nonzero scalar sections for $m\gg0$. Voisin proved $\CH_0(S)=\Z$ \cite[Cor.~2.5]{Voi14}. Indeed $\CH_0(V)=\Z$ by \cite[Thm.~0.6]{Voi14}, and blowing up the four fixed points of $a$ gives a double cover of $S$, which induces a surjection on zero-cycles.

Since $S$ is simply connected and $p_g=q=0$, the exponential sequence and Noether's formula give $\Pic(S)\cong H^2(S,\Z)\cong\Z^9$. The codimension filtration on $\Kz(S)$ has graded pieces $\Z$, $\Pic(S)$ and $\CH_0(S)$, so $\Kz(S)\cong\Z^{11}$. The Hochschild--Kostant--Rosenberg isomorphism gives $\HH_0(S)\cong\C^{11}$ and $\HH_i(S)=0$ for $i\neq0$. Additivity for the semiorthogonal decomposition then gives $\Kz(\cA_S)=0$ and $\HH_*(\cA_S)=0$.
\end{mainproof}

\section{Concluding remarks and open questions}\label{sec:questions}

\begin{enumerate}[label=\textbf{\arabic*.},leftmargin=*]
\item \emph{Does the criterion apply to other known quasiphantoms?} \Cref{thm:A} applies to any exceptional collection of vector bundles satisfying \eqref{eq:cond1}--\eqref{eq:cond3}; for line bundles, \eqref{eq:cond2} follows from Kawamata--Viehweg vanishing once the classes $K+L_i-L_j$ are nef and big. It would be interesting to verify these conditions for the collections on the classical Godeaux surface \cite{BGvBS13}, on Beauville surfaces and other surfaces isogenous to a product \cite{GS13,Lee15}, and in the families of \cite{Cou15}.

\item \emph{Does categorical Torelli hold beyond the ordinary Barlow locus?} Part III uses the ordinary determinantal locus through the genus-two pencil, the configuration of the curves $R$, $C^\pm_n$, $\Ga$, and the combinatorics of node degrees. Does categorical Torelli hold for the phantoms on all numerical Godeaux surfaces with a maximal exceptional collection of line bundles?

\item \emph{What do the other phantoms on rational surfaces determine?} The canonical ring of a rational surface is trivial, so it cannot serve as the reconstructed invariant. For the phantoms of Krah and of Ma--Xiong--Yang the question is answered in upcoming work \cite{LPZ}; see \cref{rem:rational}. It would be interesting to treat the phantoms of \cite{KKLLMMPRV25,MXY25} in the same way.

\item \emph{Do autoequivalences of a Barlow phantom come from geometry?} Our theorems do not say whether a given equivalence extends to the ambient derived categories. Is every autoequivalence of a Barlow phantom induced by an automorphism of the surface, up to shifts and powers of the Serre functor?

\item \emph{Does the Hochschild--Serre algebra of the phantom itself contain the canonical ring?} Evaluation at $F=\Pj M$ maps $\mathrm{HS}^\Delta(\cA)^{\Tf}$ into the centre of $R(F)$ (\cref{prop:HSeval}), whose quotient modulo nilpotents is the canonical ring (\cref{rem:centre}). Is this map surjective in high degrees? Equivalently, is there an analogue of the maps $\theta_m$ of \cite[Appendix~A]{LZ26a} on the canonical ray, from the canonical ring to $\mathrm{HS}^\Delta(\cA)$, that is an isomorphism in high degrees? This would show that the Hochschild--Serre algebra of the phantom itself contains the canonical ring, as for $\Db(X)$.

\item \emph{Does Hochschild cohomology give infinitesimal Torelli for Barlow phantoms?} For the Burniat quasiphantoms, $\HH^{\le2}$ of the quasiphantom agrees with that of the surface \cite{Kuz15}. Does the same hold for the Barlow phantoms, giving infinitesimal categorical Torelli over the ordinary locus?
\end{enumerate}

\begin{remark}[Phantoms on rational surfaces]\label{rem:rational}
In upcoming joint work with Dmitrii Pirozhkov \cite{LPZ} we prove categorical Torelli theorems for phantom categories on rational surfaces: for Krah's phantom category on the blowup of $\PP^2$ in ten very general points \cite{Kra24}, and for the phantom categories of Ma, Xiong and Yang \cite{MXY26}. In both cases the phantom determines not only the rational surface itself, but also the configuration of the blown-up points on the appropriate minimal surface, namely $\PP^2$ and $\PP^1\times\PP^1$ respectively. We are preparing this paper and are writing it, following our own understanding of the arguments, as a self-contained and readable account.
\end{remark}


\end{document}